\documentclass[final,onefignum,onetabnum,hidelinks]{siamart251216}

\usepackage{amsmath,amssymb,amsthm,mathtools}
\usepackage{enumitem}
\usepackage{microtype}
\usepackage{hyperref}
\usepackage{aliascnt}
\usepackage[nameinlink,noabbrev,capitalise]{cleveref}
\usepackage{algorithm}
\usepackage{algorithmic}
\usepackage{booktabs}
\usepackage{graphicx}
\usepackage{float}

\hypersetup{hidelinks}

\theoremstyle{plain}
\newtheorem{theorem}{Theorem}[section]
\newaliascnt{proposition}{theorem}
\newtheorem{proposition}[proposition]{Proposition}
\aliascntresetthe{proposition}
\newaliascnt{lemma}{theorem}
\newtheorem{lemma}[lemma]{Lemma}
\aliascntresetthe{lemma}
\newaliascnt{corollary}{theorem}
\newtheorem{corollary}[corollary]{Corollary}
\aliascntresetthe{corollary}

\theoremstyle{definition}
\newaliascnt{definition}{theorem}
\newtheorem{definition}[definition]{Definition}
\aliascntresetthe{definition}
\newaliascnt{assumption}{theorem}
\newtheorem{assumption}[assumption]{Assumption}
\aliascntresetthe{assumption}
\newaliascnt{remark}{theorem}
\newtheorem{remark}[remark]{Remark}
\aliascntresetthe{remark}
\newaliascnt{example}{theorem}
\newtheorem{example}[example]{Example}
\aliascntresetthe{example}

\crefname{theorem}{theorem}{theorems}
\Crefname{theorem}{Theorem}{Theorems}
\crefname{proposition}{proposition}{propositions}
\Crefname{proposition}{Proposition}{Propositions}
\crefname{lemma}{lemma}{lemmas}
\Crefname{lemma}{Lemma}{Lemmas}
\crefname{corollary}{corollary}{corollaries}
\Crefname{corollary}{Corollary}{Corollaries}
\crefname{definition}{definition}{definitions}
\Crefname{definition}{Definition}{Definitions}
\crefname{assumption}{assumption}{assumptions}
\Crefname{assumption}{Assumption}{Assumptions}
\crefname{remark}{remark}{remarks}
\Crefname{remark}{Remark}{Remarks}
\crefname{example}{example}{examples}
\Crefname{example}{Example}{Examples}
\crefname{section}{section}{sections}
\Crefname{section}{Section}{Sections}
\crefname{subsection}{subsection}{subsections}
\Crefname{subsection}{Subsection}{Subsections}
\crefname{subsubsection}{subsubsection}{subsubsections}
\Crefname{subsubsection}{Subsubsection}{Subsubsections}

\newcommand{\R}{\mathbb{R}}
\newcommand{\inner}[2]{\left\langle #1,#2\right\rangle}
\newcommand{\norm}[1]{\left\lVert #1\right\rVert}
\newcommand{\grad}{\mathrm{grad}}
\newcommand{\Exp}{\mathrm{Exp}}
\newcommand{\Log}{\mathrm{Log}}
\newcommand{\Hess}{\mathrm{Hess}} %
\newcommand{\dist}{d}
\newcommand{\dd}{\,\mathrm{d}}
\newcommand{\Id}{\mathrm{Id}}
\newcommand{\T}{\mathrm{T}}
\newcommand{\argmin}{\operatorname*{argmin}}
\newcommand{\diag}{\operatorname{diag}}
\newcommand{\op}{\mathrm{op}} %

\newcommand{\opnorm}[1]{\norm{#1}_{\op}}

\newcommand{\Div}{D}
\newcommand{\Breg}{D_{\psi}}

\newcommand{\Logn}{\Log^{\nabla}}

\title{Geodesic Methods for Constraint-Preserving Optimization via Parametrization-Induced Geometry}
\author{
Amit Bhaya\textsuperscript{1} \qquad Heudson Mirandola\textsuperscript{1,$\ast$} \qquad Claudio Mayrink Verdun\textsuperscript{2}\\[0.6em]
{\small \textsuperscript{1}Universidade Federal do Rio de Janeiro, Rio de Janeiro, Brazil}\\
{\small \textsuperscript{2}Massachusetts Institute of Technology \& Harvard University}\\
{\small \textsuperscript{$\ast$}Corresponding author: \texttt{mirandola@im.ufrj.br}}
}

\date{}
\headers{Geodesic Methods for Constraint-Preserving Optimization}{A. Bhaya, H. Mirandola and C. M. Verdun}

\begin{document}
\maketitle

\begin{abstract}
We study constrained convex optimization by inducing a Riemannian geometry on the feasible set from a smooth parametrization.
Given a surjection $\phi:A\to\overline U$ from an affine Euclidean space whose restriction to a chart is a diffeomorphism onto the interior $U$, Euclidean lines in chart coordinates become explicit Levi--Civita geodesics on $U$.
This yields projection-free geodesic methods that are feasible by construction.

For the induced natural-gradient flow we prove an $O(1/t)$ rate under geodesic convexity, measured by $\frac12 d_g^2$.
In discrete time, Euclidean gradient descent and acceleration in chart coordinates produce Geodesic Gradient Descent (GGD) and its accelerated variant.
Their $O(1/k)$, $O(1/k^2)$, and linear rates on chart regions are transcriptions of the Euclidean theory through the chart isometry; we state them under intrinsic, verifiable hypotheses on $(U,\ell)$.
The main discrete-time results are global, for minimizers on arbitrary faces, and require only convexity of $\ell$ and a Lipschitz gradient.
On the positive orthant with the square chart, GGD never leaves the chart and satisfies an $O(1/k)$ bound whose constant is the Kullback--Leibler divergence from the minimizer to the initial point; the iterates converge, and the rate is locally linear under strict complementarity.
On the simplex, the spherical chart gives the same guarantees.
In both cases the step is the Levi--Civita geodesic, while the Lyapunov function is the Bregman divergence of the dually flat structure sharing the metric.
Numerical experiments on the orthant, the simplex, and the positive semidefinite cone show that the best discretization is the one whose geometry matches the objective. %
\end{abstract}



\section{Introduction}

We study constrained convex optimization on domains with boundary through smooth parametrizations, induced Riemannian geometry, and geodesic first-order methods.
Let $U\subset\R^n$ be open and convex, let $\overline U$ be its closure, and consider
\begin{equation}
\min_{x\in \overline U}\ \ell(x),
\label{eq:constrained-problem}
\end{equation}
where $\ell:\overline U\to\R$ is convex and $C^1$ on $U$.
A standard Euclidean baseline is projected gradient descent, which alternates a gradient step with projection onto $\overline U$.
Our goal is different: to define optimization dynamics directly on the original feasible set, so that feasibility is preserved by construction and the geometry of the algorithm is induced by a parametrization rather than imposed by ambient Euclidean coordinates.

Our starting point is a smooth surjection
\[
\phi:A\to\overline U
\]
from an ambient affine Euclidean space $A$, together with an $n$-dimensional chart $V\subset A$ on which the restriction $\phi|_V:V\to U$ is a diffeomorphism.
Writing
\[
\chi\coloneqq (\phi|_V)^{-1}:U\to V,
\]
the chart transports Euclidean geometry from $V$ to $U$ through the pullback metric
\[
g\coloneqq \chi^*\langle\cdot,\cdot\rangle.
\]
Under this metric, Euclidean lines in chart coordinates become Levi--Civita geodesics on $U$.
As a consequence, the intrinsic step
\[
x_+ = \Exp_x^{LC}\!\big(-\eta\,\grad_g \ell(x)\big)
\]
can be computed explicitly through Euclidean operations in the chart while remaining in the original feasible set.

A central point of the paper is the distinction between \emph{global feasibility} and \emph{exact chart-based analysis}.
Because $\phi$ maps the whole ambient space onto $\overline U$, every ambient update has a feasible image.
The discrete-time convergence proofs, however, are obtained by running Euclidean descent and Euclidean acceleration on the lifted objective
\[
L \coloneqq \ell\circ\phi
\]
over convex subsets of the chart.
The resulting discrete-time guarantees are therefore exact while the iterates remain in a chart region and, in general, are local in that sense.
This distinction also explains the division of labor between the main text and the appendices: %
here we emphasize the induced geometry, the intrinsic statements, and the reduction to Euclidean descent in chart coordinates,
while the longer coordinate-level proofs and the Hessian/Bregman material are deferred to \Cref{sec:canonical,sec:regularity,app:gd-proof,app:accel-proof}. %
A main contribution of the paper is to show that the positive orthant with the square lift
\[
\phi(z)=z^{\odot 2}/4
\]
is a special case for which this exit-time restriction disappears, yielding global bounds even when the minimizer lies on the boundary, and that the same holds on the simplex for a spherical chart. %

\paragraph{Main contributions.}
The paper makes five contributions.

\begin{enumerate}[label=(\roman*),leftmargin=1.2cm]
\item \textbf{Parametrization-induced geometry on the original feasible set.}
From the chart $\chi$ we obtain an explicit pullback metric on $U$, together with explicit $\Exp/\Log$ maps and geodesics inherited from Euclidean lines in the chart.

\item \textbf{A continuous-time geodesic baseline.}
Under geodesic convexity, the induced natural-gradient flow admits an $O(1/t)$ rate measured by the Riemannian canonical divergence of the induced metric, which---because $\chi$ is an isometry onto a convex subset of Euclidean space---is nothing but the chart divergence induced by $\chi$: %
\[
\Div_{\mathrm{R}}(x^*\Vert x)=\frac12\,\dist_g(x^*,x)^2=\frac12\,\|\chi(x^*)-\chi(x)\|^2\eqqcolon D_\chi(x^*,x);
\]
see \Cref{thm:O1t} and \Cref{rem:chart-divergence-Riemannian}. No other divergence enters the chart-local estimates of \Cref{sec:algorithm,sec:discrete}; the global results of \Cref{sec:orthant-kl,subsec:sphere-rates} are obtained with the Kullback--Leibler divergence instead. %

\item \textbf{A transfer principle for discrete geodesic methods, under hypotheses on $(U,\ell)$.}
Applying Euclidean gradient descent and Euclidean acceleration to the lifted objective in chart coordinates yields Geodesic Gradient Descent (GGD) and its accelerated variant (AGGD).
Because the chart is an isometry, every classical Euclidean complexity estimate transfers verbatim to these methods on chart regions $\Omega\subset U$, with squared Euclidean distances replaced by $2D_\chi(x,y)=\dist_g(x,y)^2$; for instance,
\[
\ell(x_N)-\ell(x)\le \frac{D_\chi(x,x_0)}{\eta N},
\qquad
\ell(x_N)-\ell(x^*)\le \frac{4\beta\,D_\chi(x^*,x_0)}{(N+1)^2},
\]
up to the corresponding exit times, together with the standard linear rates under strong convexity (\Cref{sec:discrete}).
We claim no novelty for these rates themselves.
The contribution lies elsewhere: the hypotheses are stated intrinsically on the original feasible set and loss---geodesic convexity and geodesic $\beta$-smoothness of $\ell$ on $(U,g)$---with only the minimal surjection-and-chart requirement (\Cref{ass:parametrization}) imposed on $\phi$, and we give checkable sufficient conditions in terms of the Euclidean derivatives of $\ell$ and $\phi$ (\Cref{prop:sufficient-data}).

\item \textbf{Global theorems on the orthant.}
For the positive orthant with the square chart, GGD with a step size determined by $\ell$ on a sublevel set never leaves the chart, and it satisfies a global $O(1/k)$ bound under convexity of $\ell$ and Lipschitz continuity of its gradient alone,
\[
\ell(x_N)-\ell^*\le\frac{4\,\mathrm{KL}(x^*\Vert x_0)+2\eta\,(\ell(x_0)-\ell^*)}{3\,\eta N},
\]
for minimizers on arbitrary faces; the iterates converge, the coordinates of the active face vanish at a coordinatewise linear rate, and the function values converge linearly near minimizers satisfying strict complementarity (\Cref{thm:orthant-kl,prop:active-face,prop:orthant-linear}).
The Lyapunov function is the Bregman divergence of the dually flat structure that shares the metric of the chart, although the step is the Levi--Civita geodesic.
A companion statement in the chart distance (\Cref{thm:orthant-no-exit}) also covers acceleration, but it requires sign conditions on $\nabla\ell$ which, in their verifiable form, restrict it to problems minimized at the vertex of the orthant (\Cref{rem:orthant-hypotheses}).
For minimizers on arbitrary faces, acceleration is proved locally: at non-degenerate minimizers the lifted objective is strongly convex and AGGD converges at the accelerated linear rate (\Cref{thm:orthant-local-accel}). %

\item \textbf{The simplex through a spherical chart.}
The chart $x\mapsto\sqrt x$ maps the simplex to the positive octant of the unit sphere and falls outside the flat framework, but the geodesic step is explicit and enjoys the same guarantees: global descent without exit time, an $O(1/k)$ rate with constant $\mathrm{KL}(x^*\Vert x_0)$ under convexity and smoothness of $\ell$, and a local linear rate under strict complementarity (\Cref{prop:sphere-rates,prop:sphere-kl}).
\end{enumerate}

In particular, the local discrete theory is structurally Euclidean in chart coordinates: \Cref{sec:discrete} should be read as a transfer principle rather than as a collection of new rate theorems.
The results we regard as the paper's own are the induced-geometry construction with explicit $\Exp/\Log$ maps (\Cref{sec:setup}), the continuous-time Riemannian rate (\Cref{thm:O1t}), and the global theorems on the orthant and on the simplex, with minimizers on arbitrary faces (\Cref{thm:orthant-kl,prop:sphere-kl}). %

\paragraph{Positioning relative to nearby literature.}
Mirror descent and its variants are classically formulated through Bregman divergences, mirror maps, and dual coordinates \cite{NemirovskiYudin,AmariNagaoka,BubeckConvex}.
In the Hessian/Bregman setting, continuous-time and discrete-time accelerated mirror-descent dynamics were studied in \cite{krichene2015accelerated}.
A complementary primal-only view was developed by Gunasekar, Woodworth, and Srebro \cite{GunasekarWoodworthSrebro2021}, who interpret classical mirror descent as a \emph{partial discretization} of the corresponding Riemannian gradient flow, while natural gradient descent arises from a \emph{full} forward-Euler discretization.
Our viewpoint intersects that line of work but has a different emphasis: we begin from a smooth surjective parametrization of the original feasible set and use it to induce a metric on $U$ itself.
The goal is not to reinterpret mirror descent in arbitrary geometry, but to obtain explicit chart-geodesic updates, intrinsic rate theorems, and special global-lift consequences directly on the original domain.

Natural-gradient methods originate in Information Geometry as steepest descent under the Fisher metric \cite{AmariNagaoka}.
Beyond the dually flat case, Ay--Amari define a canonical divergence via geodesic integration of the inverse exponential map \cite{AyAmari2015}, and Felice--Ay develop related canonical divergence constructions on dually convex sets \cite{FeliceAy2021}.
We use this language in a narrower way: the chart-induced metric provides the natural gradient, and canonical divergences provide Lyapunov functionals.
For the basic flow result, the Riemannian divergence $\frac12\dist_g^2$ already suffices; the Bregman divergence enters in the dually flat specialization of \Cref{sec:canonical} and, in discrete time, as the Lyapunov function of the global results of \Cref{sec:orthant-kl,subsec:sphere-rates}. %
Gradient flows with respect to Hessian Riemannian metrics, of which the natural-gradient flow on the orthant is an instance, were studied in \cite{AlvarezBolteBrahic2004}; the equivalence between continuous-time mirror descent and gradient flow under a reparametrization, including the squared reparametrization used here, is developed in \cite{AmidWarmuth2020reparam}, and discrete gradient descent on squared variables is analyzed in the online setting in \cite{AmidWarmuth2020winnow}.

Our work is also related to Riemannian optimization \cite{AbsilMahonySepulchre,BoumalBook} and to constraint handling by smooth parametrization \cite{LMY23,TangToh2024,LevinKileelBoumal2024}.
Geodesic convexity as a tool for nonlinear programming goes back to Rapcs\'ak \cite{Rapcsak1991}; the idea that a non-convex constrained Euclidean problem may become convex after a suitable change of Riemannian metric is developed in \cite{CruzNetoEtAl2006}, and iteration-complexity bounds for the gradient method on Riemannian manifolds of non-negative curvature, which include the flat case arising here, are given in \cite{BentoFerreiraMelo2017}; see also \cite{ZhangSra2016}.
Relative to these works, our hypotheses are tied to a specific chart, which makes the geodesics explicit and the exit-time bookkeeping at the boundary the central issue.
In contrast with standard optimization on manifolds, the feasible region here is a subset of $\R^n$ with boundary.
Differently from landscape-based parametrization frameworks, we use the parametrization primarily to transport Euclidean geometry to the original feasible set and to define the algorithm intrinsically  once the metric is fixed.

\paragraph{Organization.}
\Cref{sec:setup} develops the induced metric, the explicit geodesic maps, and the feasibility mechanism. %
\Cref{sec:algorithm} introduces GGD/AGGD and establishes the $O(1/t)$ natural-gradient result. %
\Cref{sec:discrete} formulates the discrete-time hypotheses intrinsically on $(U,\ell)$, states the chart transfer principle, and records in compressed form the $O(1/k)$, $O(1/k^2)$, and linear guarantees it yields. %
\Cref{sec:orthant-global} treats the orthant: the chart-distance theorem (\Cref{sec:orthant-global-lift}), the global rate under convexity and smoothness of $\ell$ alone (\Cref{sec:orthant-kl}), and active-face identification with the local linear and accelerated rates (\Cref{sec:orthant-active-face}). %
\Cref{sec:examples} records the simplex and SPD examples and proves the global guarantees of the spherical simplex chart (\Cref{subsec:sphere-rates}).
\Cref{sec:numerics,sec:discussion} present the numerical study and the concluding discussion.
The appendices collect the broader canonical-divergence viewpoint (\Cref{sec:canonical}), the regularity-transfer estimates (\Cref{sec:regularity}), the extended comparison with mirror descent (\Cref{sec:ggd-vs-mgd}), and the longer coordinate-level proofs omitted from the main text (\Cref{app:gd-proof,app:accel-proof}). %
Continuous-time acceleration in the Hessian regime is the subject of a separate note. %

\section{Parametrization-induced geometry}
\label{sec:setup} %

This section records the geometric construction used throughout the paper.
A chart on the interior of the feasible set transports Euclidean geometry from the parameter domain to the original constrained space, yielding an induced metric, explicit geodesics, and feasibility by construction.

\subsection{Basic Riemannian notation}

Let $(\mathcal M,g)$ be a smooth Riemannian manifold. For a differentiable function $f:\mathcal M\to\R$, the Riemannian gradient $\grad_g f$ is defined by
\[
g_x(\grad_g f(x),v)=\dd f_x(v)\qquad \forall v\in \T_x\mathcal M.
\]
When $\mathcal M$ is an open subset of $\R^n$ and $g$ is represented by a positive definite matrix field $G(x)$ (so $g_x(u,v)=\inner{G(x)u}{v}$), we have
\begin{equation}
\grad_g f(x) = G(x)^{-1}\nabla f(x),
\label{eq:grad-matrix}
\end{equation}
where $\nabla f$ is the Euclidean gradient.

We denote by $\Exp_x$ the (Levi-Civita) exponential map and by $\Log_x(y)$ the inverse exponential map when defined. The Riemannian distance is $\dist_g$.

\begin{definition}[Geodesic convexity]
A function $f:\mathcal M\to \R$ is \emph{geodesically convex} on a geodesically convex set $\mathcal U\subset \mathcal M$ if for every minimizing geodesic $\gamma:[0,1]\to\mathcal U$,
\[
f(\gamma(t)) \le (1-t)f(\gamma(0)) + t f(\gamma(1))\qquad \forall t\in[0,1].
\]
\end{definition}

\begin{definition}[Geodesic smoothness and geodesic strong convexity]
\label{def:geo-smooth}
Let $\mathcal U\subset\mathcal M$ be geodesically convex and let $f:\mathcal M\to\R$ be differentiable.
We say that $f$ is \emph{geodesically $\beta$-smooth} on $\mathcal U$ if, for every minimizing geodesic $\gamma:[0,1]\to\mathcal U$,
\[
f(\gamma(1))
\le
f(\gamma(0))+g_{\gamma(0)}\big(\grad_g f(\gamma(0)),\dot\gamma(0)\big)+\frac{\beta}{2}\,\norm{\dot\gamma(0)}_{\gamma(0)}^2,
\]
and \emph{geodesically $\mu$-strongly convex} on $\mathcal U$ if, for every minimizing geodesic $\gamma:[0,1]\to\mathcal U$ and $t\in[0,1]$,
\[
f(\gamma(t))
\le
(1-t)f(\gamma(0))+t f(\gamma(1))-\frac{\mu}{2}\,t(1-t)\,\dist_g(\gamma(0),\gamma(1))^2.
\]
Both notions depend only on the pair $(f,g)$, not on any choice of coordinates.
\end{definition}

\subsection{Ambient parametrization, induced metric, and explicit geodesics}

Let $U\subset \R^n$ be open and convex, and let $\overline U$ be its closure.
When the feasible set has empty interior, as for the probability simplex, $U$ denotes its relative interior, regarded as an open convex subset of its affine hull, and $n$ the dimension of that hull. %

\begin{assumption}[Ambient parametrization and chart]
\label{ass:parametrization}
Let $A$ be an $m$-dimensional affine Euclidean space, let
$E\subset A$ be an $n$-dimensional affine subspace, and let
$V\subset E$ be open.
Assume there exists a continuous surjection
\[
\phi:A\to\overline U
\]
such that the restriction
\[
\phi|_V:V\to U
\]
is a diffeomorphism.
We denote its inverse chart map by
\[
\chi\coloneqq (\phi|_V)^{-1}:U\to V.
\]
\end{assumption}

\begin{remark}[Manifold-with-boundary generalization]
\label{rem:manifold-with-boundary}
The standing assumption that $U$ is an open convex subset of $\R^n$
is adopted for notational and expositional convenience,
but the framework extends naturally to the setting where $\overline U$
is replaced by a smooth manifold with boundary~$M$.
The essential requirements are:
\begin{enumerate}[label=(\alph*),leftmargin=1.2cm]
\item the interior $M^{\circ}$ admits a diffeomorphism
$\chi:M^{\circ}\to V$ onto a convex open subset $V$ of an affine space;
\item a continuous surjection $\phi:A\to M$ extends $\chi^{-1}$.
\end{enumerate}
The pullback metric, the geodesic algorithms, and the convergence results
(\Cref{thm:O1t,thm:O1k,thm:O1k2}) then carry over verbatim,
since all proofs reduce to Euclidean operations in the chart domain~$V$.
A longer comparison with mirror descent relies on a Hessian potential defined in Euclidean coordinates and is therefore likewise deferred to \Cref{sec:ggd-vs-mgd}. %
\end{remark}

\begin{remark}[Role of the ambient dimension $m$]
\label{rem:ambient-dimension}
In the three examples of this paper one may take $E=A$, so that $m$ equals the dimension of the feasible set:
the orthant ($A=\mathbb{R}^n$), the Cholesky chart of $\mathrm{SPD}(p)$ ($A=\mathcal L_p$, of dimension $p(p+1)/2$), and the simplex, where $A=E=H$ is the hyperplane of unit-sum vectors, of dimension $n-1=\dim\Delta_{n-1}^\circ$ (\Cref{ex:simplex-normalized-square}).
The generality $m>\dim U$ accommodates overparametrized lifts, in which the chart is an affine slice of a larger parameter space: for instance $\phi(M)=MM^\top$ defined on all of $\mathbb{R}^{p\times p}$, with $E=\mathcal L_p$ the lower-triangular matrices and $V=\mathcal L_p^+$ as in \Cref{ex:spd-cholesky}.
\end{remark}

\begin{remark}[Affine-coordinate reduction]
\label{rem:chart-reduction}
After choosing affine Euclidean coordinates on $E$, we may identify $E$ with $\R^n$ and $V$ with an open subset of $\R^n$.
If convenient, we may also choose affine coordinates on $A$ and identify $A$ with $\R^m$.
All Jacobians, gradients, and Euclidean norms below are computed in these chosen affine coordinates.

In particular, once this identification is fixed, we keep the notation $V\subset\R^n$ and write
$\phi$ both for the global map $A\to\overline U$ and for its chart restriction $\phi|_V:V\to U$,
when no confusion can arise.
\end{remark}

\begin{definition}[Optional reentry extension]
\label{def:reentry-extension}
We say that the parametrization admits a \emph{reentry extension} if the inverse chart map $\chi$
extends continuously to a map
\[
\bar\chi:\overline U\to\overline V\subset E
\]
such that
\[
\bar\chi|_U=\chi,
\qquad
\phi\circ\bar\chi=\Id_{\overline U}.
\]
In that case we define the associated representative map
\[
R\coloneqq \bar\chi\circ\phi:A\to\overline V.
\]
Then $R|_V=\Id_V$.
If, in addition, $R|_{\overline V}=\Id_{\overline V}$,
then $R$ is a genuine retraction onto $\overline V$;
otherwise, it should be interpreted as a canonical representative selector in $\overline V$.
\end{definition}

Define the lifted objective $L:V\to\R$ by
\[
L(z)\coloneqq \ell(\phi(z)).
\]
\subsection{Natural gradients from chart dynamics}

Using the affine-coordinate identification from \Cref{rem:chart-reduction},
let
\[
J_{\phi|_V}(z)\in\R^{n\times n}
\]
denote the Jacobian of the chart map $\phi|_V:V\to U$, and write $x=\phi(z)$.
For brevity, we usually write $J_\phi(z)$ in place of $J_{\phi|_V}(z)$.

\begin{lemma}[Chain rule for the lifted gradient]
\label{lem:grad-L}
For $z\in V$ and $x=\phi(z)$,
\[
\nabla L(z) = J_\phi(z)^\top \nabla \ell(x).
\]
\end{lemma}

\begin{proof}
For any $h\in\R^n$,
\[
\inner{\nabla L(z)}{h}=\dd L_z(h)=\dd \ell_x(\dd\phi_z(h))
=\inner{\nabla\ell(x)}{J_\phi(z)h}
=\inner{J_\phi(z)^\top\nabla\ell(x)}{h}.
\]
\end{proof}

Consider Euclidean gradient flow in the chart:
\begin{equation}
\dot z(t)=-\nabla L(z(t)).
\label{eq:z-flow}
\end{equation}
Pushing forward to $x(t)=\phi(z(t))$ gives
\[
\dot x(t)=J_\phi(z(t))\dot z(t)=-J_\phi(z)J_\phi(z)^\top\nabla \ell(x).
\]
Define
\[
H(z)\coloneqq J_\phi(z)J_\phi(z)^\top,\qquad x=\phi(z).
\]
On $V$, $H(z)$ is symmetric positive definite. Define the induced metric $g$ on $U$ by the matrix field
\begin{equation}
g_x(u,v)\equiv \inner{G(x)u}{v},\qquad G(x)\coloneqq H(z)^{-1}\ \text{for } x=\phi(z).
\label{eq:metric-G}
\end{equation}
Then
\begin{equation}
\dot x(t)=-G(x)^{-1}\nabla\ell(x)=-\grad_g\,\ell(x).
\label{eq:natural-gradient-flow}
\end{equation}

\subsection{Isometry, geodesics, and explicit Exp/Log}

Let $\chi:U\to V$ denote the inverse diffeomorphism.

\begin{proposition}[Pullback metric; $\chi$ is an isometry]
\label{prop:isometry}
With $G$ defined by \eqref{eq:metric-G}, the map
\[
\chi:(U,g)\to (V,\inner{\cdot}{\cdot})
\]
is a Riemannian isometry: for all $x\in U$ and $u,v\in\T_xU$,
\[
g_x(u,v)=\inner{\dd\chi_x(u)}{\dd\chi_x(v)}.
\]
Consequently, geodesics on $(U,g)$ are exactly images of straight lines in $V$ under $\phi$.
\end{proposition}

\begin{proof}
Since $J_{\chi}(x)=J_\phi(z)^{-1}$ for $x=\phi(z)$,
\[
J_{\chi}(x)^\top J_{\chi}(x)=\big(J_\phi(z)^{-1}\big)^\top\big(J_\phi(z)^{-1}\big)
=\big(J_\phi(z)J_\phi(z)^\top\big)^{-1}=H(z)^{-1}=G(x).
\]
Thus, it follows that $g_x(u,v)=\langle G(x)u,v\rangle = \langle J_\chi(x)^TJ_\chi(x)u,v\rangle = \langle d\chi_x(u),d\chi_x(v)\rangle$. %
\end{proof}

\begin{proposition}[Explicit exponential and logarithm maps in the chart]
\label{prop:explog}
Fix $x\in U$ and let $z=\chi(x)$. If $v\in\T_xU$ satisfies
$z+t\,\dd\chi_x(v)\in V$, for all $t\in[0,1]$,
then
\[
\Exp_x(v)=\phi\big(z+\dd\chi_x(v)\big).
\]

If $y\in U$ and the segment $[z,\chi(y)]$ is contained in $V$, then $\Log_x(y)$ is well-defined and
\[
\Log_x(y)=\dd\phi_{z}\big(\chi(y)-z\big).
\]
\end{proposition}

\begin{proof}
Because $\chi$ is an isometry, geodesics on $(U,g)$ correspond under $\chi$ to Euclidean straight lines in $V$.
If
$z+t\,\dd\chi_x(v)\in V$, for all  $t\in[0,1]$,
then the Euclidean geodesic in $V$ issued from $z$ with initial velocity $\dd\chi_x(v)$ is
$t\mapsto z+t\,\dd\chi_x(v)$.
Hence
\[
\chi(\Exp_x(v))
=
z+\dd\chi_x(v).
\]
Applying $\phi$ gives
\[
\Exp_x(v)=\phi\big(z+\dd\chi_x(v)\big).
\]

Now, let $y\in U$ and assume $[z,\chi(y)]\subset V$. Set
$w\coloneqq \chi(y)-z$ and
$v\coloneqq \dd\phi_z(w)$.
Then
$\dd\chi_x(v)=w$.
By the first part,
\[
\Exp_x(v)=\phi(z+w)=\phi(\chi(y))=y.
\]
Moreover, if $\bar v\in\T_xU$ is any admissible vector such that $\Exp_x(\bar v)=y$, then
$z+\dd\chi_x(\bar v)=\chi(y)=z+w$,
hence $\dd\chi_x(\bar v)=w$ and therefore $\bar v=v$.
So $\Log_x(y)$ is well-defined and
\[
\Log_x(y)=v=\dd\phi_z\big(\chi(y)-z\big).
\]
\end{proof}

\begin{remark}[Global feasible continuation induced by $\phi$]
\label{rem:global-exp-continuation}
For any $x\in U$ and $z=\chi(x)$, the formula
\[
\widetilde{\Exp}_x^{\phi}(v)\coloneqq \phi\big(z+\dd\chi_x(v)\big),
\qquad v\in\T_xU,
\]
is well-defined for all $v\in\T_xU$ because the global map
$\phi:A\to\overline U$ is defined on the whole ambient space.
Thus $\widetilde{\Exp}_x^{\phi}$ yields a feasible continuation with values in $\overline U$. On the intrinsic domain where $z+t\,\dd\chi_x(v)\in V$, for all  $t\in[0,1]$, one has  $\widetilde{\Exp}_x^{\phi}(v)=\Exp_x(v)$.
Outside that domain, $\widetilde{\Exp}_x^{\phi}$ should be viewed as a feasible continuation induced by $\phi$, not as the Levi--Civita exponential map.
\end{remark}
\subsection{Constraint preservation}

First, we include an invariance statement when viewing \eqref{eq:natural-gradient-flow} intrinsically as an ODE on $\overline U$.

\begin{assumption}[Smooth boundary and local well-posedness]
\label{ass:smooth-boundary}
Assume $\partial U$ is a $C^1$ embedded hypersurface. Assume the vector field $F(x)\coloneqq -G(x)^{-1}\nabla\ell(x)$ extends to a locally Lipschitz vector field on a neighborhood of $\overline U$ (ensuring uniqueness of solutions).
\end{assumption}

\begin{remark}[Nagumo/viability theorem]
\label{rem:nagumo-general}
For general closed convex sets with nonsmooth boundary, invariance follows from the classical
Nagumo condition: $F(x)\in T_{\overline U}(x)$ (Bouligand tangent cone) for all $x\in\partial U$.
The proposition below uses the stronger smooth-boundary assumption for a self-contained proof.
The examples of this paper (orthant, simplex, positive semidefinite cone) have non-smooth boundaries and are covered by the Nagumo condition rather than by the proposition.
On the orthant, for instance, $F_i(x)=-x_i\,\partial_i\ell(x)$ vanishes on the face $\{x_i=0\}$, so $F(x)\in T_{\overline U}(x)$ at every boundary point.
\end{remark}

\begin{proposition}[Invariance of $\overline U$ via boundary tangency]
\label{prop:invariance}
Under \Cref{ass:smooth-boundary}, if $F(x)\in \T_x(\partial U)$ for all $x\in\partial U$, then $\overline U$ is positively invariant for $\dot x=F(x)$: any solution with $x(0)\in\overline U$ remains in $\overline U$ as long as it exists.
\end{proposition}

\begin{proof}
Fix a solution $x(t)$ with $x(0)\in\overline U$. Suppose for contradiction that it exits $\overline U$. By continuity, there exists a first exit time
\[
t_* \coloneqq \inf\{t\ge 0: x(t)\notin\overline U\},
\]
so $x(t)\in\overline U$ for $t<t_*$ and $x(t_*)\in\partial U$. Consider the solution $\tilde x(t)$ of the ODE with initial condition $\tilde x(t_*)=x(t_*)\in\partial U$.
Since $F$ is tangent to $\partial U$ and $\partial U$ is a $C^1$ embedded submanifold, the ODE restricted to $\partial U$ is well-defined; thus there exists a (local) solution on $\partial U$ staying in $\partial U$ for $t\in[t_*,t_*+\varepsilon)$.
By uniqueness (local Lipschitzness), this solution must coincide with the ambient solution starting from $x(t_*)$. Therefore $x(t)\in\partial U$ for $t\in[t_*,t_*+\varepsilon)$, contradicting the definition of $t_*$ as an exit time. Hence $x(t)\in\overline U$ for all $t$ as long as it exists.
\end{proof}

\section{Geodesic methods and a continuous-time baseline}
\label{sec:algorithm} %

We now introduce the discrete geodesic methods and the basic continuous-time rate.
The main text keeps only the Riemannian $O(1/t)$ baseline.
More general canonical-divergence templates and the longer technical proofs are deferred to \Cref{sec:canonical,app:gd-proof,app:accel-proof}. %

\subsection{Geodesic Gradient Descent (GGD)}

\begin{definition}[Geodesic Gradient Descent]
Given $x_k\in U$ and step size $\eta_k>0$,
\begin{equation}
x_{k+1}=\Exp_{x_k}\big(-\eta_k \grad_g \ell(x_k)\big).
\label{eq:GGD}
\end{equation}
\end{definition}

\paragraph{Exact chart implementation and feasible continuation.}
Let $z_k=\chi(x_k)$ and set
$d_k\coloneqq -\eta_k\nabla L(z_k)$.
Since $\chi$ is an isometry, it holds that $d\chi_{x_k}(\grad_g\ell(x_k)) = \nabla L(z_k)$. Thus, if $z_k+t\,d_k\in V$, for all $t\in[0,1]$, by \Cref{prop:explog},
\begin{equation}
x_{k+1}
=
\Exp_{x_k}\big(-\eta_k \grad_g \ell(x_k)\big)
=
\phi\big(z_k-\eta_k\nabla L(z_k)\big).
\label{eq:explicit-update}
\end{equation}

If this admissibility condition fails, the same formula still defines the global feasible continuation
\[
\widetilde x_{k+1}\coloneqq \phi\big(z_k-\eta_k\nabla L(z_k)\big)\in\overline U,
\]
but it should not in general be identified with the intrinsic GGD step.
Thus the method remains projection-free at the level of feasibility whenever $\phi$ maps to $\overline U$.

\begin{remark}[Two regimes, and why $\phi$ is required on all of $A$]
\label{rem:two-regimes}
The chart update $z_{k+1}=z_k-\eta_k\nabla L(z_k)$ is an unconstrained Euclidean step, so nothing prevents $z_{k+1}$ from leaving $V$.
This is precisely why \Cref{ass:parametrization} asks for $\phi$ to be defined, continuous, and surjective on the whole ambient space $A$ rather than on the chart $V$ alone: surjectivity of $\phi:A\to\overline U$ is what guarantees $\phi(z_{k+1})\in\overline U$ for \emph{every} chart step, without a projection.
The price is that the two regimes carry different information.
If $z_{k+1}\in V$ the step is the intrinsic Levi--Civita geodesic step \eqref{eq:GGD} and all the intrinsic statements of \Cref{sec:discrete} apply;
if $z_{k+1}\notin V$ the iterate is still feasible, but only the feasibility is retained---the geodesic reading, and with it the chart-local rate bookkeeping, is lost until the iterate re-enters a chart region.
The global orthant analysis of \Cref{sec:orthant-global} is exactly the case in which a canonical reentry (componentwise reflection) restores the geodesic reading at every step.
\end{remark}

\begin{algorithm}[t]
\caption{Geodesic Gradient Descent (GGD) via parametrization}
\label{alg:GGD}
\begin{algorithmic}[1]
\STATE \textbf{Input:} $x_0\in U$, steps $\{\eta_k\}$
\FOR{$k=0,1,2,\dots$}
  \STATE $z_k \gets \chi(x_k)$
  \STATE compute $\nabla L(z_k)=J_\phi(z_k)^\top \nabla\ell(x_k)$
  \STATE $z_{k+1} \gets z_k-\eta_k \nabla L(z_k)$
  \STATE $x_{k+1} \gets \phi(z_{k+1})$
\ENDFOR
\end{algorithmic}
\end{algorithm}

\subsection{Accelerated GGD (AGGD) in the chart}

Because $(U,g)$ is isometric to $(V,\inner{\cdot}{\cdot})$, one may run Euclidean accelerated gradient on $L$ in the chart, here with the momentum sequence of \cite{BeckTeboulle2009}, and push iterates forward through $\phi$. %

\begin{algorithm}[t]
\caption{Accelerated Geodesic Gradient Descent (AGGD) via parametrization}
\label{alg:AGGD}
\begin{algorithmic}[1]
\STATE \textbf{Input:} initial $x_0\in U$, smoothness $\beta>0$
\STATE $z_0\gets \chi(x_0)$; $y_0\gets z_0$; $t_0\gets 1$
\FOR{$k=0,1,2,\dots$}
  \STATE compute $\nabla L(y_k)=J_\phi(y_k)^\top \nabla\ell(\phi(y_k))$
  \STATE $z_{k+1} \gets y_k - \frac{1}{\beta}\nabla L(y_k)$
  \STATE $t_{k+1} \gets \frac{1+\sqrt{1+4t_k^2}}{2}$
  \STATE $y_{k+1} \gets z_{k+1} + \frac{t_k-1}{t_{k+1}}(z_{k+1}-z_k)$
  \STATE $x_{k+1} \gets \phi(z_{k+1})$
\ENDFOR
\end{algorithmic}
\end{algorithm}

\subsection{Natural-gradient flow and the Riemannian canonical divergence}

\begin{assumption}[Geodesic convexity (Riemannian specialization)]
\label{ass:geo-convex}
Assume $\ell:U\to\R$ is geodesically convex on $(U,g)$ and that a minimizer $x^*\in\argmin_{x\in U}\ell(x)$ exists.
Assume $U$ is geodesically convex so that $\Log_x(y)$ is well-defined for $x,y\in U$ (e.g.,\ $V$ convex).
\end{assumption}

Define the Riemannian canonical divergence
\[
\Div_{\mathrm{R}}(p\Vert q)\coloneqq \tfrac12\,\dist_g(p,q)^2.
\]

\begin{lemma}[Integrability in the Riemannian case]
\label{lem:grad-dist2}
Under \Cref{ass:geo-convex}, for fixed $p\in U$, the function $\Phi_p(x)\coloneqq \frac12\dist_g(p,x)^2$ satisfies
\[
\grad_g \Phi_p(x)=-\Log_x(p).
\]
Equivalently, $-\grad_g^{(2)}\Div_{\mathrm{R}}(p\Vert q)=\Log_q(p)$.
\end{lemma}

\begin{proof}
Let $z=\chi(x)$ and $z_p=\chi(p)$. By \Cref{prop:isometry}, $\Phi_p(x)=\frac12\|z_p-z\|^2$.
For any $v\in \T_xU$,
\[
\dd \Phi_p(x)[v]=\left\langle z-z_p,\ \dd\chi_x(v)\right\rangle.
\]
Let $w = \grad_g \Phi_p(x) \in\T_xU$. %
Using $g_x(w,v)=\inner{\dd\chi_x(w)}{\dd\chi_x(v)}$ (isometry), we obtain $\dd\chi_x(w)=z-z_p$, i.e.,\ $w=\dd\phi_{z}(z-z_p)$.
By \Cref{prop:explog}, $\Log_x(p)=\dd\phi_z(z_p-z)$, hence $w=-\Log_x(p)$.
\end{proof}

\begin{theorem}[$O(1/t)$ rate for the natural-gradient flow (Riemannian case)]
\label{thm:O1t}
Under \Cref{ass:geo-convex}, let $x:[0,T)\to U$ solve $\dot x=-\grad_g\ell(x)$, with $T\in(0,+\infty]$. Then for all $t\in(0,T)$, %
\[
\ell(x(t))-\ell(x^*) \le \frac{\Div_{\mathrm{R}}(x^*\Vert x(0))}{t}
= \frac{\dist_g(x^*,x(0))^2}{2t}.
\]
\end{theorem}

\begin{proof}
Define the Lyapunov functional
\[
E(t)\coloneqq t\bigl(\ell(x(t))-\ell(x^*)\bigr)+\Div_{\mathrm{R}}(x^*\Vert x(t)).
\]
Using the flow equation $\dot x=-\grad_g\ell(x)$ and \Cref{lem:grad-dist2},
\[
\frac{\dd}{\dd t}\Div_{\mathrm{R}}(x^*\Vert x(t))
=\inner{\grad_g^{(2)}\Div_{\mathrm{R}}(x^*\Vert x(t))}{\dot x(t)}_{x(t)}
=-\inner{\Log_{x(t)}(x^*)}{\dot x(t)}_{x(t)}.
\]
Hence
\[
\dot E(t)=\ell(x)-\ell(x^*)-t\|\grad_g\ell(x)\|_x^2+\inner{\Log_x(x^*)}{\grad_g\ell(x)}_x.
\]
By geodesic convexity and the first-order inequality along minimizing geodesics,
\[
\ell(x^*)\ge \ell(x)+\inner{\grad_g\ell(x)}{\Log_x(x^*)}_x,
\]
so the last two terms satisfy
\[
\ell(x)-\ell(x^*)+\inner{\Log_x(x^*)}{\grad_g\ell(x)}_x\le 0.
\]
Therefore $\dot E(t)\le 0$ for all $t\in(0,T)$, hence
\[
t\bigl(\ell(x(t))-\ell(x^*)\bigr)\le E(t)\le E(0)=\Div_{\mathrm{R}}(x^*\Vert x(0)),
\]
which is the claim.
\end{proof}

\section{Discrete-time rates and acceleration}
\label{sec:discrete}

This section is the precise version of the \emph{local chart regime} announced in the introduction.
Two remarks frame how it should be read.
First, all hypotheses are stated on the original objects: the feasible set $U$, the loss $\ell$ (through geodesic convexity and geodesic smoothness with respect to the induced metric $g$), and the parametrization $\phi$ only through the minimal surjection-and-chart requirement of \Cref{ass:parametrization}; verifiable sufficient conditions in terms of the Euclidean derivatives of $\ell$ and $\phi$ are given in \Cref{prop:sufficient-data}.
Second, the rate statements themselves carry no novelty: by the isometry of \Cref{prop:isometry}, GGD and AGGD are, in chart coordinates, exactly Euclidean gradient descent and Euclidean acceleration applied to the lifted objective
\[
L=\ell\circ\phi
\]
on a convex chart region $\chi(\Omega)$, and the estimates below are verbatim transcriptions of classical Euclidean results \cite{NesterovBook,BubeckConvex}.
We record them in compressed form, mainly to fix the intrinsic quantity $D_\chi=\frac12\dist_g^2$ in which they are expressed and the exit times up to which they are exact.
For general parametrizations the guarantees hold only up to the first exit time from the chart region;
the orthant global-lift exception, which we regard as the substantive discrete-time result, is treated separately in \Cref{sec:orthant-global}.

\begin{definition}[Chart divergence]
\label{def:chart-divergence}
Let $\chi=(\phi|_V)^{-1}:U\to V$ be the inverse chart map.
We define the associated chart divergence by
\[
D_\chi(x,y)\coloneqq \frac12\|\chi(x)-\chi(y)\|^2,
\qquad x,y\in U.
\]
\end{definition}

\begin{remark}
\label{rem:chart-divergence-Riemannian}
By \Cref{prop:isometry}, the chart divergence coincides with the Riemannian canonical divergence:
\[
D_\chi(x,y)=\frac12\,\dist_g(x,y)^2=\Div_{\mathrm{R}}(x\Vert y).
\]
Thus all discrete estimates below are formulated intrinsically on $U$, even though their proofs
use the chart coordinates provided by $\chi$.
\end{remark}

\subsection{Hypotheses on \texorpdfstring{$(U,\ell)$}{(U,l)} and their chart form} %

\begin{proposition}[Intrinsic conditions $\Leftrightarrow$ chart conditions]
\label{prop:convexity-equivalence}
Let $\Omega\subseteq U$ be such that $\chi(\Omega)$ is convex, and let $L=\ell\circ\phi$.
Then:
\begin{enumerate}[label=(\roman*),leftmargin=1.2cm]
\item $\ell$ is geodesically convex on $\Omega$ if and only if $L$ is convex on $\chi(\Omega)$;
\item $\ell$ is geodesically $\beta$-smooth on $\Omega$ (\Cref{def:geo-smooth}) if and only if $L$ satisfies the quadratic upper bound
$L(w)\le L(z)+\inner{\nabla L(z)}{w-z}+\frac{\beta}{2}\|w-z\|^2$ for all $z,w\in\chi(\Omega)$;
\item $\ell$ is geodesically $\mu$-strongly convex on $\Omega$ if and only if $L$ is $\mu$-strongly convex on $\chi(\Omega)$.
\end{enumerate}
In particular, when $V$ is convex and $\Omega=U$, geodesic convexity of $\ell$ on $(U,g)$ is equivalent to convexity of $L$ on $V$.
\end{proposition}

\begin{proof}
By \Cref{prop:isometry}, minimizing geodesics in $(\Omega,g)$ are exactly the images under $\phi$ of line segments in the convex set $\chi(\Omega)$, with
$\dist_g(x,y)=\|\chi(x)-\chi(y)\|$, and $\dd\chi_x(\grad_g\ell(x))=\nabla L(\chi(x))$ with matching norms.
Each of the three defining inequalities is therefore carried, term by term, to the corresponding Euclidean inequality for $L$ along segments of $\chi(\Omega)$, and conversely.
\end{proof}

\begin{proposition}[Sufficient conditions in terms of $\ell$ and $\phi$]
\label{prop:sufficient-data}
Assume $\ell\in C^2(U)$ and that $\phi|_V$ is $C^2$ in the affine coordinates of \Cref{rem:chart-reduction}.
For $z\in V$ and $x=\phi(z)$,
\begin{equation}
\nabla^2 L(z)
=
J_\phi(z)^\top\,\nabla^2\ell(x)\,J_\phi(z)
+
\sum_{i=1}^n \partial_i\ell(x)\,\nabla^2\phi_i(z),
\label{eq:hessian-chain}
\end{equation}
where $\phi_i$ are the components of $\phi|_V$.
Let $\Omega\subseteq U$ be such that $\chi(\Omega)$ is convex, and set, over $z\in\chi(\Omega)$ and $x=\phi(z)$,
\[
\sigma_{\max}\coloneqq\sup\opnorm{J_\phi(z)},
\quad
\sigma_{\min}\coloneqq\inf\,\sigma_n\!\big(J_\phi(z)\big),
\quad
\Lambda\coloneqq\sup\opnorm{\nabla^2\ell(x)},
\quad
\kappa\coloneqq\sup\Bigl\lVert\sum_{i=1}^n \partial_i\ell(x)\,\nabla^2\phi_i(z)\Bigr\rVert_{\op}, %
\]
where $\sigma_n$ denotes the smallest singular value. Then:
\begin{enumerate}[label=(\roman*),leftmargin=1.2cm]
\item if $\nabla^2\ell(x)\succeq 0$ and $\sum_i\partial_i\ell(x)\,\nabla^2\phi_i(z)\succeq 0$ on $\chi(\Omega)$, then $\ell$ is geodesically convex on $\Omega$;
\item if $\sigma_{\max},\Lambda,\kappa<\infty$, then $\ell$ is geodesically $\beta$-smooth on $\Omega$ with $\beta=\sigma_{\max}^2\Lambda+\kappa$;
\item if, in addition to the positivity conditions in (i), $\nabla^2\ell(x)\succeq q\,\Id$ with $q>0$ and $\sigma_{\min}>0$, then $\ell$ is geodesically $\mu$-strongly convex on $\Omega$ with $\mu=q\,\sigma_{\min}^2$.
\end{enumerate}
\end{proposition}

\begin{proof}
Identity \eqref{eq:hessian-chain} is the chain rule applied twice to $L=\ell\circ\phi$.
Items (i)--(iii) bound $\nabla^2L$ from below and above on the convex set $\chi(\Omega)$:
the first term of \eqref{eq:hessian-chain} satisfies
$0\preceq J_\phi^\top\nabla^2\ell\,J_\phi\preceq \sigma_{\max}^2\Lambda\,\Id$
under (i)--(ii), and
$J_\phi^\top\nabla^2\ell\,J_\phi\succeq q\,\sigma_{\min}^2\,\Id$ under (iii).
The conclusions then follow from \Cref{prop:convexity-equivalence}.
\end{proof}

\Cref{sec:regularity} states these estimates at the level of the lifted objective $L$ and in a sharper form: %
\Cref{prop:smoothness-L} gives the smoothness bound under separate derivative bounds on $\ell$ and $\phi$, and
\Cref{prop:strongconvex-L} establishes strong convexity of $L$ even when the correction term in \eqref{eq:hessian-chain} is negative, provided its negative part is dominated, yielding $\mu \ge \mu_\ell\,\sigma_{\min}^2 - c$ in the notation of \Cref{sec:regularity}.
By \Cref{prop:convexity-equivalence}, those statements are interchangeable with the intrinsic formulation used here.

\begin{remark}[Two instructive special cases]
\label{rem:sufficient-special-cases}
When $\phi|_V$ is affine, the correction term in \eqref{eq:hessian-chain} vanishes and geodesic convexity and smoothness of $\ell$ reduce to their Euclidean counterparts under a linear change of variables.
For the square lift of the orthant (\Cref{ex:orthant-square}), $\nabla^2\phi_i(z)=\frac12 e_ie_i^\top$, so the correction term equals $\frac12\diag(\nabla\ell(x))$:
geodesic convexity then holds wherever $\ell$ is convex with componentwise non-negative gradient, and fails precisely where negative gradient components dominate the curvature term---the mechanism behind \Cref{rem:orthant-hypotheses}.
\end{remark}

\begin{remark}[Composition-rule reading of the correction term]
\label{rem:composition-rule}
Condition (i) of \Cref{prop:sufficient-data} is the second-order form of the classical composition rule of convex analysis \cite[Sect.~3.2.4]{BoydVandenberghe2004}: if $\ell$ is convex and, for each $i$, either $\phi_i$ is convex and $\ell$ is nondecreasing in $x_i$, or $\phi_i$ is concave and $\ell$ is nonincreasing in $x_i$, or $\phi_i$ is affine, then $L=\ell\circ\phi$ is convex.
Indeed each summand $\partial_i\ell(x)\,\nabla^2\phi_i(z)$ is then positive semidefinite.
The correction term has a geometric meaning: for $w\in\R^n$,
\[
\Bigl\langle \sum_i\partial_i\ell(x)\,\nabla^2\phi_i(z)\,w,\ w\Bigr\rangle
=
\Bigl\langle \nabla\ell(x),\ \tfrac{\dd^2}{\dd t^2}\phi(z+tw)\big|_{t=0}\Bigr\rangle
\]
is the ambient acceleration of the $g$-geodesic $t\mapsto\phi(z+tw)$ projected onto $\nabla\ell(x)$.
Geodesic convexity of a convex $\ell$ therefore asks that geodesics of $(U,g)$ curve ``uphill'' with respect to $\ell$; monotonicity of $\ell$ is not an artifact of the orthant but the standard price of composing with a nonlinear parametrization.
The three examples of \Cref{sec:orthant-global,sec:examples} behave differently under this rule.
On the orthant, $\phi_i(z)=z_i^2/4$ is convex and the rule reduces to $\nabla\ell\ge 0$, as in \Cref{rem:sufficient-special-cases}.
On the SPD cone, $\phi(L)=LL^\top$ is convex in the Loewner order, since $\tfrac12(AA^\top+BB^\top)-\tfrac14(A+B)(A+B)^\top=\tfrac14(A-B)(A-B)^\top\succeq0$, and the correction term is $2\operatorname{tr}\big(\nabla\ell(X)\,DD^\top\big)$ in the direction $D$; the rule therefore reads ``$\ell$ convex and Loewner-nondecreasing, i.e.\ $\nabla\ell(X)\succeq 0$'', the exact matrix analogue of the orthant condition.
On the simplex in the affine chart of \Cref{ex:simplex-normalized-square}, $\phi_i(u)=u_i^2/\|u\|^2$ is homogeneous of degree zero and hence neither convex nor concave on any cone, so the composition rule gives no information at all; this is one of several independent reasons why the affine simplex chart is the least cooperative of the three (\Cref{rem:global-lifts-beyond-orthant}).
\end{remark}

\begin{lemma}[First-order transfer identity]
\label{lem:star-transfer}
Assume $\phi|_V$ is $C^2$ in the affine coordinates of \Cref{rem:chart-reduction}, let $z,z^\star\in V$ with $[z,z^\star]\subset V$, and set $x=\phi(z)$, $x^\star=\phi(z^\star)$.
Let $R_\phi(z,z^\star)\in\R^n$ be the second-order Taylor remainder of $\phi$,
\[
R_{\phi,i}(z,z^\star)
\coloneqq
\phi_i(z^\star)-\phi_i(z)-\inner{\nabla\phi_i(z)}{z^\star-z}
=
\int_0^1(1-s)\,\nabla^2\phi_i\big(z+s(z^\star-z)\big)[z^\star-z,z^\star-z]\dd s .
\]
Then
\begin{equation}
\inner{\nabla L(z)}{z-z^\star}
=
\inner{\nabla\ell(x)}{x-x^\star}
+
\inner{\nabla\ell(x)}{R_\phi(z,z^\star)}.
\label{eq:star-transfer}
\end{equation}
Consequently, if $\ell$ is convex on a convex set containing $x$ and $x^\star$, then
\begin{equation}
L(z)-L(z^\star)\le\inner{\nabla L(z)}{z-z^\star}
\qquad\text{whenever}\qquad
\inner{\nabla\ell(x)}{R_\phi(z,z^\star)}\ge 0 .
\label{eq:star-convexity}
\end{equation}
\end{lemma}

\begin{proof}
By \Cref{lem:grad-L}, $\inner{\nabla L(z)}{z-z^\star}=\inner{\nabla\ell(x)}{J_\phi(z)(z-z^\star)}$, and by definition of the remainder $J_\phi(z)(z-z^\star)=\phi(z)-\phi(z^\star)+R_\phi(z,z^\star)$, which gives \eqref{eq:star-transfer}.
For \eqref{eq:star-convexity}, convexity of $\ell$ yields $\ell(x)-\ell(x^\star)\le\inner{\nabla\ell(x)}{x-x^\star}$, and $L(z)-L(z^\star)=\ell(x)-\ell(x^\star)$.
\end{proof}

\begin{remark}[Star-convexity at the minimizer is all that GGD uses]
\label{rem:star-suffices}
The Euclidean $O(1/k)$ argument (\Cref{thm:euclid-gd} in \Cref{app:gd-proof}) invokes convexity of $L$ only through the inequality $L(z_k)-L(z)\le\inner{\nabla L(z_k)}{z_k-z}$ at the fixed comparison point $z$; the descent step uses smoothness alone.
By \Cref{lem:star-transfer}, in \Cref{thm:O1k} geodesic convexity of $\ell$ may therefore be replaced by the pair ``$\ell$ convex on $\Omega$'' and ``$\inner{\nabla\ell(x_k)}{R_\phi(z_k,\chi(x))}\ge 0$ along the iterates'', a scalar inequality per iterate instead of a Hessian condition on the whole region.
Condition (i) of \Cref{prop:sufficient-data} implies it (each summand of $\inner{\nabla\ell(x)}{R_\phi}$ is then non-negative), but the converse fails.
The orthant version of this weakening is used in \Cref{thm:orthant-no-exit}(i); it does not extend to the accelerated method, whose proof uses convexity of $L$ between iterates and extrapolated points and not only at the minimizer.
\end{remark}

\subsection{GGD: intrinsic \texorpdfstring{$O(1/k)$}{O(1/k)} rate in the original space}

\begin{assumption}[Geodesic convexity and smoothness of $\ell$ on a chart region]
\label{ass:convex-smooth-L}
Let $\Omega\subseteq U$ be open with $\chi(\Omega)\subset V$ convex.
Assume that $\ell$ is geodesically convex and geodesically $\beta$-smooth on $(\Omega,g)$
in the sense of \Cref{def:geo-smooth}.
\end{assumption}

\begin{remark}[Chart form of the assumption]
\label{rem:assumption-geo-link}
By \Cref{prop:convexity-equivalence}, \Cref{ass:convex-smooth-L} is equivalent to convexity and the
$\beta$-quadratic upper bound for $L=\ell\circ\phi$ on the open convex set $\chi(\Omega)$, which is the
form in which it enters the proofs.
The assumption is intrinsic to $(U,\ell,g)$, with the metric $g$ determined by $\phi$ only through
\Cref{ass:parametrization}; checkable sufficient conditions in terms of the Euclidean derivatives of
$\ell$ and $\phi$ are given in \Cref{prop:sufficient-data}.
\end{remark}

\begin{lemma}[Euclidean descent lemma]
\label{lem:descent-lemma}
Let $W\subset \mathbb{R}^n$ be convex and assume that $f$ is $\beta$-smooth on an open neighborhood of $W$.
Then, for all $z,w\in W$,
\[
f(w)\le f(z)+\inner{\nabla f(z)}{w-z}+\frac{\beta}{2}\|w-z\|^2.
\]
\end{lemma}

\begin{proof}
This is standard: integrate $\nabla f$ along the segment $z+\tau(w-z)$ and use Lipschitzness of
$\nabla f$.
\end{proof}

\begin{proposition}[Chart transfer principle]
\label{prop:transfer}
Under \Cref{ass:convex-smooth-L}, the GGD iterates \eqref{eq:explicit-update} coincide, in chart
coordinates $z_k=\chi(x_k)$, with Euclidean gradient descent applied to $L=\ell\circ\phi$, and the
AGGD iterates \eqref{eq:AGGD-intrinsic} with Nesterov's accelerated method applied to $L$.
Consequently, any classical complexity estimate for a Euclidean first-order method on a convex
$\beta$-smooth function transfers verbatim to the corresponding geodesic method on $\Omega$, with
$\ell(x_k)=L(z_k)$ and with squared Euclidean distances replaced by %
$\|z-z'\|^2=2D_\chi=\dist_g^2$ (recorded as \Cref{prop:distance-chart} in \Cref{app:metric}), %
for as long as every point at which the Euclidean argument
evaluates $L$ (iterates, extrapolated points, and auxiliary convex combinations of iterates with
the comparison point) remains in $\chi(\Omega)$.
\end{proposition}

\begin{proof}
The identification of the iterates is \eqref{eq:explicit-update}, valid while the raw chart steps
remain in $V$; the isometric dictionary $\ell\leftrightarrow L$,
$\grad_g\leftrightarrow\nabla$, $\dist_g\leftrightarrow\|\cdot\|$ is
\Cref{prop:isometry,prop:convexity-equivalence}. Since $\chi(\Omega)$ is convex, every Euclidean
inequality invoked by the classical arguments (descent lemma, first-order convexity inequalities)
is available at the listed evaluation points.
\end{proof}

\begin{proposition}[$O(1/k)$ rate for GGD, transferred]
\label{thm:O1k}
Under \Cref{ass:convex-smooth-L}, fix a step size $\eta\in(0,1/\beta]$ and let $x_0\in\Omega$.
Define the intrinsic GGD iterates by
\[
x_{k+1}
=
\phi\big(\chi(x_k)-\eta \nabla L(\chi(x_k))\big)
=
\Exp^{LC}_{x_k}\!\big(-\eta\,\grad_g\ell(x_k)\big)
\]
for as long as the raw chart step remains in $\chi(\Omega)$.
Let
\[
\tau_\Omega
\coloneqq
\inf\Big\{k\ge 0:\ \chi(x_k)-\eta \nabla L(\chi(x_k))\notin \chi(\Omega)\Big\}
\in \mathbb{N}\cup\{+\infty\}.
\]
Then, for every $x\in\Omega$ and every integer $1\le N<\tau_\Omega$,
\[
\ell(x_N)-\ell(x)\le \frac{D_\chi(x,x_0)}{\eta N};
\]
in particular $\ell(x_N)-\ell(x^*)\le D_\chi(x^*,x_0)/(\eta N)$ for any
$x^*\in\argmin_{x\in\Omega}\ell(x)$.
\end{proposition}

\begin{proof}
By \Cref{prop:transfer}, for $k<\tau_\Omega$ the chart iterates $z_k=\chi(x_k)$ are Euclidean
gradient descent on the convex function $L$ satisfying the $\beta$-quadratic upper bound on the
convex set $\chi(\Omega)$, with all evaluation points (the iterates and the comparison point
$z=\chi(x)$) in $\chi(\Omega)$. The classical estimate
$L(z_N)-L(z)\le \|z-z_0\|^2/(2\eta N)$
(see, e.g.,\ \cite[Theorem 2.1.14]{NesterovBook} or \cite[Theorem 3.3]{BubeckConvex};
a self-contained proof, including the exit-time bookkeeping, is \Cref{thm:euclid-gd} in \Cref{app:gd-proof})
then transfers as stated, since $D_\chi(x,x_0)=\frac12\|z-z_0\|^2$.
\end{proof}

\begin{corollary}[Boundary minimizers with finite chart divergence]
\label{cor:O1k-boundary}
Under \Cref{ass:convex-smooth-L}, fix a step size $\eta\in(0,1/\beta]$ and let $x_0\in\Omega$.
Let $\{x_k\}$ and $\tau_\Omega$ be as in \Cref{thm:O1k}.

Assume moreover that $\ell$ is continuous on $\overline{\Omega}$, and let
\[
x^*\in \argmin_{x\in\overline{\Omega}}\ell(x).
\]
Define the lower-semicontinuous boundary extension of the chart divergence by
\[
\overline D_\chi(x^*,x_0)
\coloneqq
\liminf_{\Omega\ni y\to x^*} D_\chi(y,x_0).
\]
If $\overline D_\chi(x^*,x_0)<+\infty$, then for every integer $1\le N<\tau_\Omega$,
\[
\ell(x_N)-\ell(x^*)
\le
\frac{\overline D_\chi(x^*,x_0)}{\eta N}.
\]
In particular, if $\tau_\Omega=+\infty$ (for instance, under \Cref{rem:global-in-chart}),
then the estimate holds for all $N\ge 1$.
\end{corollary}

\begin{proof}
Fix $\varepsilon>0$.
By the definition of $\overline D_\chi(x^*,x_0)$, there exists a point $y_\varepsilon\in\Omega$
arbitrarily close to $x^*$ such that
\[
D_\chi(y_\varepsilon,x_0)
\le
\overline D_\chi(x^*,x_0)+\varepsilon.
\]
Since $\ell$ is continuous on $\overline{\Omega}$ and $x^*$ minimizes $\ell$ on $\overline{\Omega}$,
we may choose $y_\varepsilon$ so that also
\[
\ell(y_\varepsilon)\le \ell(x^*)+\varepsilon.
\]
Applying \Cref{thm:O1k} with $x=y_\varepsilon$ yields, for every $1\le N<\tau_\Omega$,
\[
\ell(x_N)-\ell(y_\varepsilon)
\le
\frac{D_\chi(y_\varepsilon,x_0)}{\eta N}
\le
\frac{\overline D_\chi(x^*,x_0)+\varepsilon}{\eta N}.
\]
Therefore,
\[
\ell(x_N)-\ell(x^*)
\le
\frac{\overline D_\chi(x^*,x_0)+\varepsilon}{\eta N}+\varepsilon.
\]
Letting $\varepsilon\downarrow 0$ proves the claim.
\end{proof}

\begin{corollary}[Convergence of GGD iterates]
\label{cor:iterate-convergence}
Under \Cref{ass:convex-smooth-L}, fix a step size $\eta\in(0,1/\beta]$ and let $x_0\in\Omega$.
Suppose that the chart-lifted iterates $z_k=\chi(x_k)$ remain in a closed convex subset
$K\subset\chi(\Omega)$ for all $k\ge 0$ (e.g.,\ under the conditions of
\Cref{rem:global-in-chart}, in which case $K=\widehat S_0$),
and that the optimal set
\[
Z^*\coloneqq \argmin_{z\in K}L(z)
\]
is non-empty.
Then $\{z_k\}$ is Fej\'er-monotone with respect to $Z^*$, namely
\[
\|z_{k+1}-z^*\|\le \|z_k-z^*\|
\quad\text{for every }z^*\in Z^*\text{ and every }k\ge 0,
\]
and there exists $z_\infty\in Z^*$ such that $z_k\to z_\infty$.
Consequently, $x_k\to x_\infty\coloneqq \phi(z_\infty)\in \argmin_{x\in\phi(K)}\ell(x)$ in $U$.
\end{corollary}

\begin{proof}
By \Cref{prop:transfer}, the chart updates are Euclidean gradient descent on $L$ with step
$\eta\le 1/\beta$; Fej\'er-monotonicity with respect to $Z^*$, boundedness, and single-point
convergence are classical (see, e.g.,\ \cite[Ch.\ 3]{BubeckConvex} or \cite{NesterovBook}).
Pushing forward by the continuous map $\phi$ yields $x_k\to x_\infty\in\phi(Z^*)$.
\end{proof}

\begin{remark}[Role of the chart and practical feasible extensions]
\label{rem:feasible-continuation}
The requirement that $V$ lie in an affine subspace is mainly a geometric and analytic convenience:
it allows us to identify geodesics of $(U,g)$ with Euclidean straight lines in chart coordinates
and to reduce the discrete analysis to Euclidean methods on the lifted objective $L=\ell\circ\phi$.

In practice, however, feasibility only relies on the global map
$\phi:A\to\overline U$.
Starting from $x_k\in U$ and $z_k=\chi(x_k)$, one may form a raw ambient/chart step
$\widetilde z_{k+1}=z_k-\eta_k \nabla L(z_k)$,
define
$\widetilde x_{k+1}=\phi(\widetilde z_{k+1})\in\overline U$,
and, whenever $\widetilde x_{k+1}\in U$, re-enter the chart by
$z_{k+1}=\chi(\widetilde x_{k+1})$.

If a reentry extension $\bar\chi$ exists in the sense of \Cref{def:reentry-extension}, one may equivalently define
$R=\bar\chi\circ\phi:A\to\overline V$ and set $z_{k+1}=R(\widetilde z_{k+1})$.
When $z_{k+1}\in V$, this agrees with the exact chart update.
When $z_{k+1}\in\overline V\setminus V$, feasibility is still preserved after pushing forward by $\phi$,
but the exact chart-geodesic formulas and the discrete rate estimates no longer apply automatically.
\end{remark}

\begin{remark}[Projected gradient descent as a special feasible continuation]
\label{rem:pgd-special-case}
Suppose $U\subset\mathbb{R}^n$ is open and convex, and let
$\phi=P_{\overline U}:\mathbb{R}^n\to\overline U$
be the metric projection onto the closed convex set $\overline U$.
Then
$\phi|_U=\Id_U$,
so the local chart map on $U$ is the identity; the intrinsic metric is Euclidean and the geodesic step
inside the chart coincides with the usual Euclidean gradient step as long as it remains in $U$.

On the other hand, the global feasible continuation induced by $\phi$ is
\[
x_{k+1}
=
P_{\overline U}\big(x_k-\eta\nabla\ell(x_k)\big),
\]
which is exactly projected gradient descent (PGD).
Thus PGD appears as a particular instance of the global continuation mechanism.
Note, however, that $P_{\overline U}$ is typically only Lipschitz and need not be smooth, so this example
belongs naturally to the feasible-continuation viewpoint rather than to the smooth-chart differential-geometric
analysis.
\end{remark}

\begin{remark}[A sufficient condition for global validity in the chart]
\label{rem:global-in-chart}
Let
\[
S_0 \coloneqq \{x\in \Omega:\ \ell(x)\le \ell(x_0)\},
\qquad
\widehat S_0 \coloneqq \chi(S_0)\subset \chi(\Omega).
\]
Assume that $\widehat S_0$ is compact and contained in the interior of $V$, and define
\[
M\coloneqq \sup_{z\in \widehat S_0}\|\nabla L(z)\|,
\qquad
\delta\coloneqq \operatorname{dist}(\widehat S_0,\partial V)>0.
\]
If $\eta<\delta/M$, then
$z-\eta \nabla L(z)\in V$
for all $z\in \widehat S_0$.
Since gradient descent decreases $L$, the chart iterates remain in $\widehat S_0\subset V$, and
\Cref{thm:O1k} holds for all $N\ge 1$.
\end{remark}

\subsection{Accelerated GGD: intrinsic \texorpdfstring{$O(1/k^2)$}{O(1/k squared)} rate in the original space}

Although Algorithm~\ref{alg:AGGD} is written in chart coordinates, the estimate below is stated
intrinsically on the original feasible set through the chart divergence $D_\chi$.

Let $\Omega\subset U$ %
be as in \Cref{ass:convex-smooth-L}, and let
\[
x^*\in \argmin_{x\in\Omega}\ell(x).
\]
Starting from $x_0\in\Omega$, define the companion sequence $u_k\in U$ through the chart variables
$z_k=\chi(x_k)$, $y_k=\chi(u_k)$, with initialization
$z_0=y_0=\chi(x_0)$, $t_0=1$,
and updates
\begin{equation}
\begin{aligned}
z_{k+1} &= y_k-\frac{1}{\beta}\nabla L(y_k),\\
t_{k+1} &= \frac{1+\sqrt{1+4t_k^2}}{2},\\
y_{k+1} &= z_{k+1}+\frac{t_k-1}{t_{k+1}}(z_{k+1}-z_k),
\end{aligned}
\label{eq:AGGD-intrinsic}
\end{equation}
for as long as the iterates remain in $\chi(\Omega)$.
Equivalently,
$x_k=\phi(z_k)$ and $u_k=\phi(y_k)$.

Define the first exit time
\[
\tau_\Omega^{\mathrm{acc}}
\coloneqq
\inf\{k\ge 0:\ z_k\notin\chi(\Omega)\ \text{or}\ y_k\notin\chi(\Omega)\}.
\]

\begin{proposition}[$O(1/k^2)$ rate for AGGD, transferred]
\label{thm:O1k2}
Under \Cref{ass:convex-smooth-L}, let $x_0\in\Omega$ and $x^*\in \argmin_{x\in\Omega}\ell(x)$.
Then, for every integer $1\le N<\tau_\Omega^{\mathrm{acc}}$,
\[
\ell(x_N)-\ell(x^*)
\le
\frac{4\beta\,D_\chi(x^*,x_0)}{(N+1)^2}.
\]
\end{proposition}

\begin{proof}
Set $z^*\coloneqq \chi(x^*)$ and fix $N<\tau_\Omega^{\mathrm{acc}}$, so that
$z_0,\dots,z_N$ and $y_0,\dots,y_{N-1}$ lie in $\chi(\Omega)$.
By \Cref{prop:transfer}, it suffices to check that the auxiliary points of the classical Euclidean
argument also lie in $\chi(\Omega)$: that argument evaluates $L$ additionally at the convex
combinations $\widehat z_k\coloneqq (1-1/t_k)z_k+(1/t_k)z^*$, which belong to the convex set
$\chi(\Omega)$ since $z_k,z^*\in\chi(\Omega)$.
Hence the standard estimate for Nesterov's method on a convex function with the $\beta$-quadratic
upper bound (see, e.g.,\ \cite[Section 2.2]{NesterovBook} or \cite[Theorem 3.19]{BubeckConvex};
a fully explicit, self-contained derivation is \Cref{thm:euclid-accel} in \Cref{app:accel-proof}) %
applies verbatim to $L$ up to time $N$:
\[
L(z_N)-L(z^*)
\le
\frac{2\beta\,\|z_0-z^*\|^2}{(N+1)^2}.
\]
Since $L(z_N)=\ell(x_N)$, $L(z^*)=\ell(x^*)$, and $D_\chi(x^*,x_0)=\frac12\|z^*-z_0\|^2$, the
claim follows.
\end{proof}

\begin{remark}[Optimized methods: improving the constant from $4\beta$ to $2\beta$]
\label{rem:OGM}
The transfer principle (\Cref{prop:transfer}) is agnostic to which optimal
first-order method is used in $z$-coordinates. %
\eqref{eq:AGGD-intrinsic} by the Optimized Gradient Method (OGM) of Kim and Fessler
\cite{KimFessler2016}, whose iteration is computationally identical (a single gradient and a single
extrapolation per step) but uses a different sequence $\{t_k\}$, the reduction transfers the
sharper Drori--Teboulle constant \cite{DroriTeboulle2014}: under \Cref{ass:convex-smooth-L},
the resulting \emph{optimized geodesic gradient descent} (OGGD) iterates satisfy
\[
\ell(x_N)-\ell(x^*)
\le
\frac{2\beta\,D_\chi(x^*,x_0)}{(N+1)^2},
\qquad 1\le N<\tau_\Omega^{\mathrm{acc}},
\]
i.e.,\ a factor-of-two improvement over \Cref{thm:O1k2} at the same per-iteration cost.
The proof is identical to that of \Cref{thm:O1k2} with \cite[Theorem 2]{KimFessler2016}
replacing the Nesterov estimate.
\end{remark}

\begin{remark}[Feasible continuation beyond the chart for AGGD]
\label{rem:accel-feasible-continuation}
As in \Cref{rem:feasible-continuation}, the theorem above describes the exact chart-based accelerated
regime. If an extrapolated point or a raw gradient step leaves the chart, one may still use the global map
$\phi:\mathbb{R}^m\to\overline U$ to define feasible points in $\overline U$.
The estimate in \Cref{thm:O1k2}, however, applies only while the accelerated iterates remain in the
chart region where the Euclidean reduction to $L=\ell\circ\phi$ is valid.
\end{remark}

\subsection{Linear rate under strong convexity}
\label{sec:linear-rate}

The chart transfer principle (\Cref{prop:transfer}) also carries the standard linear rates of
Euclidean smooth strongly convex minimization to the geodesic methods.
The statements below are recorded without any claim of novelty---they are the classical Euclidean
results read through the isometry---because they fix the intrinsic constants in the regime relevant
for applications.

\begin{assumption}[Geodesic strong convexity of $\ell$]
\label{ass:strong-convex-L}
In the setting of \Cref{ass:convex-smooth-L}, assume in addition that $\ell$ is geodesically
$\mu$-strongly convex on $(\Omega,g)$ (\Cref{def:geo-smooth}), with $\mu\in(0,\beta]$.
\end{assumption}

By \Cref{prop:convexity-equivalence}(iii), this is equivalent to $\mu$-strong convexity of
$L=\ell\circ\phi$ on $\chi(\Omega)$, which is the form used in the proofs.
Sufficient conditions on the Euclidean derivatives of $\ell$ and $\phi$ are given in
\Cref{prop:sufficient-data}(iii).

\begin{proposition}[Linear rate for GGD, transferred]
\label{thm:GGD-linear}
Under \Cref{ass:convex-smooth-L} and \Cref{ass:strong-convex-L}, fix $\eta\in(0,1/\beta]$ and let
$x_0\in\Omega$. Let $\{x_k\}$ and $\tau_\Omega$ be the GGD iterates of \Cref{thm:O1k}, and let
$x^*$ be the unique minimizer of $L\circ\chi=\ell$ on $\phi(\chi(\Omega))$.
Then, for every $1\le N<\tau_\Omega$,
\[
D_\chi(x^*,x_N)
\le
(1-\eta\mu)^N\,D_\chi(x^*,x_0),
\qquad
\ell(x_N)-\ell(x^*)
\le
(1-\eta\mu)^N\big(\ell(x_0)-\ell(x^*)\big).
\]
With the optimal step $\eta=1/\beta$, this becomes the standard Euclidean ratio
$1-\mu/\beta=1-1/\kappa$, where $\kappa=\beta/\mu$.
\end{proposition}

\begin{proof}
The chart updates $z_{k+1}=z_k-\eta\nabla L(z_k)$ are Euclidean gradient descent on the
$\beta$-smooth $\mu$-strongly convex function $L$, with step $\eta\le 1/\beta$. The classical
linear convergence estimate (see, e.g.,\ \cite[Theorem 2.1.15]{NesterovBook} or
\cite[Theorem 3.10]{BubeckConvex}) yields
$\|z_N-z^*\|^2\le (1-\eta\mu)^N\|z_0-z^*\|^2$
and the matching function-value bound. Since $D_\chi(x^*,x_k)=\tfrac12\|z^*-z_k\|^2$ and
$\ell(x_k)=L(z_k)$, the result follows.
\end{proof}

\begin{proposition}[Accelerated linear rate for AGGD, transferred]
\label{thm:AGGD-linear}
Under \Cref{ass:convex-smooth-L} and \Cref{ass:strong-convex-L} with condition number
$\kappa=\beta/\mu\ge 1$, run the strongly convex variant of the chart-coordinate accelerated method
(the constant step scheme of \cite[Section 2.2]{NesterovBook}), namely %
\begin{equation}
\begin{aligned}
z_{k+1} &= y_k-\frac{1}{\beta}\nabla L(y_k),\\
y_{k+1} &= z_{k+1}+\frac{\sqrt{\kappa}-1}{\sqrt{\kappa}+1}(z_{k+1}-z_k),
\end{aligned}
\label{eq:aggd-strong}
\end{equation}
with $z_0=y_0=\chi(x_0)$. Let $\tau_\Omega^{\mathrm{acc}}$ be the accelerated exit time of
\Cref{thm:O1k2} and let $x^*$ be the unique minimizer.
Then, for every $1\le N<\tau_\Omega^{\mathrm{acc}}$,
\[
\ell(x_N)-\ell(x^*)
\le
2\beta\Big(1-\sqrt{\mu/\beta}\Big)^{\!N}\,D_\chi(x^*,x_0).
\]
\end{proposition}

\begin{proof}
The Euclidean iteration \eqref{eq:aggd-strong} on the $\beta$-smooth $\mu$-strongly convex function
$L$ enjoys the standard accelerated linear rate
$L(z_N)-L(z^*)\le \beta(1-\sqrt{\mu/\beta})^N\,\|z_0-z^*\|^2$ as long as the iterates remain in the
domain of validity (\cite[Theorem 2.2.3]{NesterovBook}).
Substituting $D_\chi(x^*,x_0)=\tfrac12\|z^*-z_0\|^2$ and $L(z_k)=\ell(x_k)$ yields the claim.
\end{proof}

\begin{definition}[Geodesic Polyak--{\L}ojasiewicz inequality]
\label{def:geo-PL}
Let $\Omega\subseteq U$ be such that $\chi(\Omega)$ is convex, with
$\ell^*\coloneqq\inf_{x\in\Omega}\ell(x)>-\infty$. We say that $\ell$ satisfies the
\emph{geodesic (Riemannian) PL inequality} on $(\Omega,g)$ with constant $\mu_{\mathrm{PL}}>0$ if
\[
\tfrac12\,\norm{\grad_g\ell(x)}_x^2 \ge \mu_{\mathrm{PL}}\big(\ell(x)-\ell^*\big)
\qquad\text{for all }x\in\Omega,
\]
where $\norm{\cdot}_x$ is the Riemannian norm at $x$. This depends only on the pair $(\ell,g)$ and
requires no convexity of $\ell$.
\end{definition}

\begin{proposition}[Geodesic PL is equivalent to Euclidean PL on the chart, and implies a linear GGD rate]
\label{cor:PL}
Let $\Omega$ be as in \Cref{def:geo-PL} and let $\ell$ be geodesically $\beta$-smooth on
$(\Omega,g)$ (\Cref{def:geo-smooth}); convexity of $\ell$ is \emph{not} assumed.
Then $\ell$ satisfies the geodesic PL inequality on $(\Omega,g)$ with constant $\mu_{\mathrm{PL}}$
if and only if $L=\ell\circ\phi$ satisfies the Euclidean PL inequality
$\tfrac12\|\nabla L(z)\|^2\ge \mu_{\mathrm{PL}}\big(L(z)-L^*\big)$ on $\chi(\Omega)$, with $L^*=\ell^*$.
In that case, for any $\eta\in(0,1/\beta]$ the GGD iterates of \Cref{thm:O1k} satisfy
\[
\ell(x_N)-\ell(x^*)\le (1-\eta\mu_{\mathrm{PL}})^N\big(\ell(x_0)-\ell(x^*)\big),
\qquad 1\le N<\tau_\Omega.
\]
\end{proposition}

\begin{proof}
By \Cref{prop:isometry}, $\dd\chi_x(\grad_g\ell(x))=\nabla L(z)$ with $\norm{\grad_g\ell(x)}_x=\|\nabla L(z)\|$
at $z=\chi(x)$, and $\ell(x)=L(z)$, $\ell^*=L^*$. The two PL inequalities are therefore the same
inequality written in the two isometric coordinate systems, which gives the equivalence.
For the rate, geodesic $\beta$-smoothness is equivalent to the $\beta$-quadratic upper bound for $L$
on $\chi(\Omega)$ by \Cref{prop:convexity-equivalence}(ii); the descent lemma for a $\beta$-smooth
function with step $\eta\le 1/\beta$ gives
$L(z_{k+1})-L^*\le L(z_k)-L^*-\tfrac{\eta}{2}\|\nabla L(z_k)\|^2$, and the PL inequality on $L$ bounds
$\tfrac{\eta}{2}\|\nabla L(z_k)\|^2\ge \eta\mu_{\mathrm{PL}}(L(z_k)-L^*)$, whence
$L(z_{k+1})-L^*\le(1-\eta\mu_{\mathrm{PL}})(L(z_k)-L^*)$
(this is the classical argument of Polyak \cite{Polyak1963}; see also
\cite{KarimiNutiniSchmidt2016}). The conclusion transfers %
verbatim through $\ell(x_k)=L(z_k)$ for $k<\tau_\Omega$.
\end{proof}

\begin{remark}[PL reaches beyond geodesic convexity]
\label{rem:PL-nonconvex}
Unlike \Cref{thm:GGD-linear}, \Cref{cor:PL} does not require geodesic convexity of $\ell$, only
geodesic $\beta$-smoothness. This widens the framework to charts under which $L$ is non-convex but
PL---most notably overparametrized least squares lifted through $\phi$, where the lifted residual map
is PL on sublevel sets even though the lifted objective is not convex. A verifiable sufficient
condition---PL of $\ell$ plus a uniform lower bound on the singular values of $J_\phi$, with no
convexity of $L$---is given in \Cref{prop:PL-transfer} (\Cref{sec:regularity}). %
Geodesic strong convexity
(\Cref{ass:strong-convex-L}) implies the geodesic PL inequality with $\mu_{\mathrm{PL}}=\mu$, so
\Cref{thm:GGD-linear} is the convex special case of \Cref{cor:PL}.
\end{remark}

\begin{remark}[Universal step size]
\label{rem:universal-step}
Because the chart-to-Euclidean reduction is independent of the choice of first-order method,
universal gradient methods of \cite{Nesterov2015Universal,Lan2015Universal} can be applied
verbatim to $L$ in chart coordinates. The corresponding \emph{universal AGGD} inherits, without
analytic rework, the optimal interpolated rate $\mathcal O(1/N^{(1+3\nu)/2})$ when $\nabla L$ is
$\nu$-H\"older continuous on $\chi(\Omega)$ ($\nu\in[0,1]$), and adapts to the unknown smoothness
modulus through a backtracking line search on a single smoothness constant. In particular, when
$\beta$ is unknown or only locally finite, this provides a practical alternative to the fixed
step $1/\beta$ of \Cref{alg:AGGD}.
\end{remark}

\section{The positive orthant as a global-lift case}
\label{sec:orthant-global}

The positive orthant is the distinguished global case of the paper.
Unlike the general chart-local theory, the square lift extends to all of $\mathbb{R}^n$ and removes the exit-time restriction from the discrete analysis.

\begin{example}[The positive orthant via the scaled square map]
\label{ex:orthant-square}
Let
\[
U=\mathbb{R}_{++}^n,
\qquad
\overline U=\mathbb{R}_{+}^n,
\]
and define
\[
\phi:\mathbb{R}^n\to \overline U,
\qquad
\phi(z)=\frac{z^{\odot 2}}{4}
=
\left(\frac{z_1^2}{4},\dots,\frac{z_n^2}{4}\right).
\]
Then $\phi$ is a smooth surjection onto $\overline U$. Restricting to
$V=\mathbb{R}_{++}^n$,
the map $\phi|_V:V\to U$ is a diffeomorphism with inverse
$\chi(x)=2\sqrt{x}$.

This square-type parametrization is closely related to the reparametrization viewpoint for non-negative least squares studied in \cite{ChouMalyVerdunCostaMirandola2025}. The viewpoint here is different: rather than solving the problem in the ambient parameter space, we use $\phi$ to induce a pullback metric on the original feasible set and to define optimization steps intrinsically as geodesics in $U$.

Since
\[
J_{\chi}(x)=\diag\!\Big(\frac{1}{\sqrt{x_1}},\dots,\frac{1}{\sqrt{x_n}}\Big),
\]
the induced metric is
\[
G(x)=J_{\chi}(x)^\top J_{\chi}(x)
=
\diag\!\Big(\frac{1}{x_1},\dots,\frac{1}{x_n}\Big).
\]
Hence the natural gradient is
\[
\grad_g \ell(x)
=
G(x)^{-1}\nabla\ell(x)
=
\diag(x_1,\dots,x_n)\,\nabla\ell(x),
\]
and the corresponding natural-gradient flow is
$\dot x=-\diag(x_1,\dots,x_n)\,\nabla\ell(x)$.

The Riemannian canonical divergence is
\[
\Div_{\mathrm{R}}(x\Vert y)
=
\frac12\,\dist_g(x,y)^2
=
2\sum_{i=1}^n(\sqrt{x_i}-\sqrt{y_i})^2.
\]

Because $\chi$ is an isometry, geodesics are obtained by squaring affine lines in $z$:
$x_i(t)=(a_i t+b_i)^2/4$.

If $L(z)=\ell(\phi(z))=\ell(z^{\odot 2}/4)$, then
$\partial_{z_i}L(z)=\frac{z_i}{2}\,\partial_i\ell(x)$ for $x=z^{\odot 2}/4$,
and one step of GGD becomes
\[
x_{k+1,i}
=
x_{k,i}\left(1-\frac{\eta_k}{2}\,\partial_i\ell(x_k)\right)^2.
\]
If $1-\frac{\eta_k}{2}\,\partial_i\ell(x_k)>0$ for all $i$,
then $z_{k+1}\in V$ and the update is exactly the interior geodesic step. Without this condition, the iterate still satisfies $x_{k+1}\in\overline U$ by construction.
\end{example}

\begin{remark}[Comparison with entropic mirror descent on the orthant]
On $\mathbb{R}_{++}^n$, mirror descent with the separable entropy
$\psi(x)=\sum_{i=1}^n (x_i\log x_i-x_i)$
has Hessian metric
$\nabla^2\psi(x)=\diag(1/x_1,\dots,1/x_n)$,
which coincides with the pullback metric induced above. Its dual update is
$x_{k+1,i}^{\mathrm{MD}} = x_{k,i}\exp(-\eta_k\,\partial_i\ell(x_k))$,
whereas the present GGD step is
$x_{k+1,i}^{\mathrm{GGD}} = x_{k,i}(1-\frac{\eta_k}{2}\,\partial_i\ell(x_k))^2$.
Thus, both methods are first-order consistent with the same natural-gradient flow, but they are different discrete retractions of that flow.
Since the metrics coincide, the difference between GGD and entropic mirror descent lies entirely in the \emph{connection} along which the step is taken.
The Levi--Civita geodesic of $g$, $x_i(t)=(a_it+b_i)^2/4$, reaches a face $\{x_i=0\}$ in finite time and is reflected by it;
the $e$-geodesic of the dually flat entropic structure, $x_i(t)=x_i(0)e^{ta_i}$, is the curve followed by the mirror-descent step and never reaches the face;
the $m$-geodesic, the Euclidean segment $x(0)+ta$, leaves $\overline U$ in finite time.
This is why the boundary behavior of the two methods differs even though their first-order flows agree (see also \Cref{sec:ggd-vs-mgd}).
\end{remark}

\subsection{The orthant as a special global-lift case}
\label{sec:orthant-global-lift}

The positive orthant enjoys a special feature that does not hold in general:
the square map extends globally to $\mathbb{R}^n$, and sign changes in the ambient variables
are absorbed by the map $\phi(z)=z^{\odot 2}/4$.
As a consequence, the chart-local exit-time restriction can be replaced by sublevel-localized
convexity, monotonicity, and curvature conditions on $\ell$ itself, valid in particular on $S_0$ for
GGD with reflection and globally on $\mathbb{R}^n$ in the special cases identified in
\Cref{rem:orthant-hypotheses}.
The translation between conditions on $\ell$ and properties of the lift is the following elementary
identity.

\begin{lemma}[Convexity and smoothness of the square lift from data on $\ell$]
\label{lem:orthant-lift-data}
Let $B\subseteq\mathbb{R}^n$ be open, set $X_B\coloneqq\{z^{\odot 2}/4:\ z\in B\}\subseteq\mathbb{R}_+^n$,
and assume $\ell$ is $C^2$ on an open set containing $X_B$.
Then, for $z\in B$ and $x=z^{\odot 2}/4$,
\begin{equation}
\nabla^2L(z)
=
\frac14\,\diag(z)\,\nabla^2\ell(x)\,\diag(z)
+
\frac12\,\diag\!\big(\nabla\ell(x)\big),
\label{eq:orthant-hessian}
\end{equation}
and
$\opnorm{\tfrac14\diag(z)\,\nabla^2\ell(x)\,\diag(z)}
=\opnorm{\diag(\sqrt{x})\,\nabla^2\ell(x)\,\diag(\sqrt{x})}$.
Consequently:
\begin{enumerate}[label=(\alph*),leftmargin=1.2cm]
\item if $\nabla^2\ell(x)\succeq 0$ and $\nabla\ell(x)\ge 0$ componentwise for every $x\in X_B$,
then $L$ is convex on every convex subset of $B$;
\item if, moreover,
\[
\beta_\ell
\coloneqq
\sup_{x\in X_B}
\Big(
\opnorm{\diag(\sqrt{x})\,\nabla^2\ell(x)\,\diag(\sqrt{x})}
+\tfrac12\,\norm{\nabla\ell(x)}_\infty
\Big)
<\infty,
\]
then $L$ is $\beta_\ell$-smooth on every convex subset of $B$.
\end{enumerate}
Both hypotheses concern $\ell$ alone on the region $X_B\subseteq\overline U$.
\end{lemma}

\begin{proof}
From $\partial_{z_i}L(z)=\frac{z_i}{2}\,\partial_i\ell(x)$ with $x=z^{\odot 2}/4$, a second
differentiation gives %
\[
\partial_{z_j}\partial_{z_i}L(z)
=\frac{z_iz_j}{4}\,\partial^2_{ij}\ell(x)+\frac{\delta_{ij}}{2}\,\partial_i\ell(x),
\]
which is \eqref{eq:orthant-hessian}.
Writing $z_i=s_i\,2\sqrt{x_i}$ with $s_i\in\{\pm1\}$ gives
\[
\tfrac14\diag(z)\,\nabla^2\ell\,\diag(z)=\diag(s)\,\diag(\sqrt{x})\,\nabla^2\ell\,\diag(\sqrt{x})\,\diag(s), %
\]
a conjugation by the orthogonal matrix $\diag(s)$, which preserves both positive semidefiniteness
and the operator norm.
Under (a) both terms of \eqref{eq:orthant-hessian} are positive semidefinite, hence
$\nabla^2L\succeq 0$ on $B$ and $L$ is convex on convex subsets;
under (b), $\opnorm{\nabla^2L(z)}\le\beta_\ell$, hence $\nabla L$ is
$\beta_\ell$-Lipschitz on convex subsets.
\end{proof}

\begin{lemma}[Transfer identity for the square lift]
\label{lem:orthant-star}
Let $z,z^\star\in\mathbb{R}_+^n$, $x=z^{\odot2}/4$, $x^\star=(z^\star)^{\odot2}/4$, i.e.\ $z=2\sqrt x$, $z^\star=2\sqrt{x^\star}$. Then
\begin{equation}
\inner{\nabla L(z)}{z-z^\star}
=
\inner{\nabla\ell(x)}{x-x^\star}
+
\sum_{i=1}^n\partial_i\ell(x)\big(\sqrt{x_i}-\sqrt{x^\star_i}\big)^2 .
\label{eq:orthant-star}
\end{equation}
In particular, if $\ell$ is convex on $\mathbb{R}_+^n$, then
$L(z)-L(z^\star)\le\inner{\nabla L(z)}{z-z^\star}$ holds whenever
\begin{equation}
\sum_{i=1}^n\partial_i\ell(x)\big(\sqrt{x_i}-\sqrt{x^\star_i}\big)^2\ \ge\ 0 .
\label{eq:orthant-sign}
\end{equation}
Condition (a) of \Cref{lem:orthant-lift-data} implies \eqref{eq:orthant-sign} for every $x^\star$, but \eqref{eq:orthant-sign} is a single scalar inequality that may hold with negative gradient components.
\end{lemma}

\begin{proof}
This is \Cref{lem:star-transfer} for $\phi_i(z)=z_i^2/4$: the remainder is $R_{\phi,i}(z,z^\star)=(z^\star_i-z_i)^2/4=(\sqrt{x^\star_i}-\sqrt{x_i})^2$ since $z,z^\star\ge0$.
Directly: $\partial_{z_i}L(z)(z_i-z^\star_i)=\partial_i\ell(x)\big(2x_i-2\sqrt{x_ix_i^\star}\big)$ and
$2x_i-2\sqrt{x_ix_i^\star}-(x_i-x^\star_i)=(\sqrt{x_i}-\sqrt{x^\star_i})^2$.
\end{proof}

\begin{theorem}[No exit-time restriction under the global orthant lift, including boundary minimizers]
\label{thm:orthant-no-exit}
Consider the setting of Example~\ref{ex:orthant-square}. Assume that
$\ell:\mathbb{R}_+^n\to\mathbb{R}$
is well-defined and continuous on the closed orthant, bounded below, and define the global lifted objective
\[
L(z)\coloneqq \ell\!\left(\frac{z^{\odot 2}}{4}\right),
\qquad z\in\mathbb{R}^n.
\]
Let $x_0\in \mathbb{R}_{++}^n$, set
$z_0=2\sqrt{x_0}$ and $D_\chi(x,y)=\frac12\|2\sqrt{x}-2\sqrt{y}\|^2$,
and let
\begin{equation}
\label{eq:orthant-sublevel}
S_0\coloneqq \{z\in\mathbb{R}^n:\ L(z)\le L(z_0)\}
=\phi^{-1}\big(\{x\in\mathbb{R}_+^n:\ \ell(x)\le\ell(x_0)\}\big),
\end{equation}
the lift of the sublevel set of $\ell$ in the original variables. %
Note that $S_0$ is symmetric under componentwise reflection: $z\in S_0\Leftrightarrow |z|\in S_0$,
since $L$ depends only on $z^{\odot 2}$.

\begin{enumerate}[label=(\roman*),leftmargin=1.2cm]
\item \textbf{GGD with reflection (sublevel-localized hypotheses on $\ell$).}
Suppose $\ell$ is convex on $\mathbb{R}_+^n$ and that there is a convex open set $\widehat S_0\supseteq S_0$, closed under
$z\mapsto z-\eta\nabla L(z)$ for the step sizes considered below, such that condition
(b) of \Cref{lem:orthant-lift-data} holds on
$\widehat X_0\coloneqq\{z^{\odot 2}/4:\ z\in\widehat S_0\}$;
write $\beta\coloneqq\beta_\ell$ for the resulting smoothness constant.
Suppose moreover that, for the minimizer $x^*$ below, the weighted sign condition \eqref{eq:orthant-sign} holds at every iterate,
\[
\text{(a$'$)}\qquad
\sum_{i=1}^n\partial_i\ell(x_k)\big(\sqrt{x_{k,i}}-\sqrt{x^*_i}\big)^2\ \ge\ 0
\qquad\text{for all }k\ge0;
\]
condition (a) of \Cref{lem:orthant-lift-data} on $\widehat X_0$ is sufficient for (a$'$) and for the convexity of $\ell$.
For step size $\eta\in(0,1/\beta]$, define the raw ambient step
$r_k=z_k-\eta \nabla L(z_k)$,
and then define the primal and chart iterates by
$x_{k+1}=r_k^{\odot 2}/4$ and $z_{k+1}=|r_k|$
(componentwise absolute value).
Equivalently,
$x_{k+1,i} = x_{k,i}(1-\frac{\eta}{2}\,\partial_i\ell(x_k))^2$.
Then, for every minimizer $x^*\in \argmin_{x\in \mathbb{R}_+^n}\ell(x)$ such that $z^*=2\sqrt{x^*}\in\widehat S_0$, and every $N\ge 1$,
\[
\ell(x_N)-\ell(x^*)
\le
\frac{D_\chi(x^*,x_0)}{\eta N}.
\]

\item \textbf{AGGD under a global hypothesis on $\ell$.}
Suppose there is an open convex set $\widehat\Omega\subseteq\mathbb{R}^n$
that contains $z_0$, $z^*=2\sqrt{x^*}$, and all the accelerated iterates $\{z_k,y_k\}_{k\ge 0}$
defined below, and such that conditions (a)--(b) of \Cref{lem:orthant-lift-data} hold on
$\{z^{\odot 2}/4:\ z\in\widehat\Omega\}$, with smoothness constant $\beta\coloneqq\beta_\ell$.
Initialize
$z_0=y_0=2\sqrt{x_0}$, $t_0=1$,
and define the accelerated ambient iterates by
\begin{equation}
\begin{aligned}
z_{k+1} &= y_k-\frac{1}{\beta}\nabla L(y_k),\\
t_{k+1} &= \frac{1+\sqrt{1+4t_k^2}}{2},\\
y_{k+1} &= z_{k+1}+\frac{t_k-1}{t_{k+1}}(z_{k+1}-z_k).
\end{aligned}
\label{eq:orthant-aggd-global}
\end{equation}
Set $x_k=z_k^{\odot 2}/4$ and $u_k=y_k^{\odot 2}/4$.
Then $x_k,u_k\in\mathbb{R}_{+}^n$ for all $k\ge 0$, and for every minimizer
$x^*\in\argmin_{x\in \mathbb{R}_+^n}\ell(x)$ with $z^*\in\widehat\Omega$ and every $N\ge 1$,
\[
\ell(x_N)-\ell(x^*)
\le
\frac{4\beta\,D_\chi(x^*,x_0)}{(N+1)^2}.
\]
\end{enumerate}
\end{theorem}

\begin{proof}
By \Cref{lem:orthant-lift-data}, condition (b) implies that $L$ is $\beta$-smooth on $\widehat S_0$ in case (i), and conditions (a)--(b) imply that it is convex and $\beta$-smooth on $\widehat\Omega$ in case (ii).
In case (i) convexity of the lift is not needed: by \Cref{lem:orthant-star}, convexity of $\ell$ together with (a$'$) gives the one-point inequality
$L(z_k)-L(z^*)\le\inner{\nabla L(z_k)}{z_k-z^*}$ at every iterate, and this is the only form in which convexity enters the $O(1/k)$ argument (\Cref{rem:star-suffices}). %
We prove the two statements separately.

\smallskip
\noindent\emph{Proof of (i).}
Let $x^*\in \argmin_{x\in\mathbb{R}_+^n}\ell(x)$ and set
$z^*=2\sqrt{x^*}\in \mathbb{R}_+^n\cap\widehat S_0$.
Then for every $z\in\mathbb{R}^n$,
$L(z) = \ell(z^{\odot 2}/4) \ge \ell(x^*) = L(z^*)$,
so $z^*$ minimizes $L$ over $\widehat S_0$.

Since
$\partial_{z_i}L(z)=\frac{z_i}{2}\,\partial_i\ell(x)$ for $x=z^{\odot 2}/4$,
we have
$r_{k,i}=z_{k,i}(1-\frac{\eta}{2}\,\partial_i\ell(x_k))$,
hence
$x_{k+1,i}=r_{k,i}^2/4 = x_{k,i}(1-\frac{\eta}{2}\,\partial_i\ell(x_k))^2$.
By construction, $z_{k+1}=|r_k|$.

\emph{Iterates stay in $S_0$.}
By induction. Initially $z_0\in S_0$. Suppose $z_k\in S_0$. Since $\widehat S_0$ is closed under
the gradient step and contains $S_0$, we have $r_k=z_k-\eta\nabla L(z_k)\in\widehat S_0$.
The Euclidean descent lemma (\Cref{lem:descent-lemma}) applied at $z_k\in\widehat S_0$ with
$\eta\le 1/\beta$ gives
$L(r_k)\le L(z_k)\le L(z_0)$,
i.e.,\ $r_k\in S_0$. Since $S_0$ is symmetric under reflection,
$z_{k+1}=|r_k|\in S_0\subseteq \widehat S_0$.

For every $a\in\mathbb{R}$ and $b\ge 0$,
$||a|-b|\le |a-b|$
(triangle inequality applied componentwise yields $\|z_{k+1}-z^*\|=\||r_k|-z^*\|\le \|r_k-z^*\|$).
Moreover,
$L(z_{k+1})=L(|r_k|)=L(r_k)$
because $L$ depends only on $z^{\odot 2}$.

Since $z_k$ and $r_k$ both lie in $\widehat S_0$, the descent lemma gives
$L(r_k)\le L(z_k)-\frac{\eta}{2}\|\nabla L(z_k)\|^2$ for $\eta\le1/\beta$,
while $z_k,z^*\in\mathbb{R}_+^n$ and (a$'$) give, through \Cref{lem:orthant-star},
$L(z_k)-L(z^*)\le\inner{\nabla L(z_k)}{z_k-z^*}$.
Expanding $\|r_k-z^*\|^2=\|z_k-z^*\|^2-2\eta\inner{\nabla L(z_k)}{z_k-z^*}+\eta^2\|\nabla L(z_k)\|^2$ and combining the two inequalities yields the
standard Euclidean gradient-descent estimate for the raw step, %
\[
2\eta\big(L(r_k)-L(z^*)\big)
\le
\|z_k-z^*\|^2-\|r_k-z^*\|^2.
\]
Using the two observations above, we obtain
\[
2\eta\big(L(z_{k+1})-L(z^*)\big)
\le
\|z_k-z^*\|^2-\|z_{k+1}-z^*\|^2.
\]
Summing from $k=0$ to $N-1$ and using monotonicity of $L(z_k)$ yields
$L(z_N)-L(z^*) \le \|z_0-z^*\|^2/(2\eta N)$.
Since $L(z_k)=\ell(x_k)$ and $D_\chi(x^*,x_0)=\frac12\|z^*-z_0\|^2$,
the conclusion follows.

\smallskip
\noindent\emph{Proof of (ii).}
Let $x^*\in \argmin_{x\in\mathbb{R}_+^n}\ell(x)$ and choose $z^*=2\sqrt{x^*}\in \mathbb{R}_+^n$.
As above, $z^*$ minimizes $L$ on $\widehat\Omega$.
Since by hypothesis $L$ is convex and $\beta$-smooth on $\widehat\Omega$, which is convex
and contains all the iterates $z_k,y_k$ as well as $z^*$, the standard Euclidean accelerated gradient
estimate applies to the sequence $\{z_k\}$ generated by
\eqref{eq:orthant-aggd-global}. Therefore,
\[
L(z_N)-L(z^*)
\le
\frac{2\beta\,\|z_0-z^*\|^2}{(N+1)^2},
\qquad N\ge 1.
\]
Using $D_\chi(x^*,x_0)=\frac12\|z^*-z_0\|^2$, the result follows.
\end{proof}

\begin{remark}[Verifiability and sharpness of the hypotheses on $\ell$]
\label{rem:orthant-hypotheses}
The hypotheses of \Cref{thm:orthant-no-exit} are intentionally local, because the
natural-looking global requirement ``$L$ convex and $\beta$-smooth on $\mathbb{R}^n$''
fails for many natural choices of $\ell$, and identity \eqref{eq:orthant-hessian} shows exactly why:
convexity of the lift requires
$\frac14\diag(z)\nabla^2\ell\,\diag(z)+\frac12\diag(\nabla\ell)\succeq 0$,
so negative gradient components of $\ell$ can destroy convexity of $L$ near the
coordinate axes even when $\ell$ is strongly convex.
For instance, if $\ell(x)=\tfrac{q}{2}(x-x^*)^2$ with $q,x^*>0$, then
$L''(z)=\tfrac{q}{2}(\tfrac{3z^2}{4}-x^*)$,
which is negative on $z^2<4x^*/3$---precisely the region where $\ell'(x)=q(x-x^*)<0$.
The componentwise sign condition $\nabla\ell\ge 0$ in \Cref{lem:orthant-lift-data}(a) is therefore
the simple sufficient form of the sharp pointwise condition above; it is not necessary, since
negative gradient components can be compensated by curvature away from the axes.

The scope of condition (a) should be stated plainly.
If $\nabla\ell\ge0$ on the whole sublevel set $X_0=\{x\in\mathbb{R}_+^n:\ \ell(x)\le\ell(x_0)\}$, then for every $x\in X_0$ the function $t\mapsto\ell((1-t)x)$ has derivative $-\inner{\nabla\ell((1-t)x)}{x}\le0$ for as long as $(1-t)x\in X_0$, hence on all of $[0,1]$, and $\ell(0)\le\ell(x)$: the origin is a minimizer.
Condition (a) on $\widehat X_0$ therefore covers exactly the problems that are minimized at the vertex of the orthant (possibly together with other points).
Statement (ii), which requires (a), is restricted to that case; minimizers on other faces are reached in statement (i) only through the weaker condition (a$'$), and, without any sign condition, through \Cref{thm:orthant-kl}.

For statement (i) the relevant condition is the weighted sign condition (a$'$), which is strictly weaker than convexity of $L$: it is one scalar inequality per iterate, with weights $(\sqrt{x_{k,i}}-\sqrt{x_i^*})^2$ that vanish on the coordinates already at their optimal value.
Convexity of $\ell$ alone does not imply it, however. In the example above with $q=1$, $x^*=1$ (an interior minimizer), \eqref{eq:orthant-star} gives
\[
\inner{\nabla L(z)}{z-z^*}-\big(\ell(x)-\ell(x^*)\big)=\tfrac12(t-1)^2(t+1)(3t-1),\qquad t=\sqrt x,
\]
which is negative for $x<1/9$: the one-point inequality fails there although $\ell$ is strongly convex.
The situation is more favorable for boundary minimizers, which are the case of interest: by the KKT conditions, $\nabla\ell(x^*)\ge0$ with $\partial_i\ell(x^*)=0$ whenever $x_i^*>0$, so under strict complementarity the sum in (a$'$) is, near $x^*$, dominated by the non-negative terms of the active coordinates, while the interior coordinates contribute $o\big((\sqrt{x_{k,i}}-\sqrt{x^*_i})^2\big)$.
We do not turn this observation into a sufficient condition for (a$'$) along the whole trajectory: \Cref{thm:orthant-kl} below dispenses with the sign condition altogether, by replacing the chart distance with the Kullback--Leibler divergence as Lyapunov function.

For statement (i), the sublevel $S_0$ is bounded whenever $\ell$ is coercive on the orthant, and
then $\widehat S_0$ can be any bounded convex open set containing $S_0$; closedness under the gradient
step need not be assumed, because it is only used at points of $S_0$, where it is automatic.
Indeed, for $z\in S_0$ and $t\in[0,1/\beta]$, the descent lemma gives $L(z-t\nabla L(z))\le L(z)$ for as
long as the segment from $z$ to $z-t\nabla L(z)$ stays in $\widehat S_0$, so the segment stays in the
compact set $S_0\subset\widehat S_0$ and cannot reach the boundary of $\widehat S_0$.
As noted in \Cref{rem:orthant-kl-reading}(3), under this step restriction the reflection is inactive.
For statement (ii), Nesterov-type acceleration is not monotone, and the assumption that
(a)--(b) hold on a convex region containing all accelerated iterates is genuinely
stronger than (i). It does hold globally in special cases of practical interest, such as
$\ell(x)=c^\top x+d$ on the orthant with $c\in\mathbb{R}_+^n$ (yielding a separable quadratic
$L$ with non-negative coefficients), and more generally when $\ell$ is a sum of an affine
function with non-negative gradient on the orthant and terms whose lift remains convex on
$\mathbb{R}^n$.
\end{remark}

\begin{remark}[Why boundary minimizers are accessible in the orthant]
The strengthening from $x^*\in U$ to $x^*\in\overline U=\mathbb{R}_+^n$ is specific to the global square lift.
Every boundary minimizer $x^*\in\mathbb{R}_+^n$ admits a finite Euclidean lift
$z^*=2\sqrt{x^*}\in\mathbb{R}^n$, and the global objective $L(z)=\ell(z^{\odot 2}/4)$ can be minimized directly on all of $\mathbb{R}^n$.
Thus the boundary does not appear as a singular limit in the lifted space.
\end{remark}

\subsection{A global rate under convexity and smoothness of \texorpdfstring{$\ell$}{l} alone}
\label{sec:orthant-kl}

\Cref{thm:orthant-no-exit} measures progress in the chart distance $\|z_k-z^*\|$, and this choice is what forces the sign conditions (a) and (a$'$): by \eqref{eq:orthant-star}, the chart distance is guaranteed to decrease along the iteration only when the weighted sum in \eqref{eq:orthant-sign} is non-negative.
The obstruction is removed by keeping the algorithm and changing the Lyapunov function.
The metric $g=\diag(1/x_i)$ of \Cref{ex:orthant-square} is also the Hessian metric of the entropy $\psi(x)=\sum_i(x_i\log x_i-x_i)$, whose Bregman divergence is the generalized Kullback--Leibler divergence
\begin{equation}
\mathrm{KL}(y\Vert x)\coloneqq\sum_{i=1}^n\Big(x_i-y_i+y_i\log\frac{y_i}{x_i}\Big),
\qquad y\in\R_+^n,\ x\in\R_{++}^n,
\label{eq:gen-KL}
\end{equation}
with the convention $0\log0=0$; it is finite for every $y$ in the closed orthant.
In continuous time the role of this divergence is classical \cite{AlvarezBolteBrahic2004}: along the natural-gradient flow $\dot x_i=-x_i\,\partial_i\ell(x)$,
\[
\frac{\dd}{\dd t}\,\mathrm{KL}(x^*\Vert x(t))
=\sum_i\Big(1-\frac{x_i^*}{x_i}\Big)\dot x_i
=-\inner{\nabla\ell(x)}{x-x^*}
\le-\big(\ell(x)-\ell(x^*)\big)
\]
for convex $\ell$ and any minimizer $x^*\in\R_+^n$, which gives $\ell(x(t))-\ell(x^*)\le\mathrm{KL}(x^*\Vert x(0))/t$ by the Lyapunov argument of \Cref{cor:O1t-breg}, with no sign condition and with $x^*$ possibly on the boundary.
The next theorem is the discrete counterpart for the geodesic step.

\begin{theorem}[Global $O(1/k)$ rate for GGD on the orthant under convexity of $\ell$]
\label{thm:orthant-kl}
Let $\ell:\R^n\to\R$ be convex and differentiable with $\Lambda$-Lipschitz gradient, let $x_0\in\R_{++}^n$, and assume that the sublevel set
$X_0\coloneqq\{x\in\R_+^n:\ \ell(x)\le\ell(x_0)\}$
is bounded. Set
\[
R_0\coloneqq\sup_{x\in X_0}\norm{x}_\infty,
\qquad
G_0\coloneqq\sup_{x\in X_0}\norm{\nabla\ell(x)}_\infty,
\qquad
\beta_0\coloneqq\max\{G_0,\,4\Lambda R_0\},
\]
fix a step size $\eta\in(0,1/\beta_0]$, and let $(x_k)$ be the GGD iterates of \Cref{ex:orthant-square},
\begin{equation}
x_{k+1,i}=x_{k,i}\Big(1-\frac{\eta}{2}\,\partial_i\ell(x_k)\Big)^2,
\qquad i=1,\dots,n .
\label{eq:orthant-ggd-plain}
\end{equation}
Write $\ell^*\coloneqq\min_{\R_+^n}\ell$, $\Delta_k\coloneqq\ell(x_k)-\ell^*$, and
$D(x)^2\coloneqq\sum_ix_i\,\partial_i\ell(x)^2=\norm{\grad_g\ell(x)}_x^2$.
Then:
\begin{enumerate}[label=(\roman*),leftmargin=1.2cm]
\item \textup{(No exit, no reflection.)} $x_k\in\R_{++}^n\cap X_0$ for every $k$, and the raw chart step $r_k=z_k-\eta\nabla L(z_k)$ has positive components. Every iteration is therefore the exact Levi--Civita geodesic step \eqref{eq:GGD}.
\item \textup{(Descent.)} $\Delta_{k+1}\le\Delta_k-\frac{\eta}{2}D(x_k)^2$ for every $k$; hence $\sum_{k\ge0}D(x_k)^2\le2\Delta_0/\eta$.
\item \textup{(Rate.)} For every minimizer $x^*\in\argmin_{\R_+^n}\ell$ and every $N\ge1$,
\[
\ell(x_N)-\ell^*
\le
\frac{\mathrm{KL}(x^*\Vert x_0)+\frac{\eta}{2}\Delta_0}{\eta\,\big(1-\eta\Lambda\norm{x^*}_\infty\big)\,N}
\le
\frac{4\,\mathrm{KL}(x^*\Vert x_0)+2\eta\Delta_0}{3\,\eta N}.
\]
\item \textup{(Convergence of the iterates.)} The sequence $(x_k)$ converges to a minimizer of $\ell$ on $\R_+^n$.
\end{enumerate}
No sign condition on $\nabla\ell$ is required, and the minimizers may lie on any face of the orthant.
\end{theorem}

\begin{proof}
The set $X_0$ is compact, so $\ell^*$ is attained, $G_0<\infty$, and every minimizer lies in $X_0$; in particular $\norm{x^*}_\infty\le R_0$.

\smallskip
\noindent\emph{Proof of (i) and (ii).}
We show by induction that $x_k\in\R_{++}^n\cap X_0$.
Let $x=x_k\in\R_{++}^n\cap X_0$, $g=\nabla\ell(x)$, $a_i=\frac{\eta}{2}g_i$, and $x^+=x_{k+1}$.
Since $\eta\norm{g}_\infty\le\eta\,G_0\le1$, we have $|a_i|\le\frac12$ and $1-a_i\in[\frac12,\frac32]$.
Hence $x^+\in\R_{++}^n$, and the raw chart step $r_{k,i}=z_{k,i}(1-a_i)$ is positive.
Moreover $x_i^+-x_i=x_i(a_i^2-2a_i)=-\eta\,x_ig_i\big(1-\frac{\eta}{4}g_i\big)$ with $1-\frac{\eta}{4}g_i\in[\frac34,\frac54]$, so that
\[
\inner{g}{x^+-x}\le-\frac34\,\eta\,D(x)^2,
\qquad
\norm{x^+-x}^2\le\frac{25}{16}\,\eta^2\sum_ix_i^2g_i^2\le\frac{25}{16}\,\eta^2\norm{x}_\infty D(x)^2 .
\]
By the descent lemma for $\ell$ and $\eta\Lambda\norm{x}_\infty\le\eta\Lambda R_0\le\frac14$,
\[
\ell(x^+)\le\ell(x)+\inner{g}{x^+-x}+\frac{\Lambda}{2}\norm{x^+-x}^2
\le\ell(x)-\eta\Big(\frac34-\frac{25}{128}\Big)D(x)^2
\le\ell(x)-\frac{\eta}{2}D(x)^2 .
\]
In particular $x^+\in X_0$, which closes the induction; summing the inequality gives the bound on $\sum_kD(x_k)^2$.

\smallskip
\noindent\emph{Proof of (iii).}
Fix a minimizer $x^*$, let $S\coloneqq\{i:\ x_i^*>0\}$, and write $\Psi_k\coloneqq\mathrm{KL}(x^*\Vert x_k)$.
With the notation above,
\[
\Psi_{k+1}-\Psi_k=\sum_i(x_i^+-x_i)-2\sum_{i\in S}x_i^*\log(1-a_i).
\]
The elementary inequality $-\log(1-a)\le a+a^2$, valid for $a\in[-1,\frac12]$, gives
\begin{equation}
\Psi_{k+1}-\Psi_k
\le
-\eta\,\inner{g}{x-x^*}+\frac{\eta^2}{4}D(x)^2+\frac{\eta^2}{2}\sum_{i\in S}x_i^*g_i^2 .
\label{eq:orthant-kl-raw}
\end{equation}
The first term is at most $-\eta\Delta_k$ by convexity of $\ell$.
For the last one, the optimality conditions for $x^*$ on $\R_+^n$ read $\partial_i\ell(x^*)=0$ for $i\in S$ and $\inner{\nabla\ell(x^*)}{y-x^*}\ge0$ for $y\in\R_+^n$; and since $\ell$ is convex with $\Lambda$-Lipschitz gradient on $\R^n$,
\begin{equation}
\norm{\nabla\ell(x)-\nabla\ell(x^*)}^2
\le
2\Lambda\big(\ell(x)-\ell(x^*)-\inner{\nabla\ell(x^*)}{x-x^*}\big)
\le
2\Lambda\Delta_k
\label{eq:cocoercive}
\end{equation}
(see \cite[Theorem 2.1.5]{NesterovBook}; this is the descent lemma applied to $y\mapsto\ell(y)-\inner{\nabla\ell(x^*)}{y}$, which is minimized over $\R^n$ at $x^*$).
Therefore $\sum_{i\in S}x_i^*g_i^2\le\norm{x^*}_\infty\norm{\nabla\ell(x)-\nabla\ell(x^*)}^2\le2\Lambda\norm{x^*}_\infty\Delta_k$, and \eqref{eq:orthant-kl-raw} becomes
\begin{equation}
\Psi_{k+1}-\Psi_k
\le
-\eta\big(1-\eta\Lambda\norm{x^*}_\infty\big)\Delta_k+\frac{\eta^2}{4}D(x_k)^2 .
\label{eq:orthant-kl-step}
\end{equation}
Summing over $k<N$ and using $\Psi_N\ge0$, item (ii), and the monotonicity of $\Delta_k$,
\[
\eta\big(1-\eta\Lambda\norm{x^*}_\infty\big)\,N\,\Delta_N
\le
\Psi_0+\frac{\eta^2}{4}\cdot\frac{2\Delta_0}{\eta},
\]
which is the first bound; the second uses $\eta\Lambda\norm{x^*}_\infty\le\eta\Lambda R_0\le\frac14$.

\smallskip
\noindent\emph{Proof of (iv).}
By \eqref{eq:orthant-kl-step} and (ii), for every minimizer $x^*$ the sequence $\mathrm{KL}(x^*\Vert x_k)-\frac{\eta^2}{4}\sum_{j<k}D(x_j)^2$ is non-increasing and bounded below, so $\mathrm{KL}(x^*\Vert x_k)$ converges.
The sequence $(x_k)$ is bounded; let $\bar x$ be one of its limit points.
By (iii), $\ell(\bar x)=\ell^*$, so $\bar x$ is a minimizer and $\mathrm{KL}(\bar x\Vert x_k)$ converges.
Since $x\mapsto\mathrm{KL}(\bar x\Vert x)$ is continuous at $\bar x$ and vanishes there, the limit is zero along a subsequence, hence along the whole sequence.
Each summand of \eqref{eq:gen-KL} is non-negative and vanishes only when $x_i=\bar x_i$, so $x_k\to\bar x$.
\end{proof}

\begin{remark}[Reading of \Cref{thm:orthant-kl}]
\label{rem:orthant-kl-reading}
(1) \emph{Hypotheses.}
They concern $\ell$ alone and are verifiable: convexity, Lipschitz gradient, and a bounded sublevel set (equivalently, a non-empty bounded solution set).
They hold, for instance, for non-negative least squares, $\ell(x)=\frac12\norm{Bx-b}^2$ with $B$ of full column rank, whatever the face on which the solution lies.
Neither the monotonicity condition (a) nor the trajectory condition (a$'$) of \Cref{thm:orthant-no-exit} is needed.

(2) \emph{Geodesic step, dually flat Lyapunov function.}
The step \eqref{eq:orthant-ggd-plain} is the Levi--Civita geodesic step of $g$, whereas $\mathrm{KL}$ is the canonical divergence of the dually flat structure with the same metric, that is, the Lyapunov function of entropic mirror descent $x_{k+1,i}=x_{k,i}e^{-\eta\partial_i\ell(x_k)}$.
The two steps differ at second order, $(1-a)^2=e^{-2a}\big(1+O(a^2)\big)$, and the term $\frac{\eta^2}{4}D(x_k)^2$ in \eqref{eq:orthant-kl-step} is the price of this mismatch; it is summable because of the descent property (ii).
The sign conditions of \Cref{thm:orthant-no-exit} are therefore a feature of the chart distance as a Lyapunov function, not of the method.
The constant is that of mirror descent: for a minimizer supported on $S$, $\mathrm{KL}(x^*\Vert x_0)$ grows only logarithmically as the coordinates $x_{0,i}$, $i\in S$, tend to zero.

(3) \emph{Reflection.}
Under the step restriction of either theorem the reflection is inactive: in \Cref{thm:orthant-no-exit}(i), $\beta_\ell\ge\frac12\norm{\nabla\ell(x_k)}_\infty$ gives $1-\frac{\eta}{2}\partial_i\ell(x_k)\ge0$, so $|r_k|=r_k$, and here the factors lie in $[\frac12,\frac32]$.
In the regime covered by the theory the orthant is thus a no-exit chart for an elementary reason---the update is multiplicative with non-negative factors---and the iteration is the intrinsic Levi--Civita step at every $k$.
The reflection $z\mapsto|z|$ matters for the longer steps used in practice (\Cref{sec:numerics}), where it keeps the scheme well defined.

(4) \emph{Related analyses.}
Gradient descent on squared variables has been analyzed in the online setting in \cite{AmidWarmuth2020winnow}, where regret bounds matching those of the multiplicative updates are obtained, and the continuous-time equivalence between mirror descent and gradient flow under reparametrization is the subject of \cite{AmidWarmuth2020reparam}.
\Cref{thm:orthant-kl} is an offline statement for general smooth convex objectives.

(5) \emph{Acceleration.}
We have no global analogue of \Cref{thm:orthant-kl} for AGGD: the accelerated global statement remains \Cref{thm:orthant-no-exit}(ii), with the restriction discussed in \Cref{rem:orthant-hypotheses}.
A local accelerated rate at non-degenerate minimizers on arbitrary faces is proved in \Cref{thm:orthant-local-accel}. %
\end{remark}

\subsection{Active-face identification, local linear rate, and local acceleration}
\label{sec:orthant-active-face}

\begin{proposition}[Linear-rate active-face identification for GGD on the orthant]
\label{prop:active-face}
Let $\ell$ be $C^1$ on a neighborhood of $\R_+^n$, and let $(x_k)$ be generated by GGD with reflection,
$z_{k+1}=|z_k-\eta\nabla L(z_k)|$, $x_k=z_k^{\odot2}/4$, with a constant step $\eta>0$.
Suppose that the iterates converge to a minimizer, $x_k\to x^*\in\argmin_{\R_+^n}\ell$; under the hypotheses of
\Cref{thm:orthant-kl} this is item (iv) of that theorem. Let
\[
\mathcal Z\coloneqq\{i:\ x_i^*=0\}
\]
be the active face, and assume \emph{strict complementarity}: $\partial_i\ell(x^*)>0$ for every
$i\in\mathcal Z$. For each coordinate the chart iterate obeys the multiplicative recursion
\begin{equation}
z_{k+1,i}=z_{k,i}\,\Bigl|1-\tfrac{\eta}{2}\,\partial_i\ell(x_k)\Bigr|,
\qquad x_{k+1,i}=\tfrac14 z_{k+1,i}^2 .
\label{eq:active-face-recursion}
\end{equation}
Fix $i\in\mathcal Z$ and assume the step size satisfies $\eta\,\partial_i\ell(x^*)<4$. Then, for every ratio
\[
\rho_i\in\Bigl(\,\Bigl|1-\tfrac{\eta}{2}\,\partial_i\ell(x^*)\Bigr|,\ 1\Bigr),
\]
there exists $K_i\in\mathbb N$ such that
\[
z_{k,i}\le \rho_i^{\,k-K_i}\,z_{K_i,i},
\qquad
x_{k,i}\le \tfrac14\,\rho_i^{\,2(k-K_i)}\,z_{K_i,i}^2,
\qquad k\ge K_i .
\]
That is, every boundary coordinate is driven to zero at a linear rate in the chart and at the squared
rate in the primal variable.
Moreover, $z_{k,i}=0$ for some finite $k$ \emph{only} in the non-generic event
$\partial_i\ell(x_k)=2/\eta$; absent that exact coincidence, $z_{k,i}>0$ for every finite $k$.
\end{proposition}

\begin{proof}
For $k\ge 0$ the reflection step gives $z_{k,i}\ge 0$, and since
$\partial_{z_i}L(z)=\tfrac{z_i}{2}\partial_i\ell(z^{\odot2}/4)$, the raw step is
$r_{k,i}=z_{k,i}\big(1-\tfrac{\eta}{2}\partial_i\ell(x_k)\big)$, whence
$z_{k+1,i}=|r_{k,i}|=z_{k,i}\,|1-\tfrac{\eta}{2}\partial_i\ell(x_k)|$, which is
\eqref{eq:active-face-recursion}.
By $x_k\to x^*$ and continuity of $\nabla\ell$, $\partial_i\ell(x_k)\to\partial_i\ell(x^*)>0$; since
$|1-\tfrac{\eta}{2}\partial_i\ell(x^*)|<\rho_i<1$, we may pick
$\epsilon>0$ with $\partial_i\ell(x^*)-\epsilon>0$ and
$\max\{|1-\tfrac{\eta}{2}(\partial_i\ell(x^*)-\epsilon)|,|1-\tfrac{\eta}{2}(\partial_i\ell(x^*)+\epsilon)|\}\le\rho_i$,
and let $K_i$ be such that $|\partial_i\ell(x_k)-\partial_i\ell(x^*)|\le\epsilon$ for $k\ge K_i$. Then
$|1-\tfrac{\eta}{2}\partial_i\ell(x_k)|\le\rho_i$ for $k\ge K_i$,
and iterating \eqref{eq:active-face-recursion} gives the two bounds; the primal bound uses
$x_{k,i}=z_{k,i}^2/4$. Finally, \eqref{eq:active-face-recursion} shows $z_{k+1,i}=0$ forces a factor
$|1-\tfrac{\eta}{2}\partial_i\ell(x_k)|=0$, i.e.\ $\partial_i\ell(x_k)=2/\eta$.
\end{proof}

\begin{remark}[Geometric, not finite-time, identification: contrast with projection]
\label{rem:active-face-vs-projection}
\Cref{prop:active-face} is weaker than the classical finite-time active-set identification of projected
and proximal gradient methods \cite{BurkeMore1988,HareLewis2004}, and the gap is structural rather than
an artifact of the proof. Projected gradient applies the clipping $x\mapsto[x]_+$, which sets a
coordinate to \emph{exactly} zero once $x_{k,i}-\eta\partial_i\ell(x_k)\le 0$; under strict
complementarity this happens after finitely many steps. The square chart has no such clipping: by
\eqref{eq:active-face-recursion} the boundary coordinates evolve under a smooth multiplicative map and
therefore reach zero only asymptotically (geometrically), never in finite time except in the
non-generic event above. This sharpens the empirical ``boundary-leakage'' observable of
\Cref{subsec:boundary-regime}: GGD drives the leakage down at a coordinatewise linear rate
$|1-\tfrac{\eta}{2}\partial_i\ell(x^*)|$ that is decoupled from the (possibly sublinear) global
function-value rate, but it does not produce exact sparsity in finitely many iterations the way a
projection or a proximal step does.
\end{remark}

\begin{proposition}[Local linear rate on the orthant]
\label{prop:orthant-linear}
In the setting of \Cref{thm:orthant-kl}, assume that the minimizer $x^*$ is unique, that strict complementarity holds, $\partial_i\ell(x^*)>0$ for all $i\in\mathcal Z=\{i:\ x_i^*=0\}$, and that $\ell$ restricted to the face $F\coloneqq\{x\in\R_+^n:\ x_{\mathcal Z}=0\}$ is $\mu$-strongly convex near $x^*$.
Then there exist $c>0$ and $k_0\in\mathbb N$ such that $\Delta_k\le c\,D(x_k)^2$ for $k\ge k_0$, and consequently
\[
\ell(x_k)-\ell^*\le\Big(1-\frac{\eta}{2c}\Big)^{k-k_0}\big(\ell(x_{k_0})-\ell^*\big),
\qquad k\ge k_0 .
\]
\end{proposition}

\begin{proof}
Let $S\coloneqq\{i:\ x_i^*>0\}$, $\gamma\coloneqq\min_{i\in\mathcal Z}\partial_i\ell(x^*)>0$, and $m\coloneqq\frac12\min_{i\in S}x_i^*$ (if $S=\emptyset$ the terms indexed by $S$ below are absent).
By \Cref{thm:orthant-kl}(iv), $x_k\to x^*$, so there is $k_0$ such that, for $k\ge k_0$, $\partial_i\ell(x_k)\ge\gamma/2$ for $i\in\mathcal Z$ and $x_{k,i}\ge m$ for $i\in S$.
Fix such a $k$ and write $x=x_k$, $g=\nabla\ell(x)$, $D=D(x)$. Then:
(a) $\sum_{\mathcal Z}x_ig_i\le\frac2\gamma\sum_{\mathcal Z}x_ig_i^2\le\frac2\gamma D^2$ and $\norm{x_{\mathcal Z}}_1\le\frac2\gamma\sum_{\mathcal Z}x_ig_i\le\frac4{\gamma^2}D^2$;
(b) $\norm{g_S}^2\le\frac1m\sum_Sx_ig_i^2\le D^2/m$;
(c) with $y\coloneqq(x_S,0)\in F$, the identity $\nabla_S\ell(x^*)=0$ and strong convexity on $F$ give $\norm{\nabla_S\ell(y)}\ge\mu\norm{x_S-x_S^*}$, while $\norm{\nabla_S\ell(y)-g_S}\le\Lambda\norm{x_{\mathcal Z}}_1$; hence
$\norm{x_S-x_S^*}\le\mu^{-1}\big(D/\sqrt m+4\Lambda D^2/\gamma^2\big)$.
By convexity,
$\Delta_k\le\inner{g}{x-x^*}=\sum_Sg_i(x_i-x_i^*)+\sum_{\mathcal Z}g_ix_i\le\norm{g_S}\,\norm{x_S-x_S^*}+\frac2\gamma D^2$,
and inserting (a)--(c),
\[
\Delta_k\le\Big(\frac1{\mu m}+\frac2\gamma\Big)D^2+\frac{4\Lambda}{\mu\gamma^2\sqrt m}\,D^3 .
\]
Since $D(x_k)\to D(x^*)=0$, increasing $k_0$ makes the last term at most $D^2$, which gives $\Delta_k\le c\,D(x_k)^2$ with $c=\frac1{\mu m}+\frac2\gamma+1$.
The rate then follows from \Cref{thm:orthant-kl}(ii).
\end{proof}

\paragraph{Acceleration at non-degenerate minimizers.}
\Cref{thm:orthant-kl} has no accelerated counterpart, and \Cref{thm:orthant-no-exit}(ii) is confined to problems minimized at the vertex.
Locally, however, acceleration is available on every face: under the second-order sufficient condition with strict complementarity the lift $L$ is strongly convex near $z^*$, even though $z^*$ lies on the boundary of the chart.
The proof needs the classical one-step estimate for the accelerated method in a form that records where the objective is evaluated.

\begin{lemma}[One-step potential inequality, local form]
\label{lem:local-potential}
Let $f$ be differentiable on an open set $\mathcal O\subseteq\R^n$, let $0<\mu\le\beta$ and $\alpha\coloneqq\sqrt{\mu/\beta}$, and let $z,v\in\R^n$ and $z^\star\in\mathcal O$. Set
\[
y\coloneqq\frac{z+\alpha v}{1+\alpha},
\qquad
z^+\coloneqq y-\frac1\beta\nabla f(y),
\qquad
v^+\coloneqq(1-\alpha)v+\alpha y-\frac{\alpha}{\mu}\nabla f(y),
\]
and assume that $z,y,z^+\in\mathcal O$ and that
\begin{gather*}
f(z^+)\le f(y)-\frac{1}{2\beta}\norm{\nabla f(y)}^2,
\qquad
f(z)\ge f(y)+\inner{\nabla f(y)}{z-y},\\
f(z^\star)\ge f(y)+\inner{\nabla f(y)}{z^\star-y}+\frac\mu2\norm{z^\star-y}^2 .
\end{gather*}
Then, with $\Phi(z,v)\coloneqq f(z)-f(z^\star)+\frac\mu2\norm{v-z^\star}^2$,
\[
\Phi(z^+,v^+)\le(1-\alpha)\,\Phi(z,v).
\]
Moreover $v^+=z+\alpha^{-1}(z^+-z)$, so that the next extrapolated point is
$y^+\coloneqq(z^++\alpha v^+)/(1+\alpha)=z^++\frac{1-\alpha}{1+\alpha}(z^+-z)$.
\end{lemma}

\begin{proof}
Write $g=\nabla f(y)$. Combining the three inequalities with weights $1$, $1-\alpha$, and $\alpha$,
\begin{align*}
f(z^+)-f(z^\star)
\le{}&(1-\alpha)\big(f(z)-f(z^\star)\big)+(1-\alpha)\inner{g}{y-z}+\alpha\inner{g}{y-z^\star}\\
&-\frac{\alpha\mu}{2}\norm{y-z^\star}^2-\frac{1}{2\beta}\norm{g}^2 .
\end{align*}
Since $v^+-z^\star=(1-\alpha)(v-z^\star)+\alpha(y-z^\star)-\frac\alpha\mu g$, convexity of $\norm{\cdot}^2$ and $\alpha^2=\mu/\beta$ give
\begin{align*}
\frac\mu2\norm{v^+-z^\star}^2
\le{}&(1-\alpha)\frac\mu2\norm{v-z^\star}^2+\frac{\alpha\mu}{2}\norm{y-z^\star}^2+\frac{1}{2\beta}\norm{g}^2\\
&-\alpha\inner{g}{(1-\alpha)(v-z^\star)+\alpha(y-z^\star)} .
\end{align*}
Adding the two estimates, the terms in $\norm{y-z^\star}^2$ and $\norm{g}^2$ cancel, and the remaining inner products sum to $(1-\alpha)\inner{g}{(y-z)+\alpha(y-v)}$, which vanishes because $(1+\alpha)y=z+\alpha v$.
The same identity gives $(1-\alpha)v+\alpha y=z+\alpha^{-1}(y-z)$, and $\alpha/\mu=1/(\alpha\beta)$, whence $v^+=z+\alpha^{-1}(z^+-z)$ and the formula for $y^+$.
\end{proof}

\begin{theorem}[Local accelerated linear rate at non-degenerate minimizers]
\label{thm:orthant-local-accel}
Let $\ell$ be $C^2$ on a neighborhood of $\R_+^n$ and let $x^*\in\argmin_{\R_+^n}\ell$, with $S=\{i:\ x_i^*>0\}$ and $\mathcal Z=\{i:\ x_i^*=0\}$.
Assume strict complementarity, $\gamma\coloneqq\min_{i\in\mathcal Z}\partial_i\ell(x^*)>0$, and $\nabla^2_{SS}\ell(x^*)\succeq\mu\,\Id$ with $\mu>0$.
Let $z^*=2\sqrt{x^*}$ and $L(z)=\ell(z^{\odot2}/4)$ for $z\in\R^n$.
\begin{enumerate}[label=(\roman*),leftmargin=1.2cm]
\item \textup{(Non-degeneracy of the lift.)} In the splitting $\R^n=\R^S\times\R^{\mathcal Z}$,
\[
\nabla^2L(z^*)=
\begin{pmatrix}
\diag(\sqrt{x^*_S})\,\nabla^2_{SS}\ell(x^*)\,\diag(\sqrt{x^*_S})&0\\[2pt]
0&\frac12\diag\big(\partial_{\mathcal Z}\ell(x^*)\big)
\end{pmatrix}
\succeq\mu_L\,\Id,
\]
where
\[
\mu_L\coloneqq\min\Big\{\mu\min_{i\in S}x_i^*,\ \frac\gamma2\Big\}.
\]
Consequently there are $r>0$ and $\beta_r<\infty$ such that $\frac{\mu_L}{2}\,\Id\preceq\nabla^2L(z)\preceq\beta_r\,\Id$ for all $z$ in the ball $B(z^*,r)$.
\item \textup{(GGD.)} If $\norm{z_0-z^*}<r$ and $\eta\in(0,1/\beta_r]$, the iterates $z_{k+1}=z_k-\eta\nabla L(z_k)$ remain in $B(z^*,r)$ and
$\norm{z_k-z^*}\le(1-\eta\mu_L/2)^k\norm{z_0-z^*}$.
\item \textup{(AGGD.)} Let $\kappa\coloneqq2\beta_r/\mu_L$, and run \eqref{eq:aggd-strong} with $\beta=\beta_r$ and this value of $\kappa$ from $z_0=y_0$ with $\norm{z_0-z^*}<r/(2\sqrt{1+\kappa})$.
Then $z_k,y_k\in B(z^*,r)$ for all $k$ and, with $x_k=z_k^{\odot2}/4\in\R_+^n$,
\[
\ell(x_N)-\ell(x^*)\le\Big(1-\frac{1}{\sqrt\kappa}\Big)^{N}\Big(\beta_r+\frac{\mu_L}{2}\Big)\frac{\norm{z_0-z^*}^2}{2},
\qquad N\ge0 .
\]
When $z_0=2\sqrt{x_0}$, the last factor is the chart divergence $D_\chi(x^*,x_0)$.
\end{enumerate}
\end{theorem}

\begin{proof}
(i) Evaluate \eqref{eq:orthant-hessian} at $z^*$: the entries of $\frac14\diag(z^*)\nabla^2\ell(x^*)\diag(z^*)$ with an index in $\mathcal Z$ vanish because $z^*_{\mathcal Z}=0$, its $S$-block is $\diag(\sqrt{x_S^*})\nabla^2_{SS}\ell(x^*)\diag(\sqrt{x_S^*})\succeq\mu\min_Sx_i^*\,\Id$, and $\frac12\diag(\nabla\ell(x^*))$ vanishes on $S$ and is at least $\frac\gamma2\Id$ on $\mathcal Z$ by the optimality conditions.
The second assertion follows from the continuity of $\nabla^2L$.

(ii) Complementarity gives $\nabla L(z^*)=\frac12z^*\odot\nabla\ell(x^*)=0$, so for $z\in B(z^*,r)$ we have $\nabla L(z)=M(z-z^*)$ with $M\coloneqq\int_0^1\nabla^2L(z^*+t(z-z^*))\dd t$ and $\frac{\mu_L}{2}\Id\preceq M\preceq\beta_r\Id$.
Hence $\norm{z-\eta\nabla L(z)-z^*}=\norm{(\Id-\eta M)(z-z^*)}\le(1-\eta\mu_L/2)\norm{z-z^*}$ for $\eta\le1/\beta_r$.

(iii) Let $\mu'\coloneqq\mu_L/2$ and $\alpha\coloneqq\sqrt{\mu'/\beta_r}=\kappa^{-1/2}$, define $v_0\coloneqq z_0$ and $v_{k+1}\coloneqq z_k+\alpha^{-1}(z_{k+1}-z_k)$, and let $\Phi_k\coloneqq L(z_k)-L(z^*)+\frac{\mu'}{2}\norm{v_k-z^*}^2$.
By the last assertion of \Cref{lem:local-potential}, the iteration \eqref{eq:aggd-strong} is the iteration $(z,v)\mapsto(z^+,v^+)$ of that lemma with $f=L$, $\mu=\mu'$, $\beta=\beta_r$, and $y_k=(z_k+\alpha v_k)/(1+\alpha)$.
Set $\rho\coloneqq(2\Phi_0/\mu')^{1/2}$.
Since $\Phi_0\le\frac{\beta_r+\mu'}{2}\norm{z_0-z^*}^2$, we have $\rho\le\sqrt{1+\kappa}\,\norm{z_0-z^*}<r/2$.
We claim that $z_k,v_k\in\overline B(z^*,\rho)$ and $\Phi_k\le(1-\alpha)^k\Phi_0$ for all $k$; this holds for $k=0$ because $\frac{\mu'}{2}\norm{z_0-z^*}^2\le\Phi_0$.
Assume it for some $k$. Then $y_k\in\overline B(z^*,\rho)$ as a convex combination, and, as in (ii), $\norm{\nabla L(y_k)}\le\beta_r\norm{y_k-z^*}$, so $\norm{z_{k+1}-y_k}\le\rho$ and the segment $[y_k,z_{k+1}]$ lies in $\overline B(z^*,2\rho)\subset B(z^*,r)$.
On this ball $L$ is $\mu'$-strongly convex with $\beta_r$-Lipschitz gradient, so the three inequalities of \Cref{lem:local-potential} hold at $(z_k,y_k,z_{k+1},z^*)$, and $\Phi_{k+1}\le(1-\alpha)\Phi_k\le\Phi_0$.
Therefore $\frac{\mu'}{2}\norm{v_{k+1}-z^*}^2\le\Phi_0$, and strong convexity on the ball gives $\frac{\mu'}{2}\norm{z_{k+1}-z^*}^2\le L(z_{k+1})-L(z^*)\le\Phi_0$; that is, $z_{k+1},v_{k+1}\in\overline B(z^*,\rho)$, which closes the induction.
The bound follows from $\ell(x_N)-\ell(x^*)=L(z_N)-L(z^*)\le\Phi_N$.
\end{proof}

\begin{remark}[Global acceleration: what is proved and what is observed]
\label{rem:orthant-accel-global}
(1) \emph{Two phases.}
Non-degeneracy makes $x^*$ an isolated, hence (for convex $\ell$) unique, minimizer.
Under the hypotheses of \Cref{thm:orthant-kl} the GGD iterates then converge to $x^*$, so $z_k=2\sqrt{x_k}$ enters the ball $\norm{z-z^*}<r/(2\sqrt{1+\kappa})$ after finitely many steps.
Running GGD and then switching to \eqref{eq:aggd-strong} therefore converges globally under convexity and smoothness of $\ell$, with the accelerated linear factor $1-\kappa^{-1/2}$ asymptotically.
The switching time is not known a priori, so this is an existence statement rather than an implementable rule.

(2) \emph{Global $O(1/k^2)$.}
Whether AGGD itself (\Cref{alg:AGGD}) satisfies a global $O(1/k^2)$ bound under convexity of $\ell$ alone is open: the lift is not convex away from $z^*$, and the accelerated iterates change sign.
Numerically, the bound of the convex theory, $\ell(x_N)-\ell^*\le4\beta\,D_\chi(x^*,x_0)/(N+1)^2$, held along $3000$ iterations on each of $300$ random convex quadratics with minimizers on proper faces, degenerate instances included, with sign changes in most runs (script \texttt{local\_acceleration\_checks.py}).

(3) \emph{Second-order conditions and squared variables.}
The correspondence between second-order optimality conditions of a problem with non-negativity constraints and those of its squared-variable reformulation is studied in \cite{DingWright2023}; see also \cite{LevinKileelBoumal2024}.
Item (i) is its explicit form for the lift used here, with the constant $\mu_L$.
\end{remark}

\section{Further examples and geometric interpretations}
\label{sec:examples}

The next two examples play a different role.
They show how the same construction applies to probability simplices and matrix cones, and they provide the benchmark geometries used in the numerical section.
Unless additional no-exit conditions are verified, the discrete theory in these examples should be read as chart-local.

\subsection{The simplex via normalized square coordinates}

\begin{example}[The probability simplex via normalized squares]
\label{ex:simplex-normalized-square}
Let
\[
\Delta_{n-1}^{\circ}
=
\Big\{x\in\mathbb{R}_{++}^n:\ \sum_{i=1}^n x_i=1\Big\},
\qquad
\overline{\Delta}_{n-1}
=
\Big\{x\in\mathbb{R}_{+}^n:\ \sum_{i=1}^n x_i=1\Big\},
\]
and let
$H = \{u\in\mathbb{R}^n:\ \sum_{i=1}^n u_i=1\}$
be the affine hyperplane of unit-sum vectors. Define
\[
\phi:H\to \overline{\Delta}_{n-1},
\qquad
\phi(u)=\frac{u^{\odot 2}}{\|u\|_2^2}.
\]
Since $0\notin H$, the map is smooth on all of $H$.

The map $\phi$ is surjective onto $\overline{\Delta}_{n-1}$. Indeed, for any $x\in\overline{\Delta}_{n-1}$, setting
$u_i=\sqrt{x_i}/\sum_{j=1}^n \sqrt{x_j}$
gives $u\in H$ and $\phi(u)=x$. Restricting to
$V=H\cap \mathbb{R}_{++}^n$,
the map $\phi|_V:V\to \Delta_{n-1}^{\circ}$ is a diffeomorphism with inverse
$\chi(x)=\sqrt{x}/\sum_{j=1}^n \sqrt{x_j}$.

After identifying the affine space $H$ with $\mathbb{R}^{n-1}$, this fits the general chart-based framework. The pullback metric on $\Delta_{n-1}^{\circ}$ is the one transported from the Euclidean metric on $H$ through $\chi$. Consequently, geodesics are the images of affine lines in $H$:
\[
x(t)=\frac{(u_0+t a)^{\odot 2}}{\|u_0+t a\|_2^2},
\qquad
a\in T_{u_0}H=\Big\{v\in\mathbb{R}^n:\ \sum_{i=1}^n v_i=0\Big\},
\]
for all $t$ such that $u_0+t a\in V$.

The associated Riemannian canonical divergence is
\[
\Div_{\mathrm{R}}(x\Vert y)
=
\frac12
\left\|
\frac{\sqrt{x}}{\sum_j \sqrt{x_j}}
-
\frac{\sqrt{y}}{\sum_j \sqrt{y_j}}
\right\|_2^2.
\]

Let $L(u)=\ell(\phi(u))$ and write $x=\phi(u)$. Denote by $\mathbf{1}\in\mathbb{R}^n$ the all-ones vector. A direct computation gives the ambient gradient
\[
\nabla L(u)
=
\frac{2}{\|u\|_2^2}\,
u\odot\Big(\nabla\ell(x)-\langle x,\nabla\ell(x)\rangle\,\mathbf 1\Big).
\]
Since the chart domain is the affine hyperplane $H$, the Euclidean gradient in the chart is the orthogonal projection onto $T_uH=\mathbf 1^\perp$:
\[
\nabla_H L(u)
=
P_{\mathbf{1}^{\perp}}
\left[
\frac{2}{\|u\|_2^2}\,
u\odot\Big(\nabla\ell(x)-\langle x,\nabla\ell(x)\rangle\,\mathbf 1\Big)
\right],
\qquad
P_{\mathbf{1}^{\perp}}
=
I-\frac{1}{n}\mathbf 1\mathbf 1^\top.
\]
Thus one step of GGD is
$u_{k+1}=u_k-\eta_k\,\nabla_H L(u_k)$, $x_{k+1}=u_{k+1}^{\odot 2}/\|u_{k+1}\|_2^2$.
If $u_{k+1}\in V$, then this is exactly the intrinsic geodesic step in the interior simplex. More generally, the update always satisfies $x_{k+1}\in\overline{\Delta}_{n-1}$ by construction.
\end{example}

\begin{remark}[Comparison with mirror descent on the simplex]
Mirror descent on the simplex with the negative entropy potential
$\psi(x)=\sum_{i=1}^n x_i\log x_i$
gives the multiplicative-weights update
$x_{k+1,i}^{\mathrm{MD}} = x_{k,i}\exp(-\eta_k\,\partial_i\ell(x_k))/\sum_{j} x_{k,j}\exp(-\eta_k\,\partial_j\ell(x_k))$.
By contrast, the present GGD step uses an additive Euclidean step in the normalized square coordinates $u\in H$, followed by the nonlinear map $x=u^{\odot 2}/\|u\|_2^2$.
This is therefore not the standard Fisher/entropy geometry of the simplex, but rather a pullback geometry induced by normalized square coordinates.
\end{remark}

\subsection{Positive definite matrices via Cholesky coordinates}

\begin{example}[The SPD cone via Cholesky coordinates]
\label{ex:spd-cholesky}
Let
$U=\mathrm{SPD}(n)$, $\overline U=\mathrm{PSD}(n)$,
and let $\mathcal{L}_n$ be the vector space of real lower-triangular $n\times n$ matrices. Define
\[
\phi:\mathcal{L}_n\to \mathrm{PSD}(n),
\qquad
\phi(L)=LL^\top.
\]
This map is surjective onto $\mathrm{PSD}(n)$. Restricting to
$V=\mathcal{L}_n^{+} \coloneqq \{L\in\mathcal{L}_n:\ L_{ii}>0\ \forall\, i\}$,
the map $\phi|_V:V\to \mathrm{SPD}(n)$ is a diffeomorphism with inverse
$\chi(X)=\operatorname{chol}(X)$,
the Cholesky factor with positive diagonal.

The pullback metric is induced by the Euclidean Frobenius metric on $\mathcal{L}_n$. Hence geodesics are images of affine lines in Cholesky coordinates:
$X(t)=(L_0+tA)(L_0+tA)^\top$, $A\in \mathcal{L}_n$,
for all $t$ such that $L_0+tA\in \mathcal{L}_n^{+}$.

The associated Riemannian canonical divergence is
$\Div_{\mathrm{R}}(X\Vert Y) = \frac12\|\operatorname{chol}(X)-\operatorname{chol}(Y)\|_F^2$.

Let $\widetilde L(L)=\ell(LL^\top)$ denote the lifted objective in this example (the tilde only avoids a clash with the Cholesky factor $L$). Writing $X=LL^\top$, the differential is %
$\mathrm{d}\widetilde L(L)[H] = 2\langle \operatorname{sym}(\nabla\ell(X))\,L,\ H \rangle_F$
where $\operatorname{sym}(M)=\frac12(M+M^\top)$.
Therefore the Euclidean gradient in the lower-triangular chart is
\[
\nabla \widetilde L(L)
=
P_{\mathcal{L}_n}\!\big(2\,\operatorname{sym}(\nabla\ell(X))\,L\big),
\]
where $P_{\mathcal{L}_n}$ denotes the orthogonal projection onto lower-triangular matrices. The resulting GGD step is
\[
L_{k+1}
=
L_k-\eta_k\,P_{\mathcal{L}_n}\!\big(2\,\operatorname{sym}(\nabla\ell(X_k))\,L_k\big),
\qquad
X_{k+1}=L_{k+1}L_{k+1}^\top.
\]
If $L_{k+1}\in \mathcal{L}_n^{+}$ (for instance, for sufficiently small step sizes), then the iterate stays in $\mathrm{SPD}(n)$; in any case $X_{k+1}\in\mathrm{PSD}(n)$ by construction.
\end{example}

\begin{remark}[A useful objective on $\mathrm{SPD}(n)$]
For the log-determinant objective
$\ell(X)=\operatorname{tr}(SX)-\log\det X$, $S\succ 0$,
the lifted objective becomes
$\widetilde L(L) = \operatorname{tr}(SLL^\top)-2\sum_{i=1}^n \log L_{ii}$,
which is explicit in Cholesky coordinates. Both terms are convex in $L$ on $\mathcal L_n^+$ (the first is $\|S^{1/2}L\|_F^2$), so this $\ell$ is geodesically convex for the Cholesky metric by \Cref{prop:convexity-equivalence}, and the chart avoids spectral projections. This objective is not among the benchmarks of \Cref{sec:numerics}. %
\end{remark}

\begin{remark}[Global lifts beyond the orthant: what the fiber-selection mechanism gives and does not give]
\label{rem:global-lifts-beyond-orthant}
The global orthant argument of \Cref{thm:orthant-no-exit}(i) rests on a \emph{canonical fiber selection}
$\sigma:A\to\overline V$ with $\phi\circ\sigma=\phi$ and $\sigma|_V=\Id$ (there, $\sigma(z)=|z|$), used in two ways:
$L\circ\sigma=L$ makes sublevel sets $\sigma$-invariant and lets one set $z_{k+1}=\sigma(r_k)$ without changing the objective, %
and the Fej\'er step $\|\sigma(r)-z^*\|\le\|r-z^*\|$, i.e.\ non-expansivity of $\sigma$ towards $\overline V$, is what turns the raw-step estimate into a telescoping sum.
We record how this mechanism fares in the two other examples.

\emph{Simplex, affine chart (\Cref{ex:simplex-normalized-square}).}
The fiber of $\phi$ over $x$ meets $\overline V=\overline H\cap\mathbb{R}_+^n$ in exactly one point, so the selection is forced: $\sigma_H(u)=|u|/\sum_j|u_j|$.
It fixes $u^*=\chi(x^*)$ and preserves $L$, but it is not non-expansive towards $u^*$: for the vertex $u^*=e_1$ and $u=(1,\varepsilon,-\varepsilon)\in H$ one has $\|u-u^*\|=\sqrt2\,\varepsilon$ while $\|\sigma_H(u)-u^*\|=\sqrt6\,\varepsilon+O(\varepsilon^2)$, an expansion by the factor $\sqrt3$.
Along GGD trajectories on the benchmarks of \Cref{sec:numerics} the excess $\|\sigma_H(r_k)-u^*\|-\|r_k-u^*\|$ is positive at almost every iteration; its summability is instance dependent, so no Fej\'er-type argument is available in general (script \texttt{simplex\_fejer\_excess.py} in the code repository).
Together with the failure of the composition rule (\Cref{rem:composition-rule}), this is why the affine chart supports only the chart-local theory.

\emph{Simplex, spherical chart.}
Replacing the affine chart by $\chi(x)=\sqrt{x}$, whose image is the open positive octant of the unit sphere $S^{n-1}$ (note $\|\sqrt x\|_2^2=\sum_ix_i=1$), changes the picture.
With $\phi(u)=u^{\odot2}$ and the tangential gradient $\nabla_SL(u)=2\,u\odot\delta(x)$, $\delta_i(x)\coloneqq\partial_i\ell(x)-\inner{x}{\nabla\ell(x)}$, one Riemannian gradient step along the great circle $\Exp^S_u(v)=\cos\|v\|\,u+\sin\|v\|\,v/\|v\|$ has the closed form
\begin{equation}
x_{k+1,i}=x_{k,i}\Big(\cos\theta_k-\sin\theta_k\,\frac{\delta_i(x_k)}{D_k}\Big)^2,
\qquad
D_k=\Big(\sum_jx_{k,j}\,\delta_j(x_k)^2\Big)^{1/2},
\quad\theta_k=2\eta D_k,
\label{eq:simplex-sphere-step}
\end{equation}
which is non-negative by construction and satisfies $\sum_ix_{k+1,i}=1$ exactly, since $\Exp^S$ preserves the sphere; for small $\eta$ it is the Euler step of the replicator flow $\dot x_i=-x_i\delta_i(x)$, to be compared with the multiplicative-weights step $x_{k+1,i}\propto x_{k,i}e^{-\eta\partial_i\ell(x_k)}$ of entropic mirror descent.
Here the selection $\sigma(u)=|u|$ is non-expansive and fixes $u^*=\sqrt{x^*}$, and exact feasibility holds at every step.
What does \emph{not} transfer is the orthant's distance argument.
That argument needs the raw-step estimate $2\eta(L(r_k)-L^*)\le\|z_k-z^*\|^2-\|r_k-z^*\|^2$, i.e.\ star-convexity of the lifted objective at $z^*$, and on the sphere the corresponding geodesic star-convexity $L(u)-L(u^*)\le\inner{\nabla_SL(u)}{-\Log_uu^*}$ fails already for linear $\ell$: along a great circle $u_1(t)^2=R^2\cos^2(t-\psi)$ is concave on arcs contained in the octant.
The geodesic step is accordingly not Fej\'er monotone in the Hellinger distance $\|\sqrt{x_k}-\sqrt{x^*}\|$ (violations are observed numerically, script \texttt{sphere\_rate\_checks.py}).
The chart is curved: the pullback metric is the Fisher--Rao metric, of constant positive curvature, and the chart divergence $D_\chi(x,y)=\tfrac12\|\sqrt x-\sqrt y\|^2=1-\sum_i\sqrt{x_iy_i}=\tfrac12H^2(x,y)$ (half the squared Hellinger distance) no longer coincides with the Riemannian divergence $\tfrac12\dist_g(x,y)^2=\tfrac12\arccos^2\big(\sum_i\sqrt{x_iy_i}\big)$, whereas the two are equal on every chart satisfying \Cref{ass:parametrization} (\Cref{rem:chart-divergence-Riemannian}). %
The chart falls outside \Cref{ass:parametrization}; curvature comparison \cite{ZhangSra2016} does not help, because the missing hypothesis is geodesic convexity, not a curvature bound.
What does close is an analysis by function values and by the Kullback--Leibler divergence: \Cref{prop:sphere-rates} below proves global monotone descent without exit time, an $O(1/k)$ rate under convexity of $\ell$ alone with a constant controlled by the $\chi^2$ divergence of the iterates from $x^*$, and a local linear rate under strict complementarity, and \Cref{prop:sphere-kl} proves an unconditional $O(1/k)$ rate with constant $\mathrm{KL}(x^*\Vert x_0)$. %

\emph{SPD cone, Cholesky chart (\Cref{ex:spd-cholesky}).}
The natural selection $\sigma(L)=L\,\diag(\operatorname{sign}L_{11},\dots,\operatorname{sign}L_{nn})$ satisfies $\phi\circ\sigma=\phi$, but it is not non-expansive: correcting the sign of a single diagonal entry flips an entire column, and explicit $2\times2$ examples show $\|\sigma(L)-L^*\|_F>\|L-L^*\|_F$.
No orthant-type global statement is available in this chart.

The dichotomy is worth stating: in the flat charts (affine simplex, Cholesky) the selection is forced and fails to be non-expansive, whereas the chart in which the selection is non-expansive (sphere) is curved and loses the ``geodesics are images of lines'' structure on which the transfer principle rests.
\end{remark}

\subsection{The spherical simplex chart: global descent, \texorpdfstring{$O(1/k)$}{O(1/k)}, and local linear rate}
\label{subsec:sphere-rates}

We now analyze the update \eqref{eq:simplex-sphere-step} directly, without passing through \Cref{ass:parametrization}.
Throughout, $\ell$ is $C^{1,1}$ on a neighborhood of the closed simplex $\overline\Delta$, with $\beta_\ell\coloneqq\sup_{\overline\Delta}\opnorm{\nabla^2\ell}$ (or the Lipschitz constant of $\nabla\ell$) and
\[
\operatorname{osc}(\nabla\ell)\coloneqq\sup_{x\in\overline\Delta}\Big(\max_i\partial_i\ell(x)-\min_i\partial_i\ell(x)\Big)<\infty .
\]
Write $L(u)\coloneqq\ell(u^{\odot2})$ for $u$ on the \emph{whole} unit sphere $S^{n-1}$ (note $u^{\odot2}\in\overline\Delta$ for every $u\in S^{n-1}$), $\bar g(x)\coloneqq\inner{x}{\nabla\ell(x)}$, $\delta_i(x)\coloneqq\partial_i\ell(x)-\bar g(x)$, and
\[
D(x)^2\coloneqq\sum_ix_i\,\delta_i(x)^2=\operatorname{Var}_x\big(\nabla\ell(x)\big),
\qquad
\Delta(x)\coloneqq\ell(x)-\ell^*,\quad \ell^*\coloneqq\min_{\overline\Delta}\ell .
\]
Since $\sum_ix_i\delta_i(x)=0$, $D(x)$ is the standard deviation of the gradient components under the probability vector $x$; it vanishes exactly at the KKT points of $\ell$ on the face $\{x_i>0\}$.

\begin{lemma}[Gradient, Hessian, and smoothness on the sphere]
\label{lem:sphere-hessian}
For $u\in S^{n-1}$, $x=u^{\odot2}$, and $v\in T_uS^{n-1}$,
\[
\nabla_SL(u)=2\,u\odot\delta(x),\qquad \|\nabla_SL(u)\|^2=4D(x)^2,
\]
\[
\Hess_SL(u)[v,v]=4\,(u\odot v)^\top\nabla^2\ell(x)\,(u\odot v)+2\sum_iv_i^2\,\delta_i(x).
\]
Consequently $L$ is geodesically $\beta_S$-smooth on all of $S^{n-1}$ with
\begin{equation}
\beta_S\coloneqq 4\beta_\ell+2\operatorname{osc}(\nabla\ell).
\label{eq:beta-sphere}
\end{equation}
\end{lemma}

\begin{proof}
The ambient gradient and Hessian of $u\mapsto\ell(u^{\odot2})$ are $\nabla L(u)=2u\odot\nabla\ell(x)$ and $\nabla^2L(u)=4\diag(u)\nabla^2\ell(x)\diag(u)+2\diag(\nabla\ell(x))$.
Projecting the gradient onto $T_uS^{n-1}$ subtracts $\inner{\nabla L(u)}{u}u=2\bar g(x)u$, which gives the first formula; the norm identity uses $u_i^2=x_i$.
The Riemannian Hessian of the sphere is $\Hess_SL(u)[v,v]=v^\top\nabla^2L(u)v-\inner{\nabla L(u)}{u}\|v\|^2$, and substituting gives the second formula.
Finally $|4(u\odot v)^\top\nabla^2\ell(u\odot v)|\le4\beta_\ell\|u\odot v\|^2\le4\beta_\ell\|v\|^2$ since $|u_i|\le1$, and $|\delta_i(x)|\le\operatorname{osc}(\nabla\ell)$ because $\bar g(x)$ is a convex combination of the $\partial_j\ell(x)$.
Along a geodesic $\gamma$ of the sphere, $\frac{\dd^2}{\dd t^2}L(\gamma(t))=\Hess_SL(\gamma)[\dot\gamma,\dot\gamma]$, so the bound on the Hessian is the geodesic smoothness of $L$.
\end{proof}

\begin{proposition}[GGD in the spherical chart]
\label{prop:sphere-rates}
Let $x_0\in\Delta$ and let $(x_k)$ be generated by \eqref{eq:simplex-sphere-step} with a constant step $\eta\in(0,1/\beta_S]$.
\begin{enumerate}[label=(\roman*),leftmargin=1.2cm]
\item \textup{(Global descent, no exit time.)} For every $k\ge0$, $x_k\in\overline\Delta$ and
\begin{equation}
\Delta(x_{k+1})\le\Delta(x_k)-2\eta\,D(x_k)^2,
\qquad\text{hence}\qquad
\sum_{k\ge0}D(x_k)^2\le\frac{\Delta(x_0)}{2\eta}.
\label{eq:sphere-descent}
\end{equation}
\item \textup{($O(1/k)$ under convexity of $\ell$.)} If $\ell$ is convex and $x^*\in\argmin_{\overline\Delta}\ell$, then for every $x\in\Delta$
\begin{equation}
\Delta(x)\le\sqrt{1+\chi^2(x^*\Vert x)}\;D(x),
\qquad
\chi^2(x^*\Vert x)\coloneqq\sum_i\frac{(x_i^*-x_i)^2}{x_i},
\label{eq:sphere-chi2}
\end{equation}
and consequently, for every $N\ge1$,
\begin{equation}
\Delta(x_N)\le\frac{1+\sup_{k<N}\chi^2(x^*\Vert x_k)}{2\eta N}.
\label{eq:sphere-O1k}
\end{equation}
\item \textup{(Local linear rate under strict complementarity.)} Assume in addition that $\ell\in C^2$, that $x^*$ is the unique minimizer of $\ell$ on $\overline\Delta$, that strict complementarity holds, $\delta_i(x^*)>0$ for all $i\in\mathcal Z\coloneqq\{i:x_i^*=0\}$, and that $\ell$ restricted to the face $F\coloneqq\{x\in\overline\Delta:x_{\mathcal Z}=0\}$ is $\mu$-strongly convex near $x^*$.
Then there are $\varepsilon>0$ and $c>0$ such that $\Delta(x)\le c\,D(x)^2$ whenever $\Delta(x)\le\varepsilon$; that is, $\ell$ satisfies the geodesic PL inequality of \Cref{def:geo-PL} on the sublevel set $\{\Delta\le\varepsilon\}$ with $\mu_{\mathrm{PL}}=2/c$.
Hence, as soon as $\Delta(x_{k_0})\le\varepsilon$,
\begin{equation}
\Delta(x_k)\le\Big(1-\frac{2\eta}{c}\Big)^{k-k_0}\Delta(x_{k_0}),\qquad k\ge k_0 .
\label{eq:sphere-linear}
\end{equation}
\end{enumerate}
\end{proposition}

\begin{proof}
(i) Let $u_k=\sqrt{x_k}\in S^{n-1}$ and $v_k=-\eta\nabla_SL(u_k)$. The update \eqref{eq:simplex-sphere-step} is $x_{k+1}=\big(\Exp^S_{u_k}(v_k)\big)^{\odot2}$, so $x_{k+1}\in\overline\Delta$ regardless of whether the arc leaves the positive octant, and $L(|u|)=L(u)$ makes the reflection free.
By \Cref{lem:sphere-hessian}, Taylor's formula along the geodesic $t\mapsto\Exp^S_{u_k}(tv_k)$ gives
$L(\Exp^S_{u_k}(v_k))\le L(u_k)+\inner{\nabla_SL(u_k)}{v_k}+\frac{\beta_S}{2}\|v_k\|^2=L(u_k)-\eta\big(1-\tfrac{\beta_S\eta}{2}\big)\|\nabla_SL(u_k)\|^2\le L(u_k)-\tfrac{\eta}{2}\cdot4D(x_k)^2$
for $\eta\le1/\beta_S$, which is \eqref{eq:sphere-descent}; summing telescopes.

(ii) Since $\sum_i(x_i-x_i^*)=0$, convexity of $\ell$ gives
\[
\Delta(x)\le\inner{\nabla\ell(x)}{x-x^*}=\sum_i\delta_i(x)(x_i-x_i^*)=-\sum_ix_i^*\delta_i(x),
\]
using $\sum_ix_i\delta_i(x)=0$. By Cauchy--Schwarz with the weights $\sqrt{x_i}$,
\[
-\sum_ix_i^*\delta_i\le\Big(\sum_i\frac{(x_i^*)^2}{x_i}\Big)^{1/2}\Big(\sum_ix_i\delta_i^2\Big)^{1/2},
\]
and $\sum_i(x_i^*)^2/x_i=1+\chi^2(x^*\Vert x)$, which is \eqref{eq:sphere-chi2}.
Combining with \eqref{eq:sphere-descent}, $\Delta_{k+1}\le\Delta_k-\frac{2\eta}{1+\chi^2_k}\Delta_k^2$ with $\chi^2_k\coloneqq\chi^2(x^*\Vert x_k)$.
If $\Delta_k>0$ for $k<N$, dividing by $\Delta_k\Delta_{k+1}$ and using $\Delta_{k+1}\le\Delta_k$ yields $\Delta_{k+1}^{-1}\ge\Delta_k^{-1}+\frac{2\eta}{1+\chi^2_k}$; summing over $k<N$ gives \eqref{eq:sphere-O1k}.

(iii) Write $S\coloneqq\operatorname{supp}x^*$, $t\coloneqq\|x_{\mathcal Z}\|_1$, $\nabla_S\ell$ and $\delta_S$ for the $S$-blocks of $\nabla\ell$ and $\delta$, and $P_S$ for the orthogonal projection of $\R^S$ onto $\{v:\sum_{i\in S}v_i=0\}$.
By uniqueness of $x^*$ and compactness, the sublevel sets $\{\Delta\le\varepsilon\}$ shrink to $x^*$; by continuity we may choose $\varepsilon$ so that on $\{\Delta\le\varepsilon\}$: $\delta_i(x)\ge\gamma/2$ for $i\in\mathcal Z$, where $\gamma\coloneqq\min_{\mathcal Z}\delta_i(x^*)>0$; $x_i\ge m\coloneqq\tfrac12\min_Sx_i^*$ for $i\in S$; and $t\le\tfrac12$.
Then, on this set:
(a) $\sum_{\mathcal Z}x_i\delta_i\le\frac2\gamma\sum_{\mathcal Z}x_i\delta_i^2\le\frac2\gamma D^2$ and $t\le\frac2\gamma\sum_{\mathcal Z}x_i\delta_i\le\frac4{\gamma^2}D^2$;
(b) $\|\delta_S\|^2\le\frac1m\sum_Sx_i\delta_i^2\le\frac{D^2}{m}$;
(c) the KKT conditions give $\partial_i\ell(x^*)=\bar g(x^*)$ on $S$, so $P_S\nabla_S\ell(x^*)=0$, and $\mu$-strong convexity of $\ell|_F$ yields $\|P_S\nabla_S\ell(y)\|\ge\mu\|y_S-x^*_S\|$ for $y\in F$ near $x^*$; applying this to $y=(x_S/(1-t),0)\in F$ and using $P_S\nabla_S\ell(x)=P_S\delta_S(x)$, $\|P_S\delta_S\|\le\|\delta_S\|$, $\|x-y\|\le3t$ and the Lipschitz constant $\beta_\ell$ gives
$\|x_S-x_S^*\|\le\mu^{-1}\big(\|\delta_S\|+3\beta_\ell t\big)+2t$.
Now $\Delta(x)\le\inner{\nabla\ell(x)}{x-x^*}=\sum_S\delta_i(x_i-x_i^*)+\sum_{\mathcal Z}\delta_ix_i\le\|\delta_S\|\,\|x_S-x_S^*\|+\frac2\gamma D^2$, and inserting (a)--(c),
\[
\Delta(x)\le\Big(\frac1{\mu m}+\frac2\gamma\Big)D^2+\Big(\frac{3\beta_\ell}{\mu}+2\Big)\frac{4}{\gamma^2}\,\frac{D}{\sqrt m}\,D^2 .
\]
Since $D(x)\to0$ as $x\to x^*$, shrinking $\varepsilon$ makes the last coefficient at most $1$, which gives $\Delta\le cD^2$ with $c=\frac1{\mu m}+\frac2\gamma+1$.
The sublevel set is invariant under the descent step by (i), so \eqref{eq:sphere-linear} follows from \eqref{eq:sphere-descent} and $D^2\ge\Delta/c$.
\end{proof}

\begin{proposition}[Unconditional $O(1/k)$ rate in the spherical chart]
\label{prop:sphere-kl}
Assume that $\ell:\R^n\to\R$ is convex with $\Lambda$-Lipschitz gradient, take $\beta_\ell=\Lambda$ in \eqref{eq:beta-sphere}, let $x_0\in\Delta$, and let $(x_k)$ be generated by \eqref{eq:simplex-sphere-step} with a constant step $\eta\in(0,1/(20\beta_S)]$.
Then $x_k\in\Delta$ for every $k$ (the arc never leaves the open positive octant), and for every $x^*\in\argmin_{\overline\Delta}\ell$ and every $N\ge1$,
\begin{equation}
\Delta(x_N)\le\frac{\mathrm{KL}(x^*\Vert x_0)+\frac52\,\eta\,\Delta(x_0)}{2\eta N},
\qquad
\mathrm{KL}(x^*\Vert x)\coloneqq\sum_ix_i^*\log\frac{x_i^*}{x_i}.
\label{eq:sphere-kl-rate}
\end{equation}
Moreover, $(x_k)$ converges to a minimizer of $\ell$ on $\overline\Delta$.
\end{proposition}

\begin{proof}
Let $\omega\coloneqq\operatorname{osc}(\nabla\ell)$, so that $\beta_S\ge2\omega$ and $\eta\omega\le\frac1{40}$.
Fix $k$ and write $x=x_k\in\Delta$, $\delta=\delta(x)$, $D=D(x)$, $\theta=2\eta D$.
If $D=0$ then $\delta=0$ because $x$ has full support, so $x$ is a minimizer and $x_{k+1}=x$; assume $D>0$.
Since $|\delta_i|\le\omega$, also $D\le\omega$ and $\theta\le2\eta\omega\le\frac1{20}$.
On $[0,\frac14]$ one has $\sec^2\le\sec^2(\frac14)\le\frac{16}{15}$, hence
$\theta\le\tan\theta\le\frac{16}{15}\theta$ and $-\log\cos\theta\le\frac{8}{15}\theta^2$.
Write $\cos\theta-\sin\theta\,\delta_i/D=\cos\theta\,(1-b_i)$ with $b_i\coloneqq\tan\theta\,\delta_i/D$; then $|b_i|\le\frac{16}{15}\cdot2\eta\omega<\frac12$, so every factor in \eqref{eq:simplex-sphere-step} is positive and $x_{k+1}\in\Delta$.

Let $x^*$ be a minimizer and $S\coloneqq\{i:\ x_i^*>0\}$.
From \eqref{eq:simplex-sphere-step} and $-\log(1-b)\le b+b^2$ for $b\in[-1,\frac12]$,
\begin{align*}
\mathrm{KL}(x^*\Vert x_{k+1})-\mathrm{KL}(x^*\Vert x_k)
&=-2\log\cos\theta-2\sum_{i\in S}x_i^*\log(1-b_i)\\
&\le\frac{16}{15}\,\theta^2+\frac{2\tan\theta}{D}\sum_ix_i^*\delta_i+\frac{2\tan^2\theta}{D^2}\,Q(x),
\qquad
Q(x)\coloneqq\sum_ix_i^*\,\delta_i(x)^2 .
\end{align*}
The first term is at most $5\eta^2D^2$.
For the second, $\sum_ix_i^*\delta_i=\inner{\nabla\ell(x)}{x^*-x}\le-\Delta(x)$ by convexity, and $\tan\theta\ge\theta=2\eta D$, so it is at most $-4\eta\Delta(x)$.
The third is at most $10\eta^2Q(x)$.

To bound $Q$, let $g=\nabla\ell(x)$, $g^*=\nabla\ell(x^*)$, and $\lambda\coloneqq\min_ig_i^*$.
The optimality conditions on $\overline\Delta$ give $g_i^*=\lambda$ for $i\in S$, so $\lambda=\inner{x^*}{g^*}$ and
$e\coloneqq\inner{g^*}{x-x^*}=\inner{x}{g^*}-\lambda$ satisfies $0\le e\le\min\{\omega,\Delta(x)\}$, the last bound by convexity.
For $i\in S$, $\delta_i(x)=(g_i-g_i^*)-\inner{x}{g-g^*}-e$, hence $|\delta_i(x)|\le2\norm{g-g^*}_\infty+e$ and
\[
Q(x)\le8\norm{g-g^*}^2+2e^2\le16\Lambda\big(\Delta(x)-e\big)+2\omega e\le(16\Lambda+2\omega)\,\Delta(x)\le4\beta_S\,\Delta(x),
\]
where the second inequality is the first bound in \eqref{eq:cocoercive}.
Altogether, since $40\,\eta\beta_S\le2$,
\begin{equation}
\begin{aligned}
\mathrm{KL}(x^*\Vert x_{k+1})-\mathrm{KL}(x^*\Vert x_k)
&\le-4\eta\big(1-10\,\eta\beta_S\big)\Delta(x_k)+5\eta^2D(x_k)^2\\
&\le-2\eta\,\Delta(x_k)+5\eta^2D(x_k)^2 .
\end{aligned}
\label{eq:sphere-kl-step}
\end{equation}
Summing over $k<N$, and using $\sum_kD(x_k)^2\le\Delta(x_0)/(2\eta)$ from \eqref{eq:sphere-descent} together with the monotonicity of $\Delta(x_k)$, gives $2\eta N\Delta(x_N)\le\mathrm{KL}(x^*\Vert x_0)+\frac52\eta\Delta(x_0)$, which is \eqref{eq:sphere-kl-rate}.
Convergence of the iterates follows from \eqref{eq:sphere-kl-step} as in the proof of \Cref{thm:orthant-kl}(iv), with Pinsker's inequality in place of the termwise argument.
\end{proof}

\begin{remark}[What the proposition does and does not give]
\label{rem:sphere-rates-scope}
(1) Part (i) is the exact analogue of \Cref{thm:orthant-no-exit}(i) at the level of function values: no exit time, no assumption beyond $C^{1,1}$ regularity of $\ell$ on $\overline\Delta$, and a step size that is explicit in $(\beta_\ell,\operatorname{osc}\nabla\ell)$.
(2) Inequality \eqref{eq:sphere-chi2} is the spherical counterpart of the transfer identity \eqref{eq:orthant-star}: it converts Euclidean convexity of $\ell$ into a degree-two gradient-domination inequality $\tfrac12\|\grad_g\ell\|^2=2D^2\ge\frac{2}{1+\chi^2}\Delta^2$, a \L ojasiewicz inequality with exponent $\tfrac12$ rather than a PL inequality; the weight $x_i^*/x_i$ replaces the orthant weight $(\sqrt{x_i}-\sqrt{x_i^*})^2$.
(3) The constant in \eqref{eq:sphere-O1k} is not uniform: the vertices and the constrained minimizers on every face are critical points of $L$ on $S^{n-1}$ (the update is a discretization of the replicator dynamics $\dot x_i=-x_i\delta_i(x)$), so a global PL inequality fails and $\chi^2(x^*\Vert x_k)$ must be controlled along the trajectory.
All those spurious critical points are strict saddles: if $\hat x$ minimizes $\ell$ on a face $F'$ without being optimal, convexity provides $i\notin F'$ with $\delta_i(\hat x)<0$, and by \Cref{lem:sphere-hessian} $\Hess_SL$ in the direction $e_i$ equals $2\delta_i(\hat x)<0$.
The uniform control of $\chi^2$ therefore holds under the explicit hypothesis $\min_{i\in\operatorname{supp}x^*}x_{k,i}\ge m$ along the iterates, giving $\Delta(x_N)\le(1+1/m)/(2\eta N)$; compare entropic mirror descent, whose constant is $\mathrm{KL}(x^*\Vert x_0)\le\log(1/\min_ix_{0,i})$---polynomial versus logarithmic dependence on the initialization.
This gap is a limitation of the $\chi^2$ argument, not of the method: \Cref{prop:sphere-kl} removes the hypothesis by using the Kullback--Leibler divergence itself as Lyapunov function, and its constant $\mathrm{KL}(x^*\Vert x_0)$ is the one of multiplicative weights; the price is the smaller step $1/(20\beta_S)$, whose numerical factor we have not tried to optimize.
(4) Part (iii) is the spherical analogue of \Cref{prop:active-face} and explains the linear behavior of GGD-S in \Cref{sec:numerics}, where both objective families satisfy strict complementarity.
The prediction that the rate degrades without it is confirmed numerically: on a KKT-constructed instance with one degenerate index, $\delta_i(x^*)=0$ for some $i\in\mathcal Z$, the gap decays like $k^{-2}$ instead of geometrically (script \texttt{sphere\_rate\_checks.py}).
\end{remark}

\paragraph{Summary.}
Example~\ref{ex:orthant-square} is the distinguished global-lift case, yielding global discrete-time rates
including for boundary minimizers.
Example~\ref{ex:simplex-normalized-square} lives on a probability manifold and admits a clean comparison
with entropic mirror descent.
Example~\ref{ex:spd-cholesky} extends the framework to matrix cones.
For the latter two, the discrete analysis in these charts is primarily local unless additional no-exit conditions are verified; \Cref{rem:global-lifts-beyond-orthant} explains why the orthant mechanism does not carry over as is. %
On the simplex, the global guarantees are those of the spherical chart (\Cref{prop:sphere-rates,prop:sphere-kl}). %

\section{Numerical experiments}
\label{sec:numerics}

We compare three algorithmic families---projected gradient descent, mirror descent,
and the proposed geodesic algorithm---each in both classical and accelerated form.
Concretely, we compare
\[
\mathrm{PGD},\ \mathrm{APGD},\ \mathrm{MD},\ \mathrm{AMD},\ \mathrm{GGD},\ \mathrm{AGGD}.
\]
Here, PGD/APGD are projected Euclidean methods, MD/AMD are mirror methods, and GGD/AGGD are the
chart-induced geodesic methods from \Cref{alg:GGD,alg:AGGD}. The three test problems are taken
from \Cref{ex:orthant-square,ex:simplex-normalized-square,ex:spd-cholesky}: the positive orthant,
the simplex, and the SPD cone.

\subsection{Methods compared}

Let $C$ denote the feasible set of the corresponding example.

\paragraph{Projected gradient descent (PGD / APGD).}
The projected Euclidean baseline is
\[
x_{k+1}=\Pi_C\bigl(x_k-\eta\nabla\ell(x_k)\bigr),
\]
and APGD is its Nesterov-type accelerated version with projection at every iteration.
For the three examples we use the natural Euclidean projections:
\[
\Pi_{\mathbb{R}_+^n}(v)=v_+,
\qquad
\Pi_{\Delta_{n-1}}(v)=\text{Euclidean simplex projection},
\]
and, for the SPD cone, if $Y=U\operatorname{diag}(\lambda_i)U^\top$ is the spectral decomposition,
\[
\Pi_{\mathrm{PSD}}(Y)=U\,\operatorname{diag}(\max\{\lambda_i,\varepsilon\})\,U^\top
\]
with a small numerical threshold $\varepsilon>0$.
(The exact projection onto $\mathrm{PSD}(n)$ sets negative eigenvalues to zero;
the threshold $\varepsilon>0$ is used here to keep iterates strictly positive definite
for a fair comparison with the interior methods MD and GGD.)

\paragraph{Mirror descent (MD / AMD).}
The mirror baseline is
\[
x_{k+1}
=
\argmin_{x\in C}
\left\{
\eta\,\langle \nabla \ell(x_k),x\rangle + D_\psi(x,x_k)
\right\},
\]
where $D_\psi$ is the Bregman divergence associated with a strictly convex potential $\psi$.
On the orthant and simplex we use the entropy potential, and on $\mathrm{SPD}(n)$ we use the Burg potential
$\psi(X)=-\log\det X$. For AMD we use the discrete-time accelerated mirror-descent scheme of
\cite{krichene2015accelerated} with parameter $r=3$ and the same mirror map as in the corresponding MD step.

\paragraph{Proposed geodesic method (GGD / AGGD).}
These are exactly the algorithms introduced in \Cref{alg:GGD,alg:AGGD}. They are implemented in the chart variables
attached to \Cref{ex:orthant-square,ex:simplex-normalized-square,ex:spd-cholesky}: scaled-square coordinates for the orthant,
normalized-square coordinates for the simplex, and Cholesky coordinates for the SPD cone.
On the simplex we additionally run \emph{GGD-S}, geodesic gradient descent in the spherical chart $w=\sqrt{x}$ of \Cref{rem:global-lifts-beyond-orthant}, i.e.\ the closed-form update \eqref{eq:simplex-sphere-step} followed by the reflection $w\mapsto|w|$; it is included because it is the second chart with a global descent guarantee (\Cref{prop:sphere-rates}), with a rate that is conditional in the convex case and linear near boundary minimizers under strict complementarity. %

\subsection{Boundary-aligned benchmarks from the examples of the paper}
\label{subsec:benchmarks}

All experiments use a fixed random seed, the same feasible initialization for the six methods within each benchmark, and an iteration budget of $150$ steps.
For each benchmark/method pair we tune a constant step size over a benchmark-specific logarithmic grid and keep the stable run (finite iterates, final gap not above the initial one) with the smallest final objective gap.
Final gaps that coincide up to $0.1\%$ or lie below $10^{-12}$ are regarded as equal, and such ties are broken by the earliest iteration at which the gap falls below the tolerance $10^{-6}$.
The figures and the summary table are generated by the script \texttt{generate\_boundary\_comparative\_graphs.py} of the accompanying code repository, \url{https://github.com/mirandola/geodesic-gd}; the qualitative conclusions below were checked by repeating the protocol with five seeds.

We use two families of objectives on the three feasible sets, all with minimizers on a proper face under strict complementarity.

\paragraph{Family A: chart-quadratic objectives.}
These are the objectives for which the chart-local theory of \Cref{sec:discrete} applies: they are convex quadratics \emph{in the chart variables}, so $L=\ell\circ\phi$ is convex and smooth on the chart, and the boundary minimizer is covered by \Cref{cor:O1k-boundary} up to the first exit from the chart. %
The global theorems of \Cref{sec:orthant-global} do not apply to this family, because $\nabla\ell$ is unbounded near the boundary (see the caveat below).
On $\mathbb{R}_+^{40}$ (\Cref{ex:orthant-square}), $\ell_{\mathrm{orth}}(x)=\frac12(z-z^*)^\top A(z-z^*)$ with $z=2\sqrt{x}$, $A\succ0$, and $z^*\in\mathbb{R}^{40}_+$ supported on six coordinates, so $x^*=z^{*\odot2}/4$ is a sparse boundary minimizer.
On $\Delta_{29}$ (\Cref{ex:simplex-normalized-square}), $\ell_\Delta(x)=\frac12(u-u^*)^\top A(u-u^*)$ with $u=\sqrt{x}/\sum_j\sqrt{x_j}$, $A\succeq0$ acting on $H$, and $u^*$ supported on three coordinates.
On $\mathrm{PSD}(5)$ (\Cref{ex:spd-cholesky}), $\ell_{\mathrm{PSD}}(X)=\frac12\|W\odot(L-L^*)\|_F^2$ with $X=LL^\top$, $W$ a positive lower-triangular weight, and $L^*$ of rank two.
A caveat is built into this family: $\ell$ is $C^1$ on the interior only, and $\nabla\ell(x)$ carries factors $1/\sqrt{x_i}$ (orthant, simplex) or $L^{-1}$ (PSD) that blow up on the boundary.
The chart methods never evaluate $\nabla\ell$ there, since they differentiate $L$ directly; the methods that work in $x$ receive $\nabla\ell$ evaluated at $\max\{x,10^{-12}\}$ (orthant and simplex) or at a Cholesky factor of a thresholded iterate (PSD), which is a structural disadvantage for them and not a property of the algorithms.

\paragraph{Family B: Euclidean-quadratic objectives (control).}
To remove that disadvantage we also run $\ell(x)=\frac12(x-\bar x)^\top A(x-\bar x)$ with $A\succ0$ on the orthant and the simplex, and $\ell(X)=\frac12\langle X-\bar X,\,W(X-\bar X)W\rangle_F$ with $W\succ0$ on $\mathrm{PSD}(5)$.
These are smooth on the whole ambient space, so every method receives a regular gradient, and the chart methods use the chain rule of \Cref{lem:grad-L}.
The boundary minimizer is prescribed through the KKT conditions: we fix $x^*$ on the target face and a multiplier $\mu\ge0$ with $\mu_i>0$ exactly on the active coordinates (respectively $M\succeq0$ supported on the null space of $X^*$), and set $\bar x=x^*-A^{-1}\mu$ (respectively $\bar X=X^*-W^{-1}MW^{-1}$).
For this family $L=\ell\circ\phi$ is in general \emph{not} convex on the chart (\Cref{rem:orthant-hypotheses}), so the transfer principle gives no guarantee.
The orthant instance, which is a non-negative least-squares problem, and the spherical-chart run on the simplex are exactly the setting of \Cref{thm:orthant-kl,prop:sphere-kl}: a convex objective with Lipschitz gradient and a minimizer on a proper face.
The affine simplex chart and the Cholesky chart have no guarantee in this family.
The step sizes are tuned as described above and are larger than the conservative thresholds of those two results.

\subsection{Results}
\label{subsec:results}

\begin{figure}[tb]
\centering
\includegraphics[width=\textwidth]{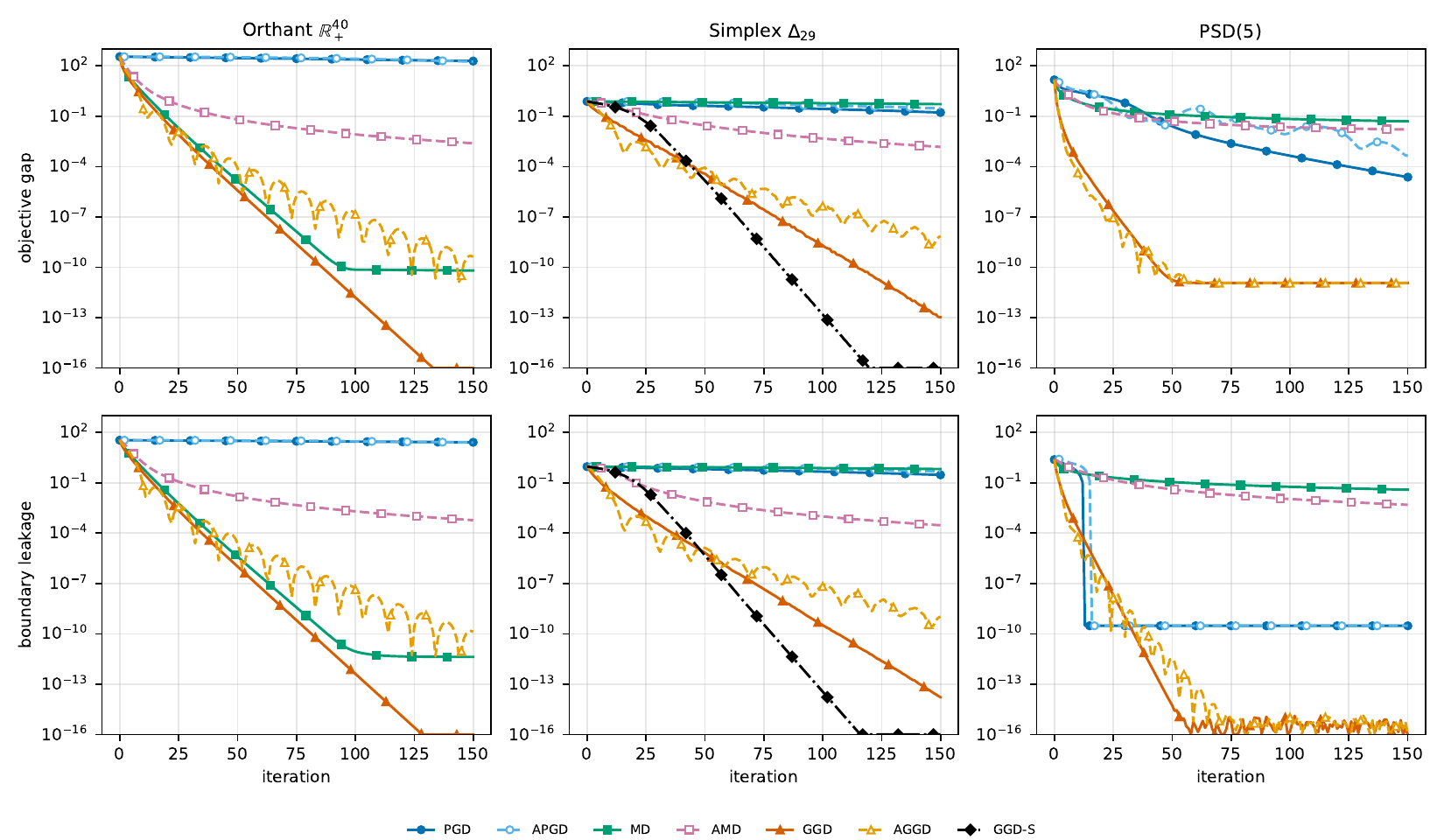}
\caption{Family A (chart-quadratic objectives). Top: objective gap versus iteration on the three boundary-aligned benchmarks of \Cref{ex:orthant-square,ex:simplex-normalized-square,ex:spd-cholesky}. Bottom: boundary leakage (\Cref{subsec:boundary-regime}). Each method keeps the same color, line style, and marker in both figures: circles for the projected methods, squares for the mirror methods, triangles for the geodesic methods, diamonds for GGD-S (simplex only); accelerated variants are dashed with hollow markers. The vertical scale is common to all panels.}
\label{fig:numerics-main}
\end{figure}

\begin{figure}[tb]
\centering
\includegraphics[width=\textwidth]{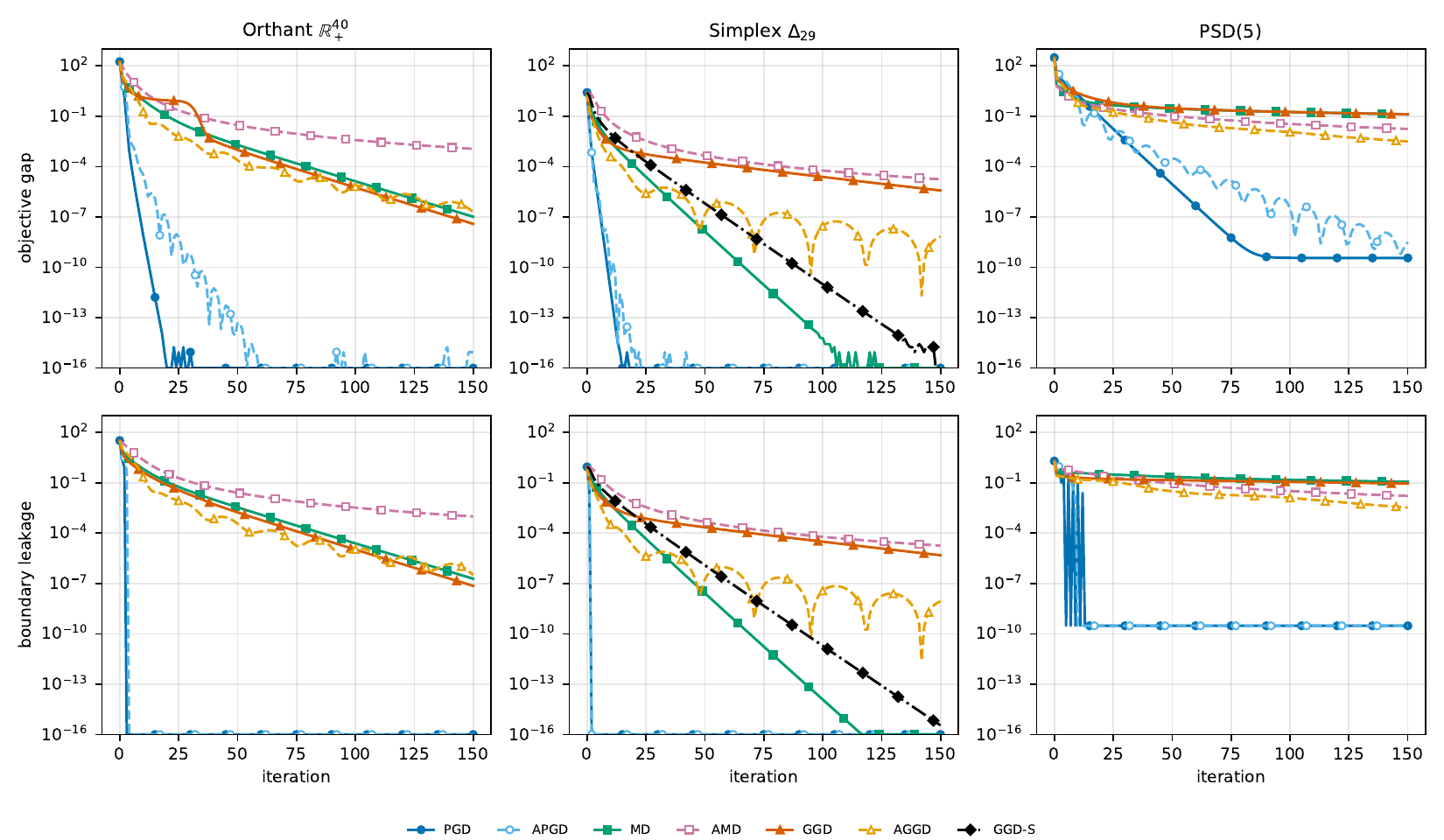}
\caption{Family B (Euclidean-quadratic objectives, boundary minimizers prescribed by KKT). Same layout as \Cref{fig:numerics-main}. The floor of the PGD/APGD leakage on the PSD panel is the thresholded projection ($\varepsilon=10^{-10}$).}
\label{fig:boundary-comparisons}
\end{figure}

\begin{table}[tb]
\centering
\scriptsize
\setlength{\tabcolsep}{2pt}
\caption{Final objective gap after $150$ iterations and, in parentheses, the first iteration at which the gap falls below $10^{-6}$ (``--'': not reached within the budget). Values below $10^{-16}$ are reported as $<10^{-16}$. GGD-S is geodesic gradient descent in the spherical chart of \Cref{rem:global-lifts-beyond-orthant}, defined on the simplex only.}
\label{tab:numerics-summary}
\begin{tabular}{lccccccc}
\toprule
Example & PGD & APGD & MD & AMD & GGD & AGGD & GGD-S \\
\midrule
\multicolumn{8}{l}{\emph{chart-quadratic objectives}}\\
Orthant & $1.95\times 10^{2}$(--) & $1.81\times 10^{2}$(--) & $6.48\times 10^{-11}$(60) & $2.46\times 10^{-3}$(--) & $<10^{-16}$(55) & $4.27\times 10^{-10}$(63) & \multicolumn{1}{c}{n/a} \\
Simplex & $1.68\times 10^{-1}$(--) & $2.91\times 10^{-1}$(--) & $5.27\times 10^{-1}$(--) & $1.50\times 10^{-3}$(--) & $1.06\times 10^{-13}$(69) & $7.41\times 10^{-9}$(81) & $<10^{-16}$(58) \\
PSD & $2.37\times 10^{-5}$(--) & $4.37\times 10^{-4}$(--) & $4.97\times 10^{-2}$(--) & $1.63\times 10^{-2}$(--) & $1.17\times 10^{-11}$(22) & $1.17\times 10^{-11}$(18) & \multicolumn{1}{c}{n/a} \\
\midrule
\multicolumn{8}{l}{\emph{Euclidean-quadratic objectives}}\\
Orthant & $<10^{-16}$(8) & $8.88\times 10^{-16}$(16) & $1.04\times 10^{-7}$(127) & $1.14\times 10^{-3}$(--) & $3.89\times 10^{-8}$(118) & $1.99\times 10^{-7}$(113) & \multicolumn{1}{c}{n/a} \\
Simplex & $<10^{-16}$(5) & $<10^{-16}$(6) & $<10^{-16}$(36) & $1.75\times 10^{-5}$(--) & $3.79\times 10^{-6}$(--) & $6.81\times 10^{-9}$(43) & $<10^{-16}$(49) \\
PSD & $3.62\times 10^{-10}$(58) & $3.18\times 10^{-9}$(80) & $1.32\times 10^{-1}$(--) & $1.76\times 10^{-2}$(--) & $1.30\times 10^{-1}$(--) & $3.17\times 10^{-3}$(--) & \multicolumn{1}{c}{n/a} \\
\bottomrule
\end{tabular}
\end{table}

The two families give complementary pictures, and the contrast between them is the main empirical message.

\paragraph{Family A.}
When the objective is a convex quadratic in the chart variables, GGD and AGGD are the only methods that reach the $10^{-6}$ threshold on all three benchmarks, and they do so on every one of the five seeds (median first hitting iteration $47$/$58$ on the orthant, $73$/$86$ on the simplex, $32$/$23$ on the PSD cone for GGD/AGGD).
On the simplex the spherical variant GGD-S is faster still ($58$ iterations at the reported seed, median $58$ over five seeds) and drives the gap to $10^{-16}$, although the objective is quadratic in the \emph{affine} chart and not in the spherical one.
On the orthant, entropic mirror descent is competitive ($60$ iterations at the reported seed, $4$ of $5$ seeds within budget), which is consistent with GGD and MD being two discretizations of the same natural-gradient flow (\Cref{sec:ggd-vs-mgd}); the accelerated mirror scheme is not.
The projected Euclidean methods stall on the orthant and simplex instances: once a coordinate is clipped to zero, the singular gradient of $\ell$ forces a vanishing step, which is the caveat stated above rather than a failure of projection as such.
On the PSD instance both chart methods converge in about twenty iterations while none of the other four reaches the threshold.
Acceleration helps within the geodesic family on the PSD cone and is neutral or slightly harmful on the orthant and simplex, where GGD with the tuned step is already linearly convergent.

\paragraph{Family B.}
When the objective is a smooth Euclidean quadratic, the ranking reverses.
Projected gradient and its accelerated version reach the threshold on all three benchmarks and on all seeds (median $17$/$16$ iterations on the orthant, $5$/$6$ on the simplex, $26$/$34$ on the PSD cone), and their final gaps on the orthant and simplex are at rounding level: the projection identifies the active face in finitely many iterations (\Cref{rem:active-face-vs-projection}) and the problem then reduces to an unconstrained quadratic on that face.
The chart methods converge, but at a slower linear rate: on the orthant GGD and AGGD reach $10^{-6}$ around iteration $115$ at the reported seed and only on one or two seeds out of five within the budget; on the simplex AGGD reaches it in $43$ iterations while GGD does not, and GGD-S reaches it in $49$ iterations on every seed (median $26$), with final gap $<10^{-16}$---the only chart method in this family whose behavior matches the projected ones; on the PSD cone neither GGD nor AGGD reaches the threshold, AGGD ending at $3\times10^{-3}$.
Entropic mirror descent behaves like GGD on the orthant and better than it on the simplex; the Burg mirror pair is the weakest family on the PSD cone in both families.

\paragraph{Reading.}
The comparison isolates what the chart geometry buys.
When $\ell$ is aligned with the chart---convex in the lifted variables, singular or ill-conditioned in $x$---the geodesic methods inherit the full Euclidean theory on the chart and the $x$-space methods do not, and the gap in \Cref{fig:numerics-main} is large.
When $\ell$ is a well-conditioned quadratic in $x$, projection is hard to beat: it identifies the face in finite time, whereas the chart methods approach it only geometrically, at the coordinatewise rate of \Cref{prop:active-face}, and on the PSD cone the composition with $L\mapsto LL^\top$ degrades the conditioning of the lifted problem.
Neither family supports a claim that GGD/AGGD dominate projected methods in general; what they support is that the appropriate discretization is the one whose geometry matches the objective, which is the design principle behind the framework.
The simplex panels illustrate \Cref{prop:sphere-rates}(iii): both families satisfy strict complementarity, and the spherical chart converges linearly at every seed, faster than the affine chart on which the transfer principle applies; \Cref{rem:sphere-rates-scope}(4) reports the degenerate instance on which the linear rate is lost.

\subsection{Boundary minimizers and active-face identification}
\label{subsec:boundary-regime}

The bottom rows of \Cref{fig:numerics-main,fig:boundary-comparisons} report a \emph{boundary-leakage} observable, which measures how each method approaches the optimal face:
\begin{itemize}[leftmargin=1.2cm]
\item \textbf{Orthant/Simplex:} $\displaystyle\text{leakage}_k \coloneqq \sum_{i\notin S^*} x_{k,i}$,
where $S^*=\{i: x^*_i>0\}$ is the support of the minimizer.
\item \textbf{PSD cone:}
$\displaystyle\text{leakage}_k \coloneqq \sum_{j>r^*}\sigma_j(X_k)$,
where $\sigma_1(X_k)\ge\cdots\ge\sigma_n(X_k)$ are the eigenvalues and $r^*=\mathrm{rank}(X^*)$.
\end{itemize}

The leakage curves make the dichotomy of \Cref{prop:active-face} and \Cref{rem:active-face-vs-projection} visible.
For the projected methods the leakage drops to exactly zero (to the threshold $\varepsilon$ on the PSD cone) at a finite iteration in Family B, and stays there.
For GGD and AGGD the leakage decays geometrically in both families: in the orthant the decay factor per coordinate is $|1-\frac{\eta}{2}\partial_i\ell(x^*)|^2$, and the curves are straight lines on the logarithmic scale down to the numerical floor, without ever reaching zero.
Mirror descent, which keeps iterates in the interior by construction, shows the same geometric behavior on the orthant and simplex and a much slower one on the PSD cone.
In Family A the ordering of the leakage curves coincides with that of the objective gaps: the chart methods drive the inactive mass to $10^{-12}$--$10^{-15}$ while the projected methods, blocked by the singular gradient, do not leave the initial order of magnitude on the orthant and simplex.

For the simplex and SPD instances of Family A, where no global lift is available and the minimizer lies on a proper face, the relevant guarantee is the boundary extension \Cref{cor:O1k-boundary}: the boundary chart divergence $\overline D_\chi(x^*,x_0)$ is finite for the parametrizations of \Cref{ex:simplex-normalized-square,ex:spd-cholesky}, and the local $O(1/k)$ rate carries over to the boundary minimizer up to the first chart exit.
With the tuned steps that exit happens early: as reported in \Cref{subsec:chart-exits}, GGD in the affine simplex chart is outside the chart in almost every iteration of this family, whereas GGD in the Cholesky chart never leaves it.
The practical message is geometry dependent: the chart methods are the right tool when the difficulty is that the objective is regular in the chart and singular or badly aligned in $x$, and projection is the right tool when the objective is regular in $x$ and exact active-set identification is what matters.

\subsection{Chart exits}
\label{subsec:chart-exits}

With the tuned steps most runs are outside the regime of the theorems, and we report how.
GGD and AGGD are run without reflection, as unconstrained steps in the chart variables mapped through $\phi$.
On the orthant and in the Cholesky chart, sign changes are symmetries of $\phi$, so for GGD this produces the same iterates $x_k$ as the reflected iteration, and the number of sign changes counts the iterations in which the reflection acts.
At the reported seed this happens in $149$ of $150$ iterations on the orthant in Family A, where the inactive chart coordinates oscillate around zero, against one in Family B, and in none (Family A) or one (Family B) in the Cholesky chart.
GGD-S reflects in $143$ iterations in Family A and never in Family B.
In the affine simplex chart sign changes are not symmetries: the chart iterates are outside the chart in $149$ (Family A) and $11$ (Family B) of $150$ iterations, so these runs are feasible continuations in the sense of \Cref{rem:global-exp-continuation}, not geodesic steps.
The extrapolated points of AGGD are outside the chart in most iterations on every benchmark.
Family B is thus the family in which GGD on the orthant and GGD-S operate as the intrinsic methods analyzed in \Cref{sec:orthant-kl,subsec:sphere-rates}, with steps above the proven thresholds.

\subsection{Likelihood objectives}
\label{subsec:likelihood}

\begin{table}[t]
\caption{Likelihood objectives, $500$ iterations, five seeds: number of seeds on which the gap falls below $10^{-6}$, and median final gap. EM is the classical multiplicative update (Richardson--Lucy on the orthant).}
\label{tab:numerics-likelihood}
\centering
\scriptsize
\setlength{\tabcolsep}{4pt}
\begin{tabular}{@{}lcccc@{}}
\toprule
 & Poisson deconv. & Poisson, dense & Mixture & Gaussian \\
 & $\R_+^{64}$ & $\R_+^{40}$ & simplex, $n=60$ & $5\times5$ \\
\midrule
PGD & 1/5,\ $6.2\mathrm{e}{-4}$ & 0/5,\ $1.2\mathrm{e}{-5}$ & 0/5,\ $1.0\mathrm{e}{-3}$ & 0/5,\ $9.0\mathrm{e}{0}$ \\
APGD & 2/5,\ $1.2\mathrm{e}{-6}$ & 5/5,\ $2.1\mathrm{e}{-8}$ & 1/5,\ $4.9\mathrm{e}{-6}$ & 1/5,\ $3.3\mathrm{e}{-1}$ \\
MD & 1/5,\ $4.0\mathrm{e}{-5}$ & 0/5,\ $3.9\mathrm{e}{-4}$ & 0/5,\ $3.1\mathrm{e}{-4}$ & 5/5,\ $<\!10^{-16}$ \\
AMD & 0/5,\ $4.1\mathrm{e}{-6}$ & 0/5,\ $9.6\mathrm{e}{-6}$ & 0/5,\ $1.6\mathrm{e}{-6}$ & 5/5,\ $<\!10^{-16}$ \\
GGD & 1/5,\ $4.3\mathrm{e}{-5}$ & 0/5,\ $3.9\mathrm{e}{-4}$ & 0/5,\ $3.5\mathrm{e}{-4}$ & 5/5,\ $<\!10^{-16}$ \\
AGGD & 5/5,\ $3.7\mathrm{e}{-8}$ & 5/5,\ $3.6\mathrm{e}{-7}$ & 4/5,\ $7.0\mathrm{e}{-7}$ & 5/5,\ $1.8\mathrm{e}{-15}$ \\
GGD-S & n/a & n/a & 0/5,\ $2.0\mathrm{e}{-4}$ & n/a \\
EM & 0/5,\ $2.6\mathrm{e}{-4}$ & 0/5,\ $1.3\mathrm{e}{-3}$ & 0/5,\ $5.8\mathrm{e}{-4}$ & n/a \\
\bottomrule
\end{tabular}
\end{table}

\begin{figure}[t]
\centering
\includegraphics[width=\textwidth]{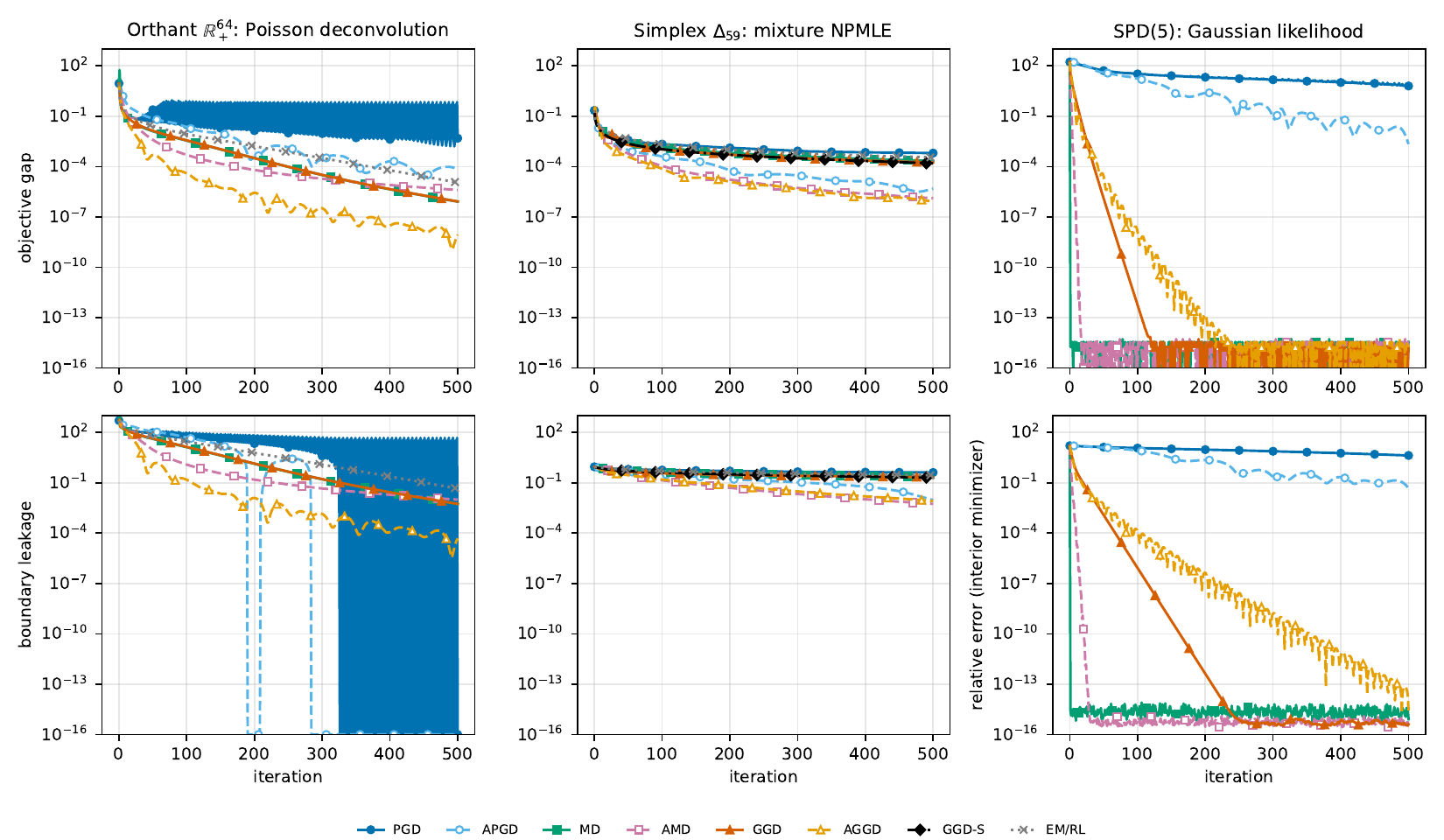}
\caption{Likelihood objectives, $500$ iterations, reported seed: Poisson deconvolution, mixture, and Gaussian likelihood. Top: objective gap. Bottom: boundary leakage (relative error for the Gaussian problem, whose minimizer is interior). The oscillation of PGD on the first problem is an effect of the constant step.}
\label{fig:numerics-likelihood}
\end{figure}

As a test on problems that are not built around a chart, we ran the same protocol, with budgets of $150$ and $500$ iterations, on four maximum-likelihood problems:
Poisson deconvolution on $\R_+^{64}$, $\ell(x)=\sum_j\big(\inner{a_j}{x}-b_j\log\inner{a_j}{x}\big)$ with a banded blur and a sparse signal, for which $\nabla\ell$ is unbounded on part of the boundary;
the same model with a dense design on $\R_+^{40}$, for which it is bounded;
nonparametric maximum likelihood for a Gaussian location mixture, $\ell(x)=-\frac1m\sum_j\log\inner{a_j}{x}$ on the simplex with $n=60$;
and the Gaussian likelihood $\ell(X)=\operatorname{tr}(SX)-\log\det X$ on $5\times5$ matrices, whose minimizer $S^{-1}$ is interior.
The minimizers of the first three are sparse and satisfy strict complementarity with small margins; the reference optimal values are certified to $10^{-13}$ by duality bounds.
Within $150$ iterations the tolerance is reached on a single seed, by APGD, on the orthant and simplex problems; \Cref{tab:numerics-likelihood} reports the $500$-iteration results.

The picture is mixed.
AGGD is the only method that reaches the tolerance on every seed in the Poisson deconvolution problem, and it does so on four seeds in the mixture problem, where the accelerated mirror method is close in median.
On the dense Poisson control APGD is faster, with AGGD second.
On the Gaussian likelihood, which is the Burg potential plus a linear term, mirror descent is exact in one step with unit step size; GGD and AGGD reach machine precision, and the projected methods fail at this conditioning.
Plain GGD never wins: on the orthant it is indistinguishable from entropic mirror descent, as expected from two discretizations of the same flow, and the classical multiplicative update is slower than both.
Two qualifications apply.
The projected baselines use a constant step, which penalizes them on the deconvolution problem, where a projection can make the objective infinite; a line search was not tested.
And the runs in which AGGD does well are outside every theorem of this paper: its extrapolated points lie outside the chart at almost every iteration, and on the simplex it runs in the affine chart as a feasible continuation.
GGD-S, by contrast, never left the chart on these problems.

\section{Discussion and outlook}
\label{sec:discussion}

We have developed a projection-free framework for constrained convex optimization based on
parametrization-induced Riemannian geometry. The framework yields intrinsic geodesic algorithms
whose $O(1/k)$, $O(1/k^2)$, and linear guarantees on chart regions are transferred from the
Euclidean theory through the chart isometry, under hypotheses stated on the original pair
$(U,\ell)$, and it identifies the positive orthant and, through the spherical chart, the simplex
as cases where exit-time restrictions disappear and a global $O(1/k)$ rate holds under convexity and
smoothness of $\ell$ alone, for minimizers on arbitrary faces. %
The numerical experiments in \Cref{sec:numerics} confirm that the most effective discretization
depends strongly on the alignment between the objective and the chosen chart geometry,
and that the proposed methods are advantageous precisely when the objective is regular in the chart
variables and singular or badly conditioned in $x$; when the objective is a well-conditioned quadratic in
$x$, projection with its finite-time face identification remains the better choice (\Cref{subsec:results}). %
On likelihood objectives with singular gradients the accelerated chart method was the most reliable in our tests, in a regime that the theory does not cover (\Cref{subsec:likelihood}). %

Several directions remain open.
First, the identification of further constraint sets admitting global lifts beyond the orthant
would significantly expand the practical reach of the framework; \Cref{rem:global-lifts-beyond-orthant} isolates the two ingredients of the chart-distance argument---a non-expansive canonical fiber selection and a flat chart---and shows that the simplex and the SPD cone each satisfy at most one of them. %
Second, the extension to stochastic gradients---replacing $\nabla\ell$ with an unbiased
estimator---is natural for large-scale machine learning applications; the analysis would require
controlling the interaction between gradient noise and the nonlinear chart map.
Third, we note that verifying the no-exit condition for a given parametrization and step size can
in some cases be as demanding as computing a projection; understanding when the geometric approach
provides a genuine computational advantage over projection-based methods is an important practical
question.
Finally, continuous-time acceleration, which we treat in a separate note in the Hessian regime, raises the question of
more general Lyapunov constructions based on non-Bregman canonical divergences. %

A few additional directions deserve explicit mention.
\emph{Composite/proximal extensions.} The chart-to-Euclidean reduction extends formally to
composite objectives $\ell(x)+r(x)$ via the lifted problem $L(z)+R(z)$ with $R=r\circ\phi$, but
preserving convexity of $R$ on $V$ is a strong constraint on the regularizer. Identifying the
classes of regularizers $r$ that compose cleanly with each chart (e.g.,\ separable $r$ on the
orthant, entropic $r$ on the simplex, log-determinant $r$ on the SPD cone) and yield closed-form
proximal operators on the lifted side appears to be a tractable starting point.
\emph{Quantitative active-face identification.} Classical results
\cite{BurkeMore1988,HareLewis2004} show that projected gradient methods identify the active
constraints of the optimal face in finitely many iterations under strict complementarity.
For the orthant square chart this finite-time behavior provably \emph{fails}:
\Cref{prop:active-face} shows that under strict complementarity GGD drives each boundary coordinate
to zero at a coordinatewise \emph{linear} rate $|1-\tfrac{\eta}{2}\partial_i\ell(x^*)|$, decoupled
from the global function-value rate, but---lacking the clipping of a projection---never in finite
time (\Cref{rem:active-face-vs-projection}). Whether an analogous coordinatewise linear-rate
identification holds for the simplex and SPD charts, and how the rate depends on the chart geometry,
is the natural open question; the boundary-aligned experiments of \Cref{subsec:boundary-regime} are
consistent with this geometric (rather than finite-time) picture.
\emph{Step sizes, acceleration, and the SPD cone.}
On the orthant and, through the spherical chart, on the simplex, the geodesic step has global descent without exit time, an $O(1/k)$ rate under convexity and smoothness of $\ell$ alone with the Kullback--Leibler constant of entropic mirror descent, and a local linear rate under strict complementarity (\Cref{thm:orthant-kl,prop:orthant-linear,prop:sphere-rates,prop:sphere-kl}).
Three questions remain.
The step sizes allowed by the Kullback--Leibler argument ($1/\beta_0$ and $1/(20\beta_S)$) are more conservative than those needed for descent, and far below the tuned steps of \Cref{sec:numerics}; whether the rate survives up to the descent threshold is open.
The argument is tied to plain gradient steps: we know of no accelerated counterpart, and the accelerated global statement on the orthant remains restricted to problems minimized at the vertex (\Cref{rem:orthant-hypotheses}).
What we do have is local: at non-degenerate minimizers on arbitrary faces the lift is strongly convex and AGGD converges at the accelerated linear rate (\Cref{thm:orthant-local-accel}), and the global $O(1/k^2)$ bound of the convex theory was never violated in our tests (\Cref{rem:orthant-accel-global}); proving or refuting it is, in our view, the main open question left by this paper. %
Finally, we know of no potential whose Hessian metric is the Cholesky metric on the SPD cone, so the mechanism---a dually flat structure sharing the metric of the chart---has no obvious analogue there.

\appendix

\section{Canonical-divergence viewpoints beyond the Riemannian baseline}
\label{sec:canonical} %

The chart-local theory of the main text uses only the Riemannian canonical divergence $\frac12 d_g^2$; the Bregman divergence of this appendix reappears, in discrete time, in \Cref{thm:orthant-kl,prop:sphere-kl}. %
This appendix records the broader Information-Geometric template behind that argument, together with the Hessian/Bregman specialization.

\begin{assumption}[Integrability identity for a divergence]
\label{ass:integrability}
Assume $(U,g,\nabla,\nabla^*)$ is a statistical manifold and $\Div:U\times U\to\R$ is $C^1$ such that for each fixed $p\in U$,
\begin{equation}
-\grad_g^{(2)}\Div(p\Vert q) = \Logn_q(p),
\label{eq:integrability}
\end{equation}
where $\grad_g^{(2)}$ denotes the Riemannian gradient with respect to the \emph{second} argument (evaluated at $q$), and $\Logn_q(p)$ is the inverse $\nabla$-exponential map at $q$ pointing to $p$.
\end{assumption}

\begin{remark}[How to read \Cref{ass:integrability}]
For a fixed $p$, the function $q\mapsto \Div(p\Vert q)$ plays the role of a Lyapunov distance-like term.
Condition \eqref{eq:integrability} says that its steepest descent direction (with respect to $g$) agrees with the $\nabla$-difference vector field $q\mapsto \Logn_q(p)$.
This is automatic in the Riemannian case ($\Div=\frac12\dist_g^2$, $\nabla=\nabla^{LC}$) and in the dually flat/Hessian case ($\Div$ is Bregman, $\nabla$ is flat); see \Cref{lem:grad-dist2,lem:breg-integrability}.
\end{remark}

\begin{definition}[$\nabla$-geodesic convexity]
A function $\ell:U\to\R$ is \emph{$\nabla$-geodesically convex} if it is convex along $\nabla$-geodesics.
\end{definition}

\begin{lemma}[First-order inequality for $\nabla$-geodesic convexity]
\label{lem:first-order-nabla}
If $\ell$ is $\nabla$-geodesically convex, then for all $x,y\in U$,
\[
\ell(y)\ge \ell(x) + \inner{\grad_g\ell(x)}{\Logn_x(y)}_x.
\]
\end{lemma}

\begin{proof}
Let $\gamma$ be the $\nabla$-geodesic from $x$ to $y$ and set $h(t)=\ell(\gamma(t))$.
Convexity gives $h(1)\ge h(0)+h'(0)$.
Moreover $h'(0)=\dd\ell_x(\dot\gamma(0))=\inner{\grad_g\ell(x)}{\dot\gamma(0)}_x$ and $\dot\gamma(0)=\Logn_x(y)$.
\end{proof}

\begin{theorem}[A canonical-divergence Lyapunov template]
\label{thm:general-IG-template}
Under \Cref{ass:integrability}, suppose that $\ell$ is $\nabla$-geodesically convex and admits a minimizer $x^*\in\argmin_{x\in U}\ell(x)$.
Assume furthermore that $\Logn_{x(t)}(x^*)$ is well-defined for all $t\ge 0$ along the trajectory
(this holds, e.g., when $U$ is $\nabla$-convex).
Let $x(t)$ solve the natural gradient flow $\dot x=-\grad_g\ell(x)$. Then for all $t>0$,
\[
\ell(x(t))-\ell(x^*) \le \frac{\Div(x^*\Vert x(0))}{t}.
\]
\end{theorem}

\begin{proof}
Define the Lyapunov functional
\[
E(t)=t(\ell(x(t))-\ell(x^*))+\Div(x^*\Vert x(t)).
\]
Differentiating and using the chain rule and \Cref{ass:integrability},
\[
\frac{\dd}{\dd t}\Div(x^*\Vert x(t))
=
\inner{\grad_g^{(2)}\Div(x^*\Vert x(t))}{\dot x(t)}_{x(t)}
=
-\inner{\Logn_{x(t)}(x^*)}{\dot x(t)}_{x(t)}.
\]
Substitute $\dot x=-\grad_g\ell(x)$:
\[
\dot E(t)=\ell(x)-\ell(x^*)-t\|\grad_g\ell(x)\|_x^2+\inner{\Logn_x(x^*)}{\grad_g\ell(x)}_x.
\]
By \Cref{lem:first-order-nabla} with $y=x^*$,
\[
\ell(x)-\ell(x^*)+\inner{\Logn_x(x^*)}{\grad_g\ell(x)}_x\le 0,
\]
hence $\dot E(t)\le 0$.
Therefore $E(t)\le E(0)=\Div(x^*\Vert x(0))$, implying
$t(\ell(x(t))-\ell(x^*))\le \Div(x^*\Vert x(0))$.
\end{proof}

\begin{remark}[Hierarchy of assumptions]
\Cref{ass:integrability} is \emph{strictly weaker} than requiring that $g$ be Hessian (dually flat): the latter implies the existence of a Bregman canonical divergence satisfying \eqref{eq:integrability}, but \eqref{eq:integrability} may hold in settings that are not dually flat.
Conversely, the Riemannian case ($\nabla=\nabla^*=\nabla^{LC}$, $\Div=\tfrac12\dist_g^2$) provides another large class where \eqref{eq:integrability} holds without requiring any Hessian structure.
\end{remark}

\begin{assumption}[Hessian metric / dually flat case]
\label{ass:hessian}
Assume $g$ is a Hessian metric: there exists a $C^2$ strictly convex potential $\psi$ on $U$ such that, in affine coordinates,
\[
g=\nabla^2\psi.
\]
Let $\nabla$ denote the flat affine connection in these coordinates (so $\nabla$-geodesics are straight lines).
\end{assumption}

The Bregman divergence is
\[
\Breg(p,q)=\psi(p)-\psi(q)-\inner{\nabla\psi(q)}{p-q}.
\]

\begin{lemma}[Bregman integrability identity (Hessian case)]
\label{lem:breg-integrability}
Under \Cref{ass:hessian}, the Bregman divergence satisfies the integrability identity \Cref{ass:integrability}:
\[
-\grad_g^{(2)}\Breg(p,q)=\Logn_q(p)\qquad \forall p,q\in U.
\]
\end{lemma}

\begin{proof}
Work in the affine coordinates from \Cref{ass:hessian}, so $U$ is an open subset of $\R^n$, $\nabla$ is the standard flat connection, and $g(q)=\nabla^2\psi(q)$.
Differentiate $\Breg(p,q)=\psi(p)-\psi(q)-\inner{\nabla\psi(q)}{p-q}$ with respect to $q$:
\[
\nabla_q \Breg(p,q)
= -\nabla\psi(q) -\Big(\nabla^2\psi(q)(p-q)-\nabla\psi(q)\Big)
= -\nabla^2\psi(q)(p-q).
\]
Thus, $\nabla_q \Breg(p,q)=g(q)(q-p)$.
The Riemannian gradient (with respect to the second argument) is therefore
\[
\grad_g^{(2)}\Breg(p,q)=g(q)^{-1}\nabla_q\Breg(p,q)=q-p,
\]
so $-\grad_g^{(2)}\Breg(p,q)=p-q$.
Since $\nabla$ is flat in these coordinates, $\Logn_q(p)=p-q$, completing the proof.
\end{proof}

\begin{corollary}[$O(1/t)$ via Bregman (dually flat/Hessian)]
\label{cor:O1t-breg}
Under \Cref{ass:hessian} and convexity of $\ell$ in the affine coordinates,
\[
\ell(x(t))-\ell(x^*) \le \frac{\Breg(x^*,x(0))}{t}.
\]
\end{corollary}

\begin{proof}
Apply \Cref{thm:general-IG-template} with $\Div=\Breg$.
By \Cref{lem:breg-integrability}, \Cref{ass:integrability} holds.
In affine coordinates, $\nabla$-geodesic convexity is ordinary convexity.
\end{proof}

\section{Related work}
\label{sec:related}

We position our contribution relative to four intersecting literatures.

\subsection{Mirror descent, Bregman geometry, dual flatness, and primal discretizations}

Mirror descent and its variants are classically expressed in terms of Bregman divergences,
mirror maps, and dual coordinates; see, e.g.,
\cite{NemirovskiYudin,AmariNagaoka,BubeckConvex}.
In dually flat Information Geometry (both $\nabla$ and $\nabla^*$ flat), the canonical divergence
coincides with a Bregman/Legendre divergence in the sense of Amari--Nagaoka \cite{AmariNagaoka}.
Continuous-time and discrete-time accelerated mirror-descent dynamics closely related to this
Bregman/Hessian viewpoint were studied in \cite{krichene2015accelerated}.

A complementary primal-only perspective was developed by
Gunasekar, Woodworth, and Srebro \cite{GunasekarWoodworthSrebro2021}.
In the Hessian case
\[
g=\nabla^2\psi,
\]
they interpret classical mirror descent as a \emph{partial discretization} of the corresponding
Riemannian gradient flow, whereas natural gradient descent corresponds to a \emph{full}
forward-Euler discretization.
This clarifies why the two methods share the same infinitesimal limit yet generally differ at
finite step size.
Their analysis also emphasizes that classical mirror descent is tied to a Hessian/potential
representation and is therefore not, in general, a geodesic intrinsic method.

Our framework intersects this viewpoint but has a different emphasis.
We start from a smooth surjective parametrization
\[
\phi:\mathbb{R}^m\to\overline U
\]
and the induced pullback metric on the original constrained domain $U$.
Our primary goal is not to redefine mirror descent in arbitrary geometry, but to obtain explicit
chart-geodesic updates, local rate theorems, and special global-lift consequences directly on the
original feasible set.
When the induced metric is Hessian and the chart aligns with affine coordinates, our framework
recovers the familiar Bregman/dually flat picture; outside that regime, the natural baseline
remains the Levi--Civita/Riemannian geometry rather than classical mirror descent.

\subsection{Natural gradients and Information Geometry}
Natural gradient methods originate from Information Geometry as steepest descent under the Fisher metric \cite{AmariNagaoka}. Beyond dually flat manifolds, Ay--Amari define a canonical divergence via geodesic integration of the inverse exponential map \cite{AyAmari2015}. Felice--Ay further develop canonical divergence constructions and their duals on dually convex sets \cite{FeliceAy2021}. We leverage this IG language in two different ways:
(i) the chart induces a metric and therefore a natural gradient;
(ii) canonical divergences provide Lyapunov functionals.
For us, the Riemannian divergence $\frac12\dist_g^2$ already suffices for the $O(1/t)$ natural-gradient flow,
whereas the Bregman divergence enters only in the dually flat specialization used for the continuous-time
accelerated Lyapunov argument.

\subsection{Riemannian optimization and geodesic/retraction methods}
Riemannian gradient descent and related methods are typically developed for intrinsically constrained
problems on manifolds, using exponential maps or retractions; see, e.g.,
\cite{AbsilMahonySepulchre,BoumalBook}.
Our setting is different: the feasible region is a subset $U\subset\R^n$ (with boundary), and we use a
parametrization to induce a metric that makes chart-lines correspond to geodesics, yielding geodesic steps
computable by Euclidean steps in the chart.
Here and throughout, ``intrinsic'' means intrinsic on $U$ once the induced metric $g$ is fixed;
it does not mean independent of the choice of inducing parametrization $\phi$.

\subsection{Constraint handling by parametrization (simplex/polyhedra)}
A growing literature uses smooth parametrizations to enforce constraints implicitly, e.g.,\ simplex-to-sphere and Hadamard-type parametrizations \cite{LMY23,TangToh2024}, and analyses of how parametrizations reshape optimization landscapes \cite{LevinKileelBoumal2024}. We connect this paradigm systematically with Information Geometry: charts induce metrics, geodesics, and canonical divergences.

\paragraph{Relation to landscape-based parametrization frameworks.}
Levin--Kileel--Boumal \cite{LevinKileelBoumal2024} study how a smooth surjective parametrization links an optimization problem on a constrained set to a lifted smooth problem on the parameter space, with the goal of either solving the original problem there or analyzing how the parametrization reshapes the landscape. Our use of parametrizations serves a different purpose. We use a surjective map $\phi$ primarily to transport Euclidean geometry from an ambient chart to the original feasible set $U$ through the pullback metric $g=(\chi)^*\langle\cdot,\cdot\rangle$. The resulting method is defined intrinsically on $(U,g)$ as a geodesic step $x_+=\Exp_x^{LC}(-\eta\,\grad_g \ell(x))$, so iterates evolve in the original space without projections; the chart is used only to compute geodesics and the corresponding $\Exp/\Log$ maps explicitly.

\section{Information-Geometry background}
\label{sec:IG-background}

\subsection{Dualistic structures and statistical manifolds}

\begin{definition}[Dualistic structure]
Let $\mathcal M$ be a smooth manifold. A \emph{dualistic structure} on $\mathcal M$ is a triple $(g,\nabla,\nabla^*)$ where $g$ is a Riemannian metric and $\nabla,\nabla^*$ are affine connections on $\T \mathcal M$ such that, for all vector fields $X,Y,Z$,
\begin{equation}
X\,g(Y,Z) = g(\nabla_X Y, Z) + g(Y,\nabla^*_X Z).
\label{eq:dualistic-condition}
\end{equation}
If $\nabla$ and $\nabla^*$ are torsion-free, $(\mathcal M,g,\nabla,\nabla^*)$ is called a \emph{statistical manifold}.
\end{definition}

\begin{remark}[Riemannian case]
When $\nabla=\nabla^*=\nabla^{LC}$, we are in the usual Riemannian case. Canonical divergences then reduce to squared-distance energies.
\end{remark}

\subsection{Canonical divergences (Ay--Amari; Felice--Ay)}
Ay--Amari define a canonical divergence by integrating the squared speed of $\nabla$-geodesics \cite{AyAmari2015}:
\begin{equation}
\Div_{\mathrm{AA}}(p\Vert q)
=
\int_0^1 t\,\norm{\dot \gamma_{p,q}(t)}_{g}^2\,\dd t,
\label{eq:AA-divergence}
\end{equation}
where $\gamma_{p,q}$ is the $\nabla$-geodesic from $p$ to $q$. In the Riemannian case, $\Div_{\mathrm{AA}}=\frac12\dist_g^2$ \cite{AyAmari2015}. Felice--Ay provide related canonical divergences (and dual divergences) via Gauss-lemma-type constructions \cite{FeliceAy2021}.

\begin{remark}[What we use and notational conventions]
\label{rem:divergence-notation}
Our baseline dynamics are defined by the chart-induced metric, thus the minimal canonical divergence always available is the Riemannian canonical divergence
\[
\Div_{\mathrm{R}}(p\Vert q) \coloneqq \frac12\,\dist_g(p,q)^2.
\]
This is sufficient for the $O(1/t)$ natural-gradient analysis.
In the dually flat/Hessian setting, the canonical divergence becomes Bregman/Amari--Nagaoka, which is the
structure behind the Kullback--Leibler Lyapunov arguments of \Cref{thm:orthant-kl,prop:sphere-kl}. %

\emph{Notational convention.}
Throughout, the letter $D$ denotes divergences: $\Div_{\mathrm{R}}$, $\Div_{\mathrm{AA}}$
for canonical divergences (written with the ``parallel'' separator $p\Vert q$);
$\Breg(p,q)$ for the Bregman divergence (written with a comma);
and $D_\chi(x,y)$ for the chart divergence of \Cref{def:chart-divergence} (also with a comma).
The second derivative $D^2\phi$ of the parametrization always carries a superscript~$2$.
\end{remark}

\subsection{Geodesic Gradient Descent (GGD) versus Mirror Descent (MD)}
\label{sec:ggd-vs-mgd}

We compare our Geodesic Gradient Descent (GGD) with Mirror Descent (MD), also known as \emph{mirror descent}.
Both methods can be seen as ``gradient steps in non-Euclidean geometry'', but they encode geometry in different ways:
GGD is driven by a \emph{chart} $\phi$ (hence by the Levi--Civita exponential map of the induced metric),
whereas MD is driven by a \emph{Legendre potential} $\psi$ (hence by a Bregman divergence and dual coordinates).

\paragraph{Primal--chart--dual dictionary (informal).}
Let $U\subset\R^n$ be the (open) feasible set and $\ell:U\to\R$ be differentiable.
{\small
\[
\begin{array}{cccccc}
\text{chart variable } z \in V
& \xrightarrow{\ \ \phi\ \ } &
\text{primal variable } x\in U
& \xrightarrow{\ \ \nabla\psi\ \ } &
\text{dual variable } y\in (\R^n)^*
\\[2mm]
\text{GD on } L=\ell\circ\phi
&&
\text{GGD step } x_{+}=\Exp_x^{LC}(\cdot)
&&
\text{MD step } y_{+}=y-\eta\nabla\ell(x)
\end{array}
\]
}
GGD uses the chart $z=\chi(x)$ to make geodesics straight in $z$;
MD uses the mirror map $y=\nabla\psi(x)$ to make steps straight in $y$.

\subsubsection{Discrete updates: definitions}

\paragraph{GGD.}
Given a Riemannian metric $g$ on $U$ (in our setting, induced by a chart $\phi$) and step size $\eta>0$,
GGD performs the Levi--Civita (Riemannian) exponential step
\begin{equation}
x^{\mathrm{GGD}}_{+}
=
\Exp^{LC}_x\!\big(-\eta\,\grad_g \ell(x)\big),
\qquad \grad_g\ell(x)=g(x)^{-1}\nabla\ell(x).
\label{eq:GGD-vs-MD:GGD}
\end{equation}
When $g$ is induced by a chart $\phi:V\to U$ (so that $\chi$ is an isometry), the intrinsic step is obtained by the Euclidean chart update
\[
z_{+}=z-\eta\nabla L(z)
\]
provided the segment $[z,z_{+}]$ remains in $V$; in that case
\[
x_{+}=\phi(z_{+})=\Exp_x^{LC}\!\big(-\eta\,\grad_g\ell(x)\big).
\]
Without this admissibility condition, the same formula $x_{+}=\phi(z_{+})$ still defines a feasible continuation in $\overline U$, but not in general the intrinsic Levi--Civita step.

\paragraph{MD / mirror descent.}
Fix a Legendre (strictly convex, essentially smooth) potential $\psi:U\to\R$ and its Bregman divergence
\[
D_\psi(u\Vert v)=\psi(u)-\psi(v)-\langle\nabla\psi(v),u-v\rangle.
\]
The standard mirror descent step is
\begin{equation}
x^{\mathrm{MD}}_{+}
=
\arg\min_{u\in U}\Big\{
\eta\langle\nabla\ell(x),u\rangle + D_\psi(u\Vert x)
\Big\}.
\label{eq:GGD-vs-MD:MD-prox}
\end{equation}
When $\psi$ is Legendre and $U$ is compatible (no additional hard constraint in the prox),
this is equivalent to the dual update
\begin{equation}
\nabla\psi(x^{\mathrm{MD}}_{+})=\nabla\psi(x)-\eta\nabla\ell(x),
\qquad
x^{\mathrm{MD}}_{+}=\nabla\psi^*\!\big(\nabla\psi(x)-\eta\nabla\ell(x)\big).
\label{eq:GGD-vs-MD:MD-dual}
\end{equation}

\subsubsection{Continuous-time: mirror flow equals natural gradient flow (Hessian case)}

The link between MD and natural gradients is clearest in continuous time. %
Assume that $\psi\in C^2$ and define the Hessian metric
\begin{equation}
g(x)\coloneqq \nabla^2\psi(x).
\label{eq:GGD-vs-MD:hessian-metric}
\end{equation}

\begin{proposition}[Mirror flow equals natural gradient flow when $g=\nabla^2\psi$]
\label{prop:GGD-vs-MD:flow-equivalence}
Let $\psi$ be Legendre and $C^2$ on $U$, and set $g=\nabla^2\psi$.
Consider the \emph{mirror flow} in dual coordinates $y(t)=\nabla\psi(x(t))$:
\begin{equation}
\dot y(t)=-\nabla\ell(x(t)),
\qquad y(t)=\nabla\psi(x(t)).
\label{eq:GGD-vs-MD:mirror-flow}
\end{equation}
Then $x(t)$ solves the natural gradient flow
\[
\dot x(t)=-\grad_g\ell(x(t))=-(\nabla^2\psi(x(t)))^{-1}\nabla\ell(x(t)).
\]
\end{proposition}

\begin{proof}
Differentiate $y(t)=\nabla\psi(x(t))$:
\[
\dot y(t)=\nabla^2\psi(x(t))\,\dot x(t)=g(x(t))\,\dot x(t).
\]
Using \eqref{eq:GGD-vs-MD:mirror-flow}, we obtain
$g(x(t))\dot x(t)=-\nabla\ell(x(t))$, i.e.,
$\dot x(t)=-(\nabla^2\psi(x(t)))^{-1}\nabla\ell(x(t))=-\grad_g\ell(x(t))$.
\end{proof}

\begin{remark}
Thus, in the Hessian setting, both MD and GGD can be viewed as first-order discretizations of the same natural gradient flow.
The key difference is the \emph{discretization map} (retraction): MD is ``straight'' in dual coordinates,
while GGD is ``straight'' along Levi--Civita geodesics.
This is consistent with the primal-only derivation of mirror descent in \cite{GunasekarWoodworthSrebro2021}.
\end{remark}

\subsubsection{Discrete-time: \texorpdfstring{$\Exp_x^{LC}$}{Levi-Civita exponential} (GGD) vs mirror retraction (MD)}

We now formalize the discrete-time discrepancy.

\paragraph{A mirror retraction on the tangent space.}
Assume $g=\nabla^2\psi$ and let $w\in \T_xU\simeq\R^n$ be a tangent vector at $x$.
Define the \emph{mirror retraction} (the MD update written as a map on tangent vectors)
\begin{equation}
R_x^{\mathrm{MD}}(w)
\;\coloneqq\;
\nabla\psi^*\!\big(\nabla\psi(x) + g(x)\,w\big).
\label{eq:GGD-vs-MD:mirror-retraction}
\end{equation}
If $w=-\eta\,\grad_g\ell(x)= -\eta\,g(x)^{-1}\nabla\ell(x)$, then $g(x)w=-\eta\nabla\ell(x)$ and
\eqref{eq:GGD-vs-MD:mirror-retraction} coincides with the mirror descent update \eqref{eq:GGD-vs-MD:MD-dual}.

\paragraph{Second-order expansions.}
Let $g=\nabla^2\psi$ with $\psi\in C^3$.
Denote the (fully symmetric) cubic tensor by
\[
C_{ijk}(x)\coloneqq \partial_{ijk}\psi(x),
\qquad
(C_x(u,u))_k \coloneqq \sum_{i,j} C_{kij}(x)\,u_i u_j,
\qquad
C_x^\sharp(u,u)\coloneqq g(x)^{-1} C_x(u,u).
\]
In affine coordinates, the Levi--Civita Christoffel symbols satisfy
\begin{equation}
\Gamma^{LC,k}_{ij}(x)=\frac12 \sum_{\ell} g^{k\ell}(x)\,C_{\ell ij}(x),
\qquad\text{equivalently}\qquad
\Gamma^{LC}_x(u,u)=\frac12\,C_x^\sharp(u,u).
\label{eq:GGD-vs-MD:LC-vs-cubic}
\end{equation}

\begin{lemma}[Local expansion of the Levi--Civita exponential map (general)]
\label{lem:GGD-vs-MD:expansion-exp}
Let $(U,g)$ be a Riemannian manifold and work in any local coordinate system.
For fixed $x\in U$, the exponential map satisfies, as $\|w\|\to 0$,
\begin{equation}
\Exp_x^{LC}(w)
=
x + w - \frac12\,\Gamma^{LC}_x(w,w) + O(\|w\|^3).
\label{eq:GGD-vs-MD:expansion-Exp}
\end{equation}
In the Hessian case $g=\nabla^2\psi$, combining with \eqref{eq:GGD-vs-MD:LC-vs-cubic} gives
$\Exp_x^{LC}(w) = x + w - \frac14\,C_x^\sharp(w,w) + O(\|w\|^3)$.
\end{lemma}

\begin{proof}
Let $\gamma(t)$ be the geodesic with $\gamma(0)=x$ and $\dot\gamma(0)=w$.
In coordinates, $\gamma$ satisfies the geodesic equation
$\ddot\gamma^k(t) + \Gamma^{LC,k}_{ij}(\gamma(t))\dot\gamma^i(t)\dot\gamma^j(t)=0$.
Evaluating at $t=0$ gives
$\ddot\gamma(0)=-\Gamma^{LC}_x(w,w)$.
Thus the Taylor expansion is
$\gamma(1)=x + w + \frac12\ddot\gamma(0)+O(\|w\|^3)=x+w-\frac12\Gamma^{LC}_x(w,w)+O(\|w\|^3)$,
which is \eqref{eq:GGD-vs-MD:expansion-Exp}.
The Hessian specialization follows directly from $\Gamma^{LC}_x=\frac12 C_x^\sharp$.
\end{proof}

\begin{lemma}[Local expansion of the mirror retraction]
\label{lem:GGD-vs-MD:expansion-MD}
Assume $g=\nabla^2\psi$ with $\psi\in C^3$.
Then, as $\|w\|\to 0$,
\begin{equation}
R_x^{\mathrm{MD}}(w)
=
x + w - \frac12\,C_x^\sharp(w,w) + O(\|w\|^3).
\label{eq:GGD-vs-MD:expansion-MD}
\end{equation}
\end{lemma}

\begin{proof}
Let $y=\nabla\psi(x)$ and consider $\delta y = g(x)\,w$.
Define $x_{+}=R_x^{\mathrm{MD}}(w)=\nabla\psi^*(y+\delta y)$ and write $\delta x=x_{+}-x$.
Since $\nabla\psi^*$ is the inverse of $\nabla\psi$, we have
\[
y+\delta y = \nabla\psi(x_{+})=\nabla\psi(x+\delta x).
\]
Taylor expand $\nabla\psi$ around $x$:
\[
\nabla\psi(x+\delta x)=\nabla\psi(x)+g(x)\delta x+\frac12\,C_x(\delta x,\delta x)+O(\|\delta x\|^3).
\]
Therefore
\[
\delta y = g(x)\delta x+\frac12\,C_x(\delta x,\delta x)+O(\|\delta x\|^3).
\]
We seek $\delta x$ as a series in $w$. Since $\delta y=g(x)w$, it is consistent to set
$\delta x = w + O(\|w\|^2)$. Substitute $\delta x=w + r$ with $r=O(\|w\|^2)$:
\[
g(x)w = g(x)(w+r) + \frac12\,C_x(w,w) + O(\|w\|^3),
\]
hence
\[
g(x)r = -\frac12\,C_x(w,w)+O(\|w\|^3).
\]
Multiplying by $g(x)^{-1}$ gives
$r = -\frac12\,g(x)^{-1}C_x(w,w)+O(\|w\|^3) = -\frac12\,C_x^\sharp(w,w)+O(\|w\|^3)$.
Thus $\delta x = w - \frac12 C_x^\sharp(w,w)+O(\|w\|^3)$, i.e.,\ \eqref{eq:GGD-vs-MD:expansion-MD}.
\end{proof}

\begin{proposition}[Discrete-time mismatch: GGD vs MD (generic case)] %
\label{prop:GGD-vs-MD:mismatch}
Assume $g=\nabla^2\psi$ with $\psi\in C^3$.
Then, as $\|w\|\to 0$,
\[
\Exp_x^{LC}(w) = x+w-\frac14\,C_x^\sharp(w,w)+O(\|w\|^3),
\qquad
R_x^{\mathrm{MD}}(w) = x+w-\frac12\,C_x^\sharp(w,w)+O(\|w\|^3).
\]
In particular, if $C_x\neq 0$ at some point $x$, then there exists $w$ (arbitrarily small) such that
\[
\Exp_x^{LC}(w) \neq R_x^{\mathrm{MD}}(w),
\]
so the discrete GGD step and the discrete mirror step do \emph{not} coincide in general.
They coincide to second order for all $w$ only if $C\equiv 0$, i.e.,\ only when $\psi$ is (locally) quadratic.
\end{proposition}

\begin{proof}
Combine \Cref{lem:GGD-vs-MD:expansion-exp} (Hessian case) with \Cref{lem:GGD-vs-MD:expansion-MD}.
Subtracting the two expansions yields
\[
R_x^{\mathrm{MD}}(w)-\Exp_x^{LC}(w)= -\frac14\,C_x^\sharp(w,w) + O(\|w\|^3).
\]
If $C_x\neq 0$, choose $w$ such that $C_x^\sharp(w,w)\neq 0$ (possible because $C_x$ is a nonzero symmetric 3-tensor),
and take $\|w\|$ small enough so that the $O(\|w\|^3)$ remainder cannot cancel the nonzero quadratic term.
This implies $R_x^{\mathrm{MD}}(w)\neq \Exp_x^{LC}(w)$.
Finally, if the two maps coincide to second order for all $w$, then the quadratic term must vanish for all $w$, hence $C_x^\sharp(\cdot,\cdot)\equiv 0$ and therefore $C_x\equiv 0$.
\end{proof}

\begin{remark}[First-order agreement]
Despite the mismatch, both discretizations agree to first order:
for $w=-\eta\,\grad_g\ell(x)$, both satisfy
\[
x_{+}=x-\eta\,\grad_g\ell(x)+O(\eta^2).
\]
Thus both are consistent first-order schemes for the same natural gradient flow in the Hessian setting.
\end{remark}

\subsubsection{A concrete example: entropy geometry on \texorpdfstring{$(0,\infty)$}{(0,infinity)}}

\begin{example}[Entropy mirror map vs Levi--Civita exponential (1D)]
\label{ex:GGD-vs-MD:1D-entropy}
Let $U=(0,\infty)$ and $\psi(x)=x\log x$ (Legendre on $(0,\infty)$).
Then $g(x)=\psi''(x)=1/x$ and $\grad_g\ell(x)=x\,\ell'(x)$.

\emph{Mirror step.}
From \eqref{eq:GGD-vs-MD:MD-dual}, since $\nabla\psi(x)=\log x + 1$ and $\nabla\psi^*(y)=e^{y-1}$,
\[
x^{\mathrm{MD}}_{+}
=
\nabla\psi^*\!\big(\nabla\psi(x)-\eta\ell'(x)\big)
=
x\,e^{-\eta \ell'(x)}.
\]

\emph{GGD step.}
For the metric $g(x)=1/x$, the change of variables $z=2\sqrt{x}$ is an isometry to $\R$,
so $\Exp^{LC}$ corresponds to addition in $z$.
A tangent vector $w\in\T_xU\simeq\R$ corresponds to $w_z=(\dd z/\dd x)\,w = w/\sqrt{x}$.
With $w=-\eta\,\grad_g\ell(x)=-\eta x\ell'(x)$, we get $w_z=-\eta\sqrt{x}\,\ell'(x)$ and hence
\[
z_{+}=z+w_z = 2\sqrt{x}-\eta\sqrt{x}\,\ell'(x)=\sqrt{x}\,(2-\eta\ell'(x)),
\qquad
x^{\mathrm{GGD}}_{+}=\Big(\frac{z_{+}}{2}\Big)^2
= x\Big(1-\frac{\eta}{2}\ell'(x)\Big)^2.
\]
Therefore $x^{\mathrm{MD}}_{+}\neq x^{\mathrm{GGD}}_{+}$ in general, even though both are first-order consistent:
$x^{\mathrm{MD}}_{+}=x-\eta x\ell'(x)+O(\eta^2)$ and
$x^{\mathrm{GGD}}_{+}=x-\eta x\ell'(x)+O(\eta^2)$.
\end{example}

\paragraph{Takeaway.}
GGD and MD coincide at the level of \emph{flows} under Hessian geometry ($g=\nabla^2\psi$),
but in discrete time they generally differ because they use different notions of ``straightness'':
Levi--Civita geodesics (GGD) versus dual-affine straight lines / mirror retraction (MD).

\section{Regularity transfer: effects of the parametrization on smoothness and strong convexity}
\label{sec:regularity}

This section provides checkable sufficient conditions (in terms of $\ell$ and $\phi$) ensuring that the lifted objective $L=\ell\circ\phi$ is smooth and/or strongly convex on a region of the chart.
By \Cref{prop:convexity-equivalence}, these conclusions %
 about $L$ are equivalent to geodesic smoothness and geodesic strong convexity of $\ell$ on the corresponding region of $(U,g)$; a condensed intrinsic statement appears as \Cref{prop:sufficient-data} there, and \Cref{rem:regularity-dictionary} below records the dictionary between the two sets of constants.

\subsection{Hessian formula for the lifted objective}

Assume $\ell$ is twice differentiable on $U$ and $\phi$ is twice differentiable on $V$. Write $\phi=(\phi_1,\dots,\phi_n)$ and let $\nabla^2\phi_i(z)$ be the Hessian of $\phi_i$.

\begin{lemma}[Second-order chain rule]
\label{lem:hess-chain}
For $z\in V$ and $x=\phi(z)$,
\[
\nabla^2L(z)=J_\phi(z)^\top \nabla^2\ell(x)\,J_\phi(z)+\sum_{i=1}^n \frac{\partial\ell}{\partial x_i}(x)\,\nabla^2\phi_i(z).
\]
Equivalently, for any $h\in\R^n$,
\begin{equation}
h^\top \nabla^2 L(z)\,h
=
\big(J_\phi(z)h\big)^\top \nabla^2 \ell(x)\,\big(J_\phi(z)h\big)
+
\sum_{i=1}^n \frac{\partial \ell}{\partial x_i}(x)\, h^\top \nabla^2\phi_i(z)\, h.
\label{eq:hess-L}
\end{equation}
\end{lemma}

\begin{proof}
Differentiate $\nabla L(z)=J_\phi(z)^\top\nabla\ell(\phi(z))$. The derivative of $\nabla\ell(\phi(z))$ contributes $J_\phi^\top \nabla^2\ell\,J_\phi$.
The derivative of $J_\phi^\top$ contributes $\sum_i (\partial\ell/\partial x_i)\,\nabla^2\phi_i$. The directional form follows by applying $h^\top(\cdot)h$.
\end{proof}

\subsection{Sufficient conditions for smoothness of the lifted objective}

For a matrix $A$, we write $\|A\|_{\op}$ for the operator norm induced by the Euclidean norm.

\begin{assumption}[Derivative bounds on a convex region]
\label{ass:bounds}
Let $K\subset V$ be convex. Assume:
\begin{enumerate}[label=(B\arabic*),leftmargin=1.2cm]
\item $\opnorm{\nabla^2\ell(x)}\le \Lambda_\ell$ for all $x\in\phi(K)$, %
\item $\opnorm{J_\phi(z)}\le M$ for all $z\in K$,
\item for all $z\in K$ and $h\in\R^n$,
\[
\|D^2\phi(z)[h,h]\|\le B\|h\|^2,
\]
where $D^2\phi(z)[h,h]\in\R^n$ has coordinates $h^\top\nabla^2\phi_i(z)h$,
\item $\|\nabla\ell(x)\|\le G$ for all $x\in\phi(K)$.
\end{enumerate}
\end{assumption}

\begin{proposition}[$\beta$-smoothness of $L$]
\label{prop:smoothness-L}
Under \Cref{ass:bounds}, the lifted objective $L$ is $\beta$-smooth on $K$, with
\[
\beta \le M^2\Lambda_\ell + GB.
\]
\end{proposition}

\begin{proof}
By \Cref{lem:hess-chain}, for any $z\in K$ and $\|h\|=1$,
\[
h^\top\nabla^2L(z)h
\le \opnorm{J_\phi(z)}^2\,\opnorm{\nabla^2\ell(\phi(z))}+\|\nabla\ell(\phi(z))\|\,\|D^2\phi(z)[h,h]\|.
\]
Apply \Cref{ass:bounds} and take the supremum over $\|h\|=1$ to bound $\opnorm{\nabla^2L(z)}$ on $K$. Uniform boundedness of $\nabla^2L$ implies $\beta$-smoothness on $K$.
\end{proof}

\subsection{Sufficient conditions for strong convexity of the lifted objective}

\begin{assumption}[Strong convexity transfer on a convex region]
\label{ass:strong}
Let $K\subset V$ be convex. Assume:
\begin{enumerate}[label=(S\arabic*),leftmargin=1.2cm]
\item $\nabla^2\ell(x)\succeq \mu_\ell I$ for all $x\in \phi(K)$,
\item $\sigma_{\min}(J_\phi(z))\ge m>0$ for all $z\in K$,
\item there exists $c\ge 0$ such that for all $z\in K$ and $h\in\R^n$,
\[
\sum_{i=1}^n \frac{\partial \ell}{\partial x_i}(\phi(z))\, h^\top\nabla^2\phi_i(z)\, h \ge -c\,\|h\|^2.
\]
\end{enumerate}
\end{assumption}

\begin{proposition}[Strong convexity of $L$]
\label{prop:strongconvex-L}
Under \Cref{ass:strong}, the lifted objective $L$ is $\mu$-strongly convex on $K$ with
\[
\mu \ge \mu_\ell m^2 - c.
\]
In particular, if $c<\mu_\ell m^2$ then $L$ is strongly convex on $K$.
\end{proposition}

\begin{proof}
By \Cref{lem:hess-chain}, for any $h\in\R^n$,
\[
h^\top\nabla^2L(z)h
\ge \mu_\ell \|J_\phi(z)h\|^2 - c\|h\|^2
\ge (\mu_\ell m^2 - c)\|h\|^2.
\]
Thus $\nabla^2L(z)\succeq \mu I$ on $K$, implying strong convexity.
\end{proof}

\begin{remark}[Dictionary with the intrinsic statement of the main text]
\label{rem:regularity-dictionary}
With $K=\chi(\Omega)$, the constants here correspond to those of \Cref{prop:sufficient-data} in the main text as
$M\leftrightarrow\sigma_{\max}$, $m\leftrightarrow\sigma_{\min}$, $\Lambda_\ell\leftrightarrow\Lambda$, and $\mu_\ell\leftrightarrow q$,
while $GB$ bounds the correction term of \Cref{lem:hess-chain} through the Cauchy--Schwarz inequality, so that the operator-norm constant $\kappa$ of the main text satisfies $\kappa\le GB$.
The strong-convexity statement \Cref{prop:strongconvex-L} is strictly more general than item~(iii) of \Cref{prop:sufficient-data}: the latter is the case $c=0$ (non-negative correction term), whereas (S3) tolerates a negative correction with margin $c<\mu_\ell m^2$.
By \Cref{prop:convexity-equivalence} of the main text, both formulations are interchangeable with geodesic $\beta$-smoothness and geodesic $\mu$-strong convexity of $\ell$ on $(\Omega,g)$.
\end{remark}

\subsection{A sufficient condition for the Polyak--{\L}ojasiewicz inequality}

The strong-convexity transfer above is not the only regularity that survives the lift. The
Polyak--{\L}ojasiewicz (PL) inequality transfers under a strictly weaker hypothesis, and---unlike
strong convexity---it does so \emph{without} any convexity of the lifted objective $L$. This is the
verifiable criterion behind \Cref{rem:PL-nonconvex} of the main text.

\begin{proposition}[PL transfer through the chart]
\label{prop:PL-transfer}
Let $K\subset V$ be convex with $\ell^*\coloneqq\inf_{x\in\phi(K)}\ell(x)>-\infty$, and suppose
\begin{enumerate}[label=(P\arabic*),leftmargin=1.2cm]
\item $\ell$ satisfies the PL inequality on $\phi(K)$ with constant $\mu_\ell>0$, namely
$\tfrac12\|\nabla\ell(x)\|^2\ge \mu_\ell(\ell(x)-\ell^*)$ for all $x\in\phi(K)$
(in particular this holds whenever $\ell$ is $\mu_\ell$-strongly convex);
\item $\sigma_{\min}(J_\phi(z))\ge m>0$ for all $z\in K$.
\end{enumerate}
Then $L=\ell\circ\phi$ satisfies the PL inequality on $K$ with constant $m^2\mu_\ell$:
\[
\tfrac12\|\nabla L(z)\|^2\ \ge\ m^2\mu_\ell\,\big(L(z)-L^*\big),
\qquad z\in K,\quad L^*=\ell^*.
\]
No convexity of $L$ is required; the correction term
$\sum_i\partial_i\ell\,\nabla^2\phi_i$ of \Cref{lem:hess-chain}, which is what can destroy convexity
of $L$ near degeneracies of $\phi$, does not enter the bound.
\end{proposition}

\begin{proof}
By the gradient identity $\nabla L(z)=J_\phi(z)^\top\nabla\ell(x)$ with $x=\phi(z)$, and since
$\sigma_{\min}(J_\phi(z))\ge m$,
\[
\|\nabla L(z)\|=\|J_\phi(z)^\top\nabla\ell(x)\|\ge m\,\|\nabla\ell(x)\|.
\]
Squaring and applying (P1),
$\tfrac12\|\nabla L(z)\|^2\ge \tfrac12 m^2\|\nabla\ell(x)\|^2\ge m^2\mu_\ell(\ell(x)-\ell^*)$.
Because $\phi(K)$ is the image of $K$ under $\phi$, the two infima coincide, $L^*=\ell^*$, and
$\ell(x)=L(z)$, giving the claim.
\end{proof}

\begin{remark}[Why this captures the overparametrized regime]
\label{rem:PL-overparam}
Condition (P2) is a uniform full-rank (immersion) requirement on the chart. For the orthant square
map $\phi(z)=z^{\odot2}/4$ one has $J_\phi(z)=\tfrac12\diag(z)$, so $\sigma_{\min}(J_\phi(z))=\tfrac12\min_i|z_i|$,
which is bounded below precisely on regions bounded away from the coordinate axes; there a strongly
convex $\ell$ (e.g.\ a least-squares loss) lifts to a PL---but generally non-convex---objective $L$,
matching the mechanism invoked in \Cref{rem:PL-nonconvex,cor:PL} of the main text. Near the axes
$m\to0$ and the transferred constant degrades, consistent with the boundary behavior analyzed in
\Cref{prop:active-face} of the main text.
\end{remark}

\section{A self-contained proof of the Euclidean \texorpdfstring{$O(1/k)$}{O(1/k)} rate}
\label{app:gd-proof}

The estimate below is classical \cite[Theorem 2.1.14]{NesterovBook}, \cite[Theorem 3.3]{BubeckConvex}; we claim no novelty for it.
It is reproduced here, stated on a convex region $W$ with explicit exit-time bookkeeping, because this is the exact form consumed by the chart transfer principle (\Cref{prop:transfer}) in the proof of \Cref{thm:O1k} of the main text.

Throughout this appendix, let $W\subset\R^n$ be convex, let $f:W\to\R$ be convex and $\beta$-smooth on an open neighborhood of $W$, and fix a step size $\eta\in(0,1/\beta]$.
Consider the Euclidean gradient-descent recursion
\[
z_{k+1}=z_k-\eta\nabla f(z_k),
\]
for as long as the raw step remains in $W$.

\begin{proposition}[Euclidean $O(1/k)$ rate]
\label{thm:euclid-gd}
Assume $z_0\in W$ and define the first exit time
\[
\tau_W\coloneqq \inf\{k\ge 0:\ z_k-\eta\nabla f(z_k)\notin W\}\in \mathbb N\cup\{+\infty\}.
\]
Then, for every $z\in W$ and every integer $1\le N<\tau_W$,
\[
f(z_N)-f(z)\le \frac{\|z-z_0\|^2}{2\eta N}.
\]
In particular, if $z^*\in\argmin_{w\in W} f(w)$, then
\[
f(z_N)-f(z^*)\le \frac{\|z^*-z_0\|^2}{2\eta N},
\qquad 1\le N<\tau_W.
\]
\end{proposition} %

\begin{proof}
Fix $N<\tau_W$. Then $z_0,\dots,z_N\in W$.
Applying the Euclidean descent lemma (\Cref{lem:descent-lemma}) with $w=z_{k+1}=z_k-\eta\nabla f(z_k)$ gives
\[
f(z_{k+1})
\le
f(z_k)-\eta\Bigl(1-\frac{\beta\eta}{2}\Bigr)\|\nabla f(z_k)\|^2
\le
f(z_k)-\frac{\eta}{2}\|\nabla f(z_k)\|^2,
\]
so $f(z_k)$ is nonincreasing for $k<\tau_W$.
By convexity, for any fixed $z\in W$,
\[
f(z_k)-f(z)\le \inner{\nabla f(z_k)}{z_k-z}.
\]
Expanding the square,
\[
\|z_{k+1}-z\|^2
=
\|z_k-z\|^2-2\eta\inner{\nabla f(z_k)}{z_k-z}+\eta^2\|\nabla f(z_k)\|^2.
\]
Hence
\[
2\eta\bigl(f(z_k)-f(z)\bigr)
\le
\|z_k-z\|^2-\|z_{k+1}-z\|^2+\eta^2\|\nabla f(z_k)\|^2.
\]
Using
\[
\eta^2\|\nabla f(z_k)\|^2 \le 2\eta\bigl(f(z_k)-f(z_{k+1})\bigr),
\]
which follows from the previous descent estimate, we obtain
\[
2\eta\bigl(f(z_{k+1})-f(z)\bigr)
\le
\|z_k-z\|^2-\|z_{k+1}-z\|^2.
\]
Summing from $k=0$ to $N-1$ yields
\[
2\eta\sum_{k=1}^N \bigl(f(z_k)-f(z)\bigr)
\le
\|z_0-z\|^2-\|z_N-z\|^2
\le
\|z_0-z\|^2.
\]
Since $f(z_k)$ is nonincreasing, 
\[
f(z_N)-f(z)
\le
\frac1N\sum_{k=1}^N\bigl(f(z_k)-f(z)\bigr)
\le
\frac{\|z-z_0\|^2}{2\eta N}.
\]
The minimizing case follows by taking $z=z^*$.
\end{proof}

\section{Distance/divergence identities in chart coordinates}
\label{app:metric}

\begin{proposition}[Distance in chart coordinates]
\label{prop:distance-chart}
For any $x,y\in U$ with $z=\chi(x)$ and $w=\chi(y)$,
\[
\dist_g(x,y)=\norm{z-w},
\qquad
\Div_{\mathrm{R}}(x\Vert y)=\frac12\norm{z-w}^2.
\]
\end{proposition}

\begin{proof}
Immediate from the isometry \Cref{prop:isometry}.
\end{proof}

\section{A self-contained proof of the Euclidean \texorpdfstring{$O(1/k^2)$}{O(1/k squared)} rate}
\label{app:accel-proof}

The accelerated estimate below is classical \cite[Section 2.2]{NesterovBook}, \cite[Theorem 3.19]{BubeckConvex}; we claim no novelty for it.
It is reproduced with a fully explicit potential argument because the proof of \Cref{thm:O1k2} in the main text transfers it verbatim through \Cref{prop:transfer}, and the explicit form makes visible exactly which auxiliary points must remain in the chart region.

Throughout this appendix, let $f:\R^n\to\R$ be convex and $\beta$-smooth, and let $x^*\in\argmin f$.
We analyze Algorithm~\ref{alg:AGGD} applied to $f$ (with $f$ in place of $L$). The goal is to prove the bound
$f(z_k)-f(x^*)\le 2\beta\|z_0-x^*\|^2/(k+1)^2$ for $k\ge 1$.

\subsection{A key inequality for one gradient step}

\begin{lemma}[Key inequality for a gradient step]
\label{lem:key-ineq}
Fix $y\in\R^n$ and define
\[
x^+ \coloneqq y - \frac{1}{\beta}\nabla f(y).
\]
Then for all $x\in\R^n$,
\begin{equation}
f(x^+) \le f(x) + \frac{\beta}{2}\Big(\|x-y\|^2 - \|x-x^+\|^2\Big).
\label{eq:key-ineq}
\end{equation}
\end{lemma}

\begin{proof}
By $\beta$-smoothness, for all $u$,
\[
f(u)\le f(y)+\inner{\nabla f(y)}{u-y}+\frac{\beta}{2}\|u-y\|^2.
\]
Let $Q(u)= f(y)+\inner{\nabla f(y)}{u-y}+\frac{\beta}{2}\|u-y\|^2$. Then $f(u)\le Q(u)$ and $x^+$ minimizes $Q$.
Completing the square:
$Q(u)=Q(x^+)+\frac{\beta}{2}\|u-x^+\|^2$.
Thus $f(x^+)\le Q(x^+)\le Q(x)-\frac{\beta}{2}\|x-x^+\|^2$.
By convexity, $f(x)\ge f(y)+\inner{\nabla f(y)}{x-y}$, hence $Q(x)\le f(x)+\frac{\beta}{2}\|x-y\|^2$.
Combine to obtain \eqref{eq:key-ineq}.
\end{proof}

\subsection{A fully explicit potential decrease}

Consider the recursion
\begin{equation}
\begin{aligned}
z_{k+1} &= y_k - \frac{1}{\beta}\nabla f(y_k),\\
t_{k+1} &= \frac{1+\sqrt{1+4t_k^2}}{2},\qquad (t_0=1),\\
y_{k+1} &= z_{k+1} + \frac{t_k-1}{t_{k+1}}(z_{k+1}-z_k),\qquad (y_0=z_0),
\end{aligned}
\label{eq:agd-rec}
\end{equation}
which is Algorithm~\ref{alg:AGGD} applied to $f$.

The $t_k$ recurrence implies the identity
\begin{equation}
t_{k+1}^2 - t_{k+1} = t_k^2 \qquad \forall k\ge 0.
\label{eq:t-identity}
\end{equation}

\begin{definition}[Auxiliary sequence]
\label{def:uk}
Define
\begin{equation}
u_k \coloneqq t_k y_k - (t_k-1) z_k.
\label{eq:uk-def}
\end{equation}
\end{definition}

\begin{lemma}[Basic identities]
\label{lem:basic-identities}
For all $k\ge 0$:
\begin{enumerate}[label=(I\arabic*),leftmargin=1.2cm]
\item $y_k = (1-\frac{1}{t_k})z_k + \frac{1}{t_k}u_k$.
\item $u_{k+1} = u_k - \frac{t_k}{\beta}\nabla f(y_k)$.
\end{enumerate}
\end{lemma}

\begin{proof}
(I1) Rearrange \eqref{eq:uk-def}: $t_k y_k=u_k+(t_k-1)z_k$.

(I2) Using $u_{k+1}=t_{k+1}y_{k+1}-(t_{k+1}-1)z_{k+1}$ and the update for $y_{k+1}$:
\[
t_{k+1}y_{k+1}=t_{k+1}z_{k+1}+(t_k-1)(z_{k+1}-z_k).
\]
Hence $u_{k+1}=z_{k+1}+(t_k-1)(z_{k+1}-z_k)$.
Substitute $z_{k+1}=y_k-\frac{1}{\beta}\nabla f(y_k)$ and use $u_k=t_k y_k-(t_k-1)z_k$ to obtain
$u_{k+1}=u_k-\frac{t_k}{\beta}\nabla f(y_k)$.
\end{proof}

\begin{lemma}[One-step potential inequality]
\label{lem:one-step-potential}
For all $k\ge 0$,
\begin{equation}
t_k^2\big(f(z_{k+1})-f(x^*)\big) + \frac{\beta}{2}\|u_{k+1}-x^*\|^2
\le
(t_k^2-t_k)\big(f(z_k)-f(x^*)\big) + \frac{\beta}{2}\|u_k-x^*\|^2.
\label{eq:one-step-potential}
\end{equation}
\end{lemma}

\begin{proof}
Fix $k\ge 0$ and define
\[
x_k \coloneqq \Big(1-\frac{1}{t_k}\Big)z_k + \frac{1}{t_k}x^*.
\]
By convexity,
\begin{equation}
f(x_k) \le \Big(1-\frac{1}{t_k}\Big)f(z_k) + \frac{1}{t_k}f(x^*).
\label{eq:fxk-bound}
\end{equation}
Apply \Cref{lem:key-ineq} with $y=y_k$, $x^+=z_{k+1}$, and $x=x_k$:
\[
f(z_{k+1}) \le f(x_k) + \frac{\beta}{2}\Big(\|x_k-y_k\|^2 - \|x_k-z_{k+1}\|^2\Big).
\]
We express the norms via $u_k,u_{k+1}$.

By \Cref{lem:basic-identities}(I1), $y_k=(1-\frac{1}{t_k})z_k+\frac{1}{t_k}u_k$, hence
\[
x_k-y_k=\frac{1}{t_k}(x^*-u_k),
\qquad
\|x_k-y_k\|^2=\frac{1}{t_k^2}\|u_k-x^*\|^2.
\]
Also $z_{k+1}=y_k-\frac{1}{\beta}\nabla f(y_k)$ and \Cref{lem:basic-identities}(I2) give
\[
u_{k+1}=u_k-\frac{t_k}{\beta}\nabla f(y_k)
\quad\Rightarrow\quad
x_k-z_{k+1}=x_k-y_k+\frac{1}{\beta}\nabla f(y_k)=\frac{1}{t_k}(x^*-u_{k+1}),
\]
so $\|x_k-z_{k+1}\|^2=\frac{1}{t_k^2}\|u_{k+1}-x^*\|^2$.
Therefore
\[
f(z_{k+1})\le f(x_k)+\frac{\beta}{2t_k^2}\Big(\|u_k-x^*\|^2-\|u_{k+1}-x^*\|^2\Big).
\]
Multiply by $t_k^2$ and use \eqref{eq:fxk-bound}:
\[
t_k^2 f(z_{k+1})
\le
(t_k^2-t_k)f(z_k)+t_k f(x^*)+\frac{\beta}{2}\Big(\|u_k-x^*\|^2-\|u_{k+1}-x^*\|^2\Big).
\]
Subtract $t_k^2 f(x^*)$ and rearrange to obtain \eqref{eq:one-step-potential}.
\end{proof}

\begin{lemma}[Monotone potential]
\label{lem:energy-monotone}
Define
\[
\mathcal E_k \coloneqq t_k^2\big(f(z_{k+1})-f(x^*)\big) + \frac{\beta}{2}\|u_{k+1}-x^*\|^2.
\]
Then $\mathcal E_{k+1}\le \mathcal E_k$ for all $k\ge 0$, and
$\mathcal E_0 \le \frac{\beta}{2}\|z_0-x^*\|^2$.
\end{lemma}

\begin{proof}
Apply \Cref{lem:one-step-potential} with index $k+1$:
\[
t_{k+1}^2(f(z_{k+2})-f^*)+\frac{\beta}{2}\|u_{k+2}-x^*\|^2
\le
(t_{k+1}^2-t_{k+1})(f(z_{k+1})-f^*)+\frac{\beta}{2}\|u_{k+1}-x^*\|^2.
\]
Using \eqref{eq:t-identity}, $t_{k+1}^2-t_{k+1}=t_k^2$, hence the right-hand side is exactly $\mathcal E_k$ and the left-hand side is $\mathcal E_{k+1}$.

For the bound on $\mathcal E_0$, apply \Cref{lem:one-step-potential} with $k=0$.
Since $t_0=1$, we have $t_0^2-t_0=0$ and $u_0=z_0$, so
$\mathcal E_0 \le \frac{\beta}{2}\|u_0-x^*\|^2=\frac{\beta}{2}\|z_0-x^*\|^2$.
\end{proof}

\subsection{Lower bound on the momentum parameter and final rate}

\begin{lemma}[Lower bound on $t_k$]
\label{lem:t-lower}
The sequence defined by $t_0=1$ and $t_{k+1}=\frac{1+\sqrt{1+4t_k^2}}{2}$ satisfies
\[
t_k \ge \frac{k+2}{2}\qquad \forall k\ge 0.
\]
\end{lemma}

\begin{proof}
Induction. For $k=0$, $t_0=1=(0+2)/2$.
Assume $t_k\ge (k+2)/2$. Then
\[
t_{k+1}=\frac{1+\sqrt{1+4t_k^2}}{2}
\ge \frac{1+\sqrt{1+(k+2)^2}}{2}\ge \frac{1+(k+2)}{2}=\frac{k+3}{2}.
\]
\end{proof}

\begin{proposition}[Euclidean accelerated rate]
\label{thm:euclid-accel}
For all $k\ge 0$,
\[
f(z_{k+1})-f(x^*) \le \frac{\beta}{2}\frac{\|z_0-x^*\|^2}{t_k^2}
\le \frac{2\beta\,\|z_0-x^*\|^2}{(k+2)^2}.
\]
Equivalently, for all $m\ge 1$,
\[
f(z_{m})-f(x^*) \le \frac{2\beta\,\|z_0-x^*\|^2}{(m+1)^2}.
\]
\end{proposition} %

\begin{proof}
By \Cref{lem:energy-monotone}, for all $k\ge 0$,
\[
t_k^2(f(z_{k+1})-f^*)\le \mathcal E_k\le \mathcal E_0 \le \frac{\beta}{2}\|z_0-x^*\|^2.
\]
Divide by $t_k^2$ and apply \Cref{lem:t-lower}.
\end{proof}

\bibliographystyle{siamplain}
\bibliography{references}

\begin{thebibliography}{10}

\bibitem{AbsilMahonySepulchre}
{\sc P.-A. Absil, R.~Mahony, and R.~Sepulchre}, {\em Optimization Algorithms on
  Matrix Manifolds}, Princeton University Press, Princeton, 2008.

\bibitem{AlvarezBolteBrahic2004}
{\sc F.~Alvarez, J.~Bolte, and O.~Brahic}, {\em Hessian {R}iemannian gradient
  flows in convex programming}, SIAM Journal on Control and Optimization, 43
  (2004), pp.~477--501.

\bibitem{AmariNagaoka}
{\sc S.-I. Amari and H.~Nagaoka}, {\em Methods of Information Geometry},
  American Mathematical Society and Oxford University Press, Providence, 2000.

\bibitem{AmidWarmuth2020reparam}
{\sc E.~Amid and M.~K. Warmuth}, {\em Reparameterizing mirror descent as
  gradient descent}, in Advances in Neural Information Processing Systems 33,
  2020.

\bibitem{AmidWarmuth2020winnow}
\leavevmode\vrule height 2pt depth -1.6pt width 23pt, {\em Winnowing with
  gradient descent}, in Proceedings of the 33rd Conference on Learning Theory
  (COLT), vol.~125 of Proceedings of Machine Learning Research, 2020.

\bibitem{AyAmari2015}
{\sc N.~Ay and S.-I. Amari}, {\em A novel approach to canonical divergences
  within information geometry}, Entropy, 17 (2015), pp.~8111--8129.

\bibitem{BeckTeboulle2009}
{\sc A.~Beck and M.~Teboulle}, {\em A fast iterative shrinkage-thresholding
  algorithm for linear inverse problems}, SIAM Journal on Imaging Sciences, 2
  (2009), pp.~183--202.

\bibitem{BentoFerreiraMelo2017}
{\sc G.~C. Bento, O.~P. Ferreira, and J.~G. Melo}, {\em Iteration-complexity of
  gradient, subgradient and proximal point methods on {R}iemannian manifolds},
  Journal of Optimization Theory and Applications, 173 (2017), pp.~548--562.

\bibitem{BoumalBook}
{\sc N.~Boumal}, {\em An Introduction to Optimization on Smooth Manifolds},
  Cambridge University Press, Cambridge, 2023.

\bibitem{BoydVandenberghe2004}
{\sc S.~Boyd and L.~Vandenberghe}, {\em Convex Optimization}, Cambridge
  University Press, Cambridge, 2004.

\bibitem{BubeckConvex}
{\sc S.~Bubeck}, {\em Convex optimization: Algorithms and complexity},
  Foundations and Trends in Machine Learning, 8 (2015), pp.~231--357.

\bibitem{BurkeMore1988}
{\sc J.~V. Burke and J.~J. Mor{\'e}}, {\em On the identification of active
  constraints}, SIAM Journal on Numerical Analysis, 25 (1988), pp.~1197--1211.

\bibitem{ChouMalyVerdunCostaMirandola2025}
{\sc H.-H. Chou, J.~Maly, C.~M. Verdun, B.~F.~P. da~Costa, and H.~Mirandola},
  {\em Get rid of your constraints and reparametrize: A study in {NNLS} and
  implicit bias}, in Proceedings of the 28th International Conference on
  Artificial Intelligence and Statistics, vol.~258 of Proceedings of Machine
  Learning Research, 2025, pp.~829--837.

\bibitem{CruzNetoEtAl2006}
{\sc J.~X. da~Cruz~Neto, O.~P. Ferreira, L.~R. Lucambio~P{\'e}rez, and S.~Z.
  N{\'e}meth}, {\em Convex- and monotone-transformable mathematical programming
  problems and a proximal-like point method}, Journal of Global Optimization,
  35 (2006), pp.~53--69.

\bibitem{DingWright2023}
{\sc L.~Ding and S.~J. Wright}, {\em On squared-variable formulations}, 2023.
\newblock arXiv preprint.

\bibitem{DroriTeboulle2014}
{\sc Y.~Drori and M.~Teboulle}, {\em Performance of first-order methods for
  smooth convex minimization: a novel approach}, Mathematical Programming, 145
  (2014), pp.~451--482.

\bibitem{FeliceAy2021}
{\sc D.~Felice and N.~Ay}, {\em Towards a canonical divergence within
  information geometry}, 2021.
\newblock arXiv preprint, version 3.

\bibitem{GunasekarWoodworthSrebro2021}
{\sc S.~Gunasekar, B.~Woodworth, and N.~Srebro}, {\em Mirrorless mirror
  descent: A natural derivation of mirror descent}, in Proceedings of the 24th
  International Conference on Artificial Intelligence and Statistics, vol.~130
  of Proceedings of Machine Learning Research, 2021, pp.~2305--2313.

\bibitem{HareLewis2004}
{\sc W.~L. Hare and A.~S. Lewis}, {\em Identifying active constraints via
  partial smoothness and prox-regularity}, Journal of Convex Analysis, 11
  (2004), pp.~251--266.

\bibitem{KarimiNutiniSchmidt2016}
{\sc H.~Karimi, J.~Nutini, and M.~Schmidt}, {\em Linear convergence of gradient
  and proximal-gradient methods under the {P}olyak--{\l}ojasiewicz condition},
  in Machine Learning and Knowledge Discovery in Databases (ECML PKDD 2016),
  vol.~9851 of Lecture Notes in Computer Science, Cham, 2016, Springer,
  pp.~795--811.

\bibitem{KimFessler2016}
{\sc D.~Kim and J.~A. Fessler}, {\em Optimized first-order methods for smooth
  convex minimization}, Mathematical Programming, 159 (2016), pp.~81--107.

\bibitem{krichene2015accelerated}
{\sc W.~Krichene, A.~M. Bayen, and P.~L. Bartlett}, {\em Accelerated mirror
  descent in continuous and discrete time}, in Advances in Neural Information
  Processing Systems 28, 2015, pp.~2845--2853.

\bibitem{Lan2015Universal}
{\sc G.~Lan}, {\em Bundle-level type methods uniformly optimal for smooth and
  nonsmooth convex optimization}, Mathematical Programming, 149 (2015),
  pp.~1--45.

\bibitem{LevinKileelBoumal2024}
{\sc E.~Levin, J.~Kileel, and N.~Boumal}, {\em The effect of smooth
  parametrizations on nonconvex optimization landscapes}, Mathematical
  Programming,  (2024).

\bibitem{LMY23}
{\sc Q.~Li, D.~McKenzie, and W.~Yin}, {\em From the simplex to the sphere:
  Faster constrained optimization using the hadamard parametrization},
  Information and Inference, 12 (2023), pp.~1898--1937.

\bibitem{NemirovskiYudin}
{\sc A.~Nemirovski and D.~Yudin}, {\em Problem Complexity and Method Efficiency
  in Optimization}, Wiley, New York, 1983.

\bibitem{Nesterov2015Universal}
{\sc Y.~Nesterov}, {\em Universal gradient methods for convex optimization
  problems}, Mathematical Programming, 152 (2015), pp.~381--404.

\bibitem{NesterovBook}
\leavevmode\vrule height 2pt depth -1.6pt width 23pt, {\em Lectures on Convex
  Optimization}, vol.~137 of Springer Optimization and Its Applications,
  Springer, Cham, 2nd~ed., 2018.

\bibitem{Polyak1963}
{\sc B.~T. Polyak}, {\em Gradient methods for the minimisation of functionals},
  USSR Computational Mathematics and Mathematical Physics, 3 (1963),
  pp.~864--878.

\bibitem{Rapcsak1991}
{\sc T.~Rapcs{\'a}k}, {\em Geodesic convexity in nonlinear optimization},
  Journal of Optimization Theory and Applications, 69 (1991), pp.~169--183.

\bibitem{TangToh2024}
{\sc T.~Tang and K.-C. Toh}, {\em Optimization over convex polyhedra via
  hadamard parametrizations}, Mathematical Programming,  (2024).

\bibitem{ZhangSra2016}
{\sc H.~Zhang and S.~Sra}, {\em First-order methods for geodesically convex
  optimization}, in Proceedings of the 29th Conference on Learning Theory
  (COLT), vol.~49 of Proceedings of Machine Learning Research, 2016,
  pp.~1617--1638.

\end{thebibliography}
\end{document}